\documentclass[11pt]{article}

\usepackage[margin=1in]{geometry}
\usepackage{amsmath,amssymb,amsthm,mathtools}
\usepackage{mathrsfs}
\usepackage{enumitem}
\usepackage[hidelinks]{hyperref}
\numberwithin{equation}{section}
\newtheorem{theorem}{Theorem}[section]
\newtheorem{maintheorem}{Theorem}
\newtheorem{proposition}[theorem]{Proposition}
\newtheorem{lemma}[theorem]{Lemma}

\theoremstyle{remark}

\newcommand{\PP}{\mathbb P}

\newcommand{\Spec}{\operatorname{Spec}}

\newcommand{\tr}{\operatorname{tr}}
\newcommand{\Res}{\operatorname{Res}}

\newcommand{\C}{\mathbb C}

\newcommand{\Z}{\mathbb Z}

\newcommand{\cO}{\mathcal O}
\newcommand{\TT}{\mathbb T}
\newcommand{\LL}{\mathbb L}
\newcommand{\HH}{\mathbb H}
\newcommand{\ev}{\mathrm{ev}}
\newcommand{\vir}{\mathrm{vir}}
\newcommand{\Tr}{\operatorname{Tr}}
\newcommand{\fib}{\operatorname{fib}}
\newcommand{\cofib}{\operatorname{cofib}}
\newcommand{\cof}{\mathfrak c}
\newcommand{\Hom}{\operatorname{Hom}}
\newcommand{\Sym}{\operatorname{Sym}}
\newcommand{\rk}{\operatorname{rk}}
\newcommand{\id}{\mathrm{id}}
\newcommand{\ch}{\operatorname{ch}}
\newcommand{\cM}{\overline{\mathcal M}}

\allowdisplaybreaks

\newcommand{\vd}{\operatorname{vdim}}
\newcommand{\Str}{\operatorname{Str}}
\newcommand{\cZ}{\mathcal Z}

\newcommand{\cB}{\mathcal B}

\title{An AI-generated proof of Virasoro conjecture for Gromov--Witten invariants}
\author{Xiaobo Liu \thanks{Research was partially supported by NSFC grants 12690011 and 12341105.}, \,\,\,  Chongyu Wang\thanks{Research was partially supported by NSFC grant 12288201.}}
\date{}
\hypersetup{pdfauthor={Xiaobo Liu, Chongyu Wang},
 pdftitle={Virasoro constraints for Gromov-Witten invariants in arbitrary genus}}
\begin{document}
\maketitle

\begin{abstract}
We present a proof of the Virasoro conjecture for
Gromov--Witten invariants of smooth projective varieties in
all genera. This proof was suggested by ChatGPT. 
\end{abstract}

\section{Introduction}

The Virasoro conjecture for Gromov-Witten invariants of a smooth projective variety $X$
was originally proposed by
Eguchi, Hori and Xiong \cite{EHX} with a slight modification given by Katz.
This conjecture predicts that $ L_m \cZ_X=0$ for all $ m\geq-1,$
where $\cZ_X$ is the generating function of descendant Gromov-Witten invariants of $X$, and
$L_m$ are differential operators which form a half branch of the Virasoro algebra.
The precise formula of these operators will be given in Section~\ref{sec:op}, 
following a formulation given by Getzler
\cite[Section~1]{Get}.

If $X$ is a point, the Virasoro conjecture is equivalent to Witten's conjecture
which predicts that the generating function of intersection numbers of $\psi$-classes 
on the moduli spaces of stable curves is a tau function of the KdV hierarchy
(c.f. \cite{Wit}). Witten's conjecture was first proved by Kontsevich \cite{Kon}.
The genus zero part of the Virasoro conjecture was first proved by Liu and Tian \cite{LT}. 
An alternative proof was given by Getzler \cite[Section~4]{Get}. Dubrovin and Zhang \cite{DZ}
proved the genus-zero constraints for Frobenius manifolds and the genus-one constraints in the semisimple case. 
For varieties with semisimple quantum cohomology, the first author of this paper
\cite{LiuTwo} proved the genus-two Virasoro cojecture.
The result in all genera for varieties with generically semisimple quantum
cohomology was proved by Teleman \cite{Tel} using Givental's quantization formalism
\cite{Giv}. 
Okounkov and Pandharipande
\cite{OP} proved Virasoro conjecture for smooth projective curves.
For the toric bundles,
Coates, Givental and Tseng \cite{CGT} proved that
the Virasoro constraints for the total space are equivalent to those for
the base. 
The first author of this paper reduced  the
genus-one Virasoro conjecture to the
$L_1$ constraint on the small phase space
\cite{Liu}.
Guo, Zhang and Zhou \cite{GZZ} proved the
genus-one constraints for smooth Fano complete intersections in
projective space with insertions restricted to ambient cohomology.
A recent preprint \cite{OAI} by OpenAI proposed a proof for
smooth complete intersections in projective space in all genera
and with arbitrary insertions.

In this paper we consider the Virasoro conjecture for an arbitrary smooth projective variety.

\begin{maintheorem}\label{thm:full}
Let $X$ be a smooth complex projective variety and let $\cZ_X$ be
the generating function of descendant Gromov--Witten invariants of $X$ of all genera. 
For the Virasoro operators given in
Section~\ref{sec:op}, we have
\begin{equation}\label{eq:goal}
                     L_m\cZ_X=0,\qquad m\geq-1.
\end{equation}
\end{maintheorem}

The string equation and the Virasoro commutation relations reduce
\eqref{eq:goal} to $L_2\cZ_X=0$.
In Section~\ref{sec:geo} we express the vanishing of each
positive-genus coefficient of $\cZ_X^{-1}L_2\cZ_X$ as an identity
between an integral on the universal curve and a sum over nodes. We compare the two terms by evaluating
a single trace, first on the universal curve and then on the partial
normalization at a node.

\section*{Declaration on the use of artificial intelligence}
\addcontentsline{toc}{section}{Statement on the use of artificial intelligence}

Between September
and December 2026, the second author asked ChatGPT to explore approaches
to the Virasoro constraints, work out the details of the arguments,
and look for gaps in successive drafts.
The discussion began with the first author's
reduction \cite[Theorem~0.2]{Liu} of the genus-one Virasoro conjecture. 
Calculations for surfaces and Fano
threefolds helped identify the initial values left undetermined by
the recursion relations. In November 2026, the second author asked
ChatGPT to seek a direct geometric derivation of the identity on the
small phase space. Once the genus-one argument was in place, the main idea extended
quite readily to arbitrary genus. In December 2026, the second author
asked ChatGPT to work out this extension and to allow odd insertions.

ChatGPT (OpenAI) first generated the entire manuscript, including all
mathematical arguments. The authors then revised the abstract
and the introduction. The authors
have not yet independently verified the mathematical arguments.
Much work has to be done to fully understand proofs generated ChatGPT.
This will be given in a future work.

\section{Conventions and operators}\label{sec:op}

Let $X$ be connected and smooth projective over $\C$,
$n=\dim X$, $c=c_1(TX)$, and $\beta$ an effective integral curve
class. Write $v=(1-g)(n-3)+\int_\beta c$.
Let $\cM_{g,k}(X,\beta)$ be the stack of maps $f$ from connected
projective nodal curves of arithmetic genus $g$ to $X$, with $k$
distinct smooth labeled markings and $f_*[C]=\beta$. Stability means
that the automorphisms preserving the markings and the map form a
finite group. Write $\ev_i$ for evaluation at mark $i$ and $\psi_i$
for the first Chern class of the cotangent line at this mark.
We use the ordinary virtual class of
\cite[Theorem~6]{Beh}, with its virtual pullback under forgetting a
mark and its splitting along a specified node. Its virtual dimension is $r=v+k$.
Set
\[
 \left\langle\prod_{i=1}^k\tau_{a_i}(x_i)\right\rangle_{g,\beta}
  =\int_{[\cM_{g,k}(X,\beta)]^\vir}
              \prod_{i=1}^k\psi_i^{a_i}\ev_i^*x_i.
\]
An unstable invariant or a negative descendant is zero. A disconnected
target is treated on each connected component, since a connected
source maps to one component and the pairing is an orthogonal sum. With
$H=H^*(X,\C)$ let $\eta(x,y)=\int_X x\cup y$. We take a Hodge
basis $\gamma_\alpha$ and its right dual
$\eta(\gamma_\alpha,\gamma^\rho)=\delta_\alpha^\rho$.
For $x\in H^{p,q}$ put $|x|=p+q\bmod 2$, $\mu x=(p-n/2)x$,
$b_x=p+(1-n)/2$ and $s=(3-n)/2$. We write $\mu_\alpha,b_\alpha$
for the corresponding numbers. Our diagonal is
\begin{equation}\label{eq:diag}
 [\Delta_X]=\sum_\alpha(-1)^{|\gamma_\alpha|}
        \gamma_\alpha\otimes\gamma^\alpha
       =\sum_\alpha\gamma^\alpha\otimes\gamma_\alpha.
\end{equation}
Indeed the first expression acts on $x$ as
$\sum_\alpha(-1)^{|\gamma_\alpha|}\gamma_\alpha
\int_X\gamma^\alpha x=x$, and transposition gives the other expression.

Use variables of parity $|\gamma_\alpha|$ for the corresponding
basis vectors. Equivalently take an auxiliary exterior algebra and
use inputs of total even parity, multiplying each odd input by its
own odd scalar. Products in the tensor product with this algebra use
the Koszul rule. Coefficients are recovered by extracting the ordered
product of the scalars with the same sign on both sides. This permits
ordinary derivatives in total-even directions and keeps contractions
equal to \eqref{eq:diag}. Put $t(z)=\sum_{a\geq0}t_a z^a$,
$\mathbf q=t(z)-z1$ and
\[
 F_g=\sum_{k,\beta}\frac{Q^\beta}{k!}
       \left\langle\prod_{i=1}^k t(\psi_i)\right\rangle_{g,\beta},
 \qquad
 \cZ=\exp\Big(\sum_{g\geq0}\hbar^{g-1}F_g\Big).
\]
The Novikov ring consists of formal sums in curve classes, with
$Q^{\beta_1}Q^{\beta_2}=Q^{\beta_1+\beta_2}$ and only finitely many
terms below each bound on a fixed ample degree. This finiteness for
effective classes follows, for instance, by integrating a basis
of real two-forms representing cohomology against the curves. The
absolute value of each period is bounded by a constant times the
area for a fixed projective metric, by pointwise comparison on
complex lines. The integral lattice has only finitely many elements
in this bounded set modulo the finite torsion group. We interpret
normalized actions by logarithmic differentiation. We write $R_m$
for $\cZ^{-1}L_m\cZ$, put
$R_{m,g,\beta}=[\hbar^{g-1}Q^\beta]R_m$, and take a list coefficient by differentiating
in the indicated labeled directions at $t=0$.

For clarity we specify the operator convention, following
\cite[Sections~1--2]{Get} and the loop description of
\cite[Sections~1.2--1.4]{CGT}. On the Laurent space with residue
form $\Omega(f,g)=\Res_{z=0}\eta(f(-z),g(z))\,dz$, put
\[
 H_0=z\frac{d}{dz}+\mu+\frac12+\frac{M_c}{z},
 \qquad \ell_{-1}=z^{-1},\qquad \ell_m=H_0(zH_0)^m\quad(m\geq0).
\]
Here $M_u$ is cup product by $u$. The two summands of the
polarization have coordinates $\mathbf q_j z^j$ and
$\mathbf p_j(-z)^{-j-1}$, $j\geq0$, identified by $\eta$.
These operators are infinitesimally symplectic. Indeed $H_0$ is
skew for $\Omega$ by integration by parts and $\mu^*=-\mu$ for
$\eta$. The adjoint of multiplication by $z$ for $\Omega$ is $-z$.
For a block matrix $T=\left(\begin{smallmatrix}a&b\\d&-a^*\end{smallmatrix}\right)$
of such an operator use
\begin{equation}\label{eq:quant}
 \mathcal Q(T)=(a\mathbf q)\cdot\partial
       +\frac{\hbar}{2}\,b:\partial^2
       -\frac{1}{2\hbar}\langle d\mathbf q,\mathbf q\rangle .
\end{equation}
Here the colon contracts the two indices of the Hessian, and the
last pairing is the coordinate pairing of the two summands.
Set $L_m=\mathcal Q(\ell_m)$ except for
\[
 L_0=\mathcal Q(H_0)+
 \frac{1}{24}\left(s\chi(X)-\int_X c\,c_{n-1}(TX)\right)
\]
with $c_{-1}=0$. Thus $L_{-1}$ is the string operator. With these
signs $L_{-1}\cZ=L_0\cZ=0$ and
$[L_i,L_j]=(i-j)L_{i+j}$ by \cite[Sections~2.5--2.9,
Theorems~2.1--2.2]{Get}. The correction in $L_0$ uses the supertrace.

Define $P_{m,j}(x)=[w^j]\prod_{h=0}^m(x+h+w)$. Because
$[\mu,M_c]=M_c$, the operator $M_c/z$ commutes with
$z\,d/dz+\mu$. The commutator $[H_0,z]=z$ gives
\begin{equation}\label{eq:action}
 \ell_m(z^a x)=
 \sum_{j=0}^{m+1}P_{m,j}(a+b_x)z^{a+m-j}c^jx,\qquad a\in\Z .
\end{equation}
This formula fixes which input is graded when an index is raised.
For $m>0$, the block with two differentiations has one summand
for each $u,w,j\geq0$ with $u+w+j=m-1$. Its tensor, including
the scalar in \eqref{eq:quant}, is
\begin{equation}\label{eq:edge}
 \frac{\hbar}{2}\sum_\alpha (-1)^{w+1+|\gamma_\alpha|}
 P_{m,j}(b_\alpha-w-1)
 \big(\tau_u(c^j\gamma_\alpha)\otimes\tau_w(\gamma^\alpha)\big).
\end{equation}
Indeed apply \eqref{eq:action} to $(-z)^{-w-1}\gamma_\alpha$.
A tensor of insertions means contraction with the ordered second
derivative. For $m=1,2$ this reproduces \cite[(12), (15)]{Liu}
with the super diagonal.

For a nonzero coefficient of $R_{m,g,\beta}$ with
$x_i\in H^{p_i,q_i}$ it is necessary that
\begin{equation}\label{eq:dim}
 \sum_i(p_i+a_i-1)=\sum_i(q_i+a_i-1)=v-m.
\end{equation}
The linear term adds $m$ to each total index. Acting on the
shift $-z1$ adds $m+1$ and one marking. The extra pair in
\eqref{eq:edge} adds $n+m-1$ to each index, and the sum of the
dimensions after cutting is $r+n-1$. The multiplication term of
\eqref{eq:quant} contributes only in genus zero. This proves
\eqref{eq:dim} for $g\geq1$.

Write $\pi$ for the map forgetting the last mark $*$ and stabilizing,
provided the remaining data are stable. The source is the universal
curve of the remaining maps. Let $S_i$ denote its section at the
$i$th mark, $K=c_1(\omega_\pi)$, and $\psi_i'$ the class upstairs.
We use
\begin{equation}\label{eq:psi}
 \psi_i'=\pi^*\psi_i+S_i,\qquad
 S_i^2=-\pi^*\psi_i S_i,\qquad
 \psi_*=K+\sum_i S_i,\qquad \psi_*S_i=0.
\end{equation}
The first is \cite[Section~1.2, (2)]{GKP}. The normal line to a
section is the dual cotangent line, giving the second. The extra
mark has the relative cotangent line away from the sections and
the nodes. When it meets a section, take a coordinate $w$ centered
at the old mark and write $w=t$ for the new mark. On the inserted
component $w=tu$, so $dw=t\,du$ on the fibers. The correction is
one copy of the section. One can compute this on smooth parameter
charts of prestable curves before pullback, where the node locus
has codimension two in the universal curve. This proves the third
formula, and restriction gives the last. See also
\cite[proof of Proposition~2, (16)]{FP}.

\section{The integral on the universal curve}\label{sec:geo}

Fix $g\geq1$, $m\geq1$ and a list satisfying \eqref{eq:dim}.
Assume the underlying numerical type is stable, that is, $\beta\ne0$
or $2g-2+k>0$. The case $g=1$, $k=0$, $\beta=0$ cannot satisfy \eqref{eq:dim}.
Write $M=\cM_{g,k}(X,\beta)$, $\pi:\mathcal C\to M$ for the universal
curve, $f:\mathcal C\to X$ for its map and $s_i$ for the marked
sections, also regarded as divisors. Put
\[
 \Gamma=\prod_i\psi_i^{a_i}\ev_i^*x_i,\qquad
 d_i=p_i+a_i-1,\qquad C=f^*c,\qquad K=c_1(\omega_\pi).
\]
We use the relative dualizing line $\omega_\pi$ without markings.
Define rational divisor classes and a homogeneous polynomial by
\[
 D=C+sK-\sum_i d_i s_i,\qquad A_m=D+\frac m2 K,\qquad
 H_m(U,V)=\prod_{j=0}^m\big(U+(j-m/2)V\big).
\]
By \eqref{eq:dim} we have $\deg D=m$ and $\deg A_m=mg$ on each fiber.
In particular
\[
 H_m(A_m,K)=\prod_{j=0}^m(D+jK).
\]
When $D$ is the class of a line bundle, the product on the smooth
locus of $\pi$ is the top Chern class of its relative bundle of jets
of order $m$. Indeed the kernel of truncation from order $j$ to
$j-1$ consists of the degree $j$ Taylor coefficient, with line
factor $\omega_\pi^j$. We use the polynomial on the whole curve,
so no choice of a square root of $\omega_\pi$ is needed.

For a polynomial $W=W(b,\psi_+,\psi_-,c_+)$ define
$\cB_{\rm irr}(W)$ on $Y=\cM_{g-1,k+2}(X,\beta)$ by
\[
 \sum_\alpha(-1)^{|\gamma_\alpha|}
 \int_{[Y]^\vir}\Gamma\,
 W(b_\alpha,\psi_+,\psi_-,\ev_+^*c)\,
 \ev_+^*\gamma_\alpha\,\ev_-^*\gamma^\alpha.
\]
Here $+,-$ are the two new marks. Define $\cB_{\rm sep}(W)$ by
summing the same expression over products
\[
 \cM_{h,I\cup\{+\}}(X,\beta_+)
 \times\cM_{g-h,I^c\cup\{-\}}(X,\beta_-)
\]
with stable factors, $\beta_++\beta_-=\beta$ and all ordered
choices of $h,I,\beta_+,\beta_-$. Use the product virtual class and
keep the factors of $\Gamma$ in their original order after pulling
them back from the two factors. This accounts for the signs from
permuting odd classes. Set $\cB=\cB_{\rm irr}+\cB_{\rm sep}$.
There is no factor of $1/2$ in $\cB$.

\begin{proposition}\label{prop:geocoeff}
The labeled coefficient of $R_{m,g,\beta}$ equals
\begin{equation}\label{eq:geocoeff}
 -\int_{[M]^\vir}\Gamma\,\pi_*H_m(A_m,K)-\frac12\cB(W_m),
\end{equation}
where
\[
 W_m=\sum_{u+w+j=m-1}(-1)^w P_{m,j}(b-w-1)
                      \psi_+^u\psi_-^w c_+^j .
\]
The indices in the sum are nonnegative. Pushforward of a polynomial
on $\mathcal C$ acts on a cycle by flat pullback, intersection and
proper pushforward.
\end{proposition}

\begin{proof}
The second derivative of the exponential gives a connected second
derivative in genus $g-1$ and products of first derivatives in the
two genera summing to $g$. Applying \eqref{eq:edge} gives exactly
$-\cB(W_m)/2$.

For the linear part of \eqref{eq:action} use the forgetful map
$\cM_{g,k+1}(X,\beta)\to M$, identified with $\pi$, and the
virtual pullback of \cite[Theorem~6, Axiom~IV]{Beh}.
See also \cite[\S1.2, (2)]{GKP} and \cite[proof of Proposition~2, (16)]{FP}.
Write $\psi_i'$ for the old cotangent classes before forgetting, and
$\psi_*$ for the last one. We use \eqref{eq:psi} in the form
\[
 \psi_i'=\pi^*\psi_i+s_i,\qquad \psi_*=K+\sum_i s_i,\qquad
 s_i^2=-s_i\pi^*\psi_i,\qquad s_i\psi_*=0 .
\]
For $a_i>0$ the power $(\psi_i')^{a_i}$ is
$\pi^*\psi_i^{a_i}+s_i\pi^*\psi_i^{a_i-1}$. Distinct sections are
disjoint. Thus each correction from an old marking in the term
coming from $-z1$ is zero unless the new insertion is $\tau_0(c^{m+1})$.
In this case it cancels the term $\tau_{a_i-1}(c^{m+1}x_i)$
arising at the $i$-th label, since $P_{m,m+1}=1$.

Put $F_m(U,V)=\prod_{j=0}^m(U+(s+j)V)$ and $c_i=\ev_i^*c$.
The remaining contribution of the shift is
$-\pi_*F_m(C,K+\sum_i s_i)$ paired with $\Gamma$.
The contribution at label $i$ is the polynomial
\[
 \sum_{j=0}^m P_{m,j}(s+d_i)c_i^j\psi_i^{m-j}
 =\frac{F_m(c_i+d_i\psi_i,\psi_i)-c_i^{m+1}}{\psi_i}.
\]
This division is in a polynomial ring. For any polynomial $F$,
expansion in the disjoint sections gives
\[
 \pi_*\left(F(C,K+\textstyle\sum_i s_i)
       -F(C-\textstyle\sum_i d_i s_i,K)\right)
 =\sum_i\frac{F(c_i+d_i\psi_i,\psi_i)-F(c_i,0)}{\psi_i}.
\]
In fact one restricts the coefficient of each positive power of $s_i$
to $s_i$, where $K=\psi_i$, and replaces $s_i^j$ after pushforward
by $(-\psi_i)^{j-1}$. Taking $F=F_m$ proves \eqref{eq:geocoeff}.
\end{proof}

For $m=1,2$ write $\mu=b-1/2$ in the cut polynomials and put
$P(b)=b^3-b$. The vanishing of the corresponding coefficients is
equivalent, respectively, to
\begin{align}
 0&=\int_{[M]^\vir}\Gamma\,\pi_*(A_1^2-K^2/4)
             +\tfrac12\cB(\mu^2-1/4), \label{eq:L1}\\
 0&=\int_{[M]^\vir}\Gamma\,\pi_*(A_2^3-A_2 K^2)
    +\tfrac12\cB\big(P(b)\psi_++P(1-b)\psi_-+(3b^2-1)c_+\big).
    \label{eq:L2}
\end{align}
The lists in these equations have different degrees as prescribed
by \eqref{eq:dim}. In \eqref{eq:L2} we denote the integral
by $I_2$ and the ordered sum $\cB(W_2)$ by $B_2$, so that the
equation reads $I_2+B_2/2=0$.

\section{Complexes and the cofactor map}\label{sec:cof}

\subsection{Derived conventions}

We use cohomological grading, so that a bundle $B[-1]$ is in degree
one. We recall the conventions that matter for the calculation.
A derived affine chart is described over $\C$ by a commutative
differential graded algebra in nonpositive degrees up to
quasi-isomorphism. Its classical truncation is defined by the
degree-zero cohomology algebra. The derived intersection of two
affine charts over a third uses the derived tensor product of their
algebras. In particular the pullback of a Cartier equation $q$ is
represented by the two terms $[\cO(-\Delta)\xrightarrow{q}\cO]$
in degrees $-1,0$, even if the pulled-back function vanishes.
After this section, pullbacks, restrictions, pushforwards of complexes,
tensor products, and fiber products of derived stacks have their
derived meanings unless specified otherwise.

We work in the stable category of quasi-coherent complexes, retaining
the mapping spaces. A cofiber is the mapping cone and a fiber is the
cone shifted by $-1$. Giving a map to $\fib(U\to V)$ includes giving
a null-homotopy of the composite to $V$. A commutative square used
to form a map of cones includes its commutativity homotopy.
A perfect complex is locally a bounded complex of vector bundles.
Its Tor amplitude is contained in $[a,b]$ if its derived tensor
product with every discrete module has cohomology only in those
degrees. For a perfect complex one can test this on geometric
fibers, by splitting off invertible blocks from a local complex.
Its virtual rank is the alternating sum of the ranks.

Write $\LL_{Z/Y}$ for the relative cotangent complex, representing
$Y$-linear derivations of the structure sheaf of $Z$ into modules,
and $\TT_{Z/Y}=\LL_{Z/Y}^\vee$ when it is perfect. For a morphism
locally of finite presentation of derived Deligne--Mumford stacks,
quasi-smoothness means that $\LL_{Z/Y}$ is perfect of Tor amplitude
in $[-1,0]$. Locally it can be computed by factoring through the
derived zero locus of a section of a vector bundle $E$ on a smooth
$Y$-space $U$. The cotangent complex of this zero locus is
$[E^\vee|_Z\to\Omega_{U/Y}^1|_Z]$, with differential induced by the
section. See \cite[Section~2]{KR} for this local description.
We write $\LL_Z,\TT_Z$ for the absolute complexes, $\omega_Z=\det
\LL_Z$ for the virtual canonical line, and
$H^j(Z,B)=H^j(R\Gamma(Z,B))$ for hypercohomology. Traces on
$H^d(Z,\omega_Z)$ in virtual dimension $d$ are constructed in
Section~\ref{sec:trace}.

For the spaces of stable maps we use the enhancement of
\cite[Section~2.2, Definitions~2.4--2.6]{STV}. Over the stack
of prestable curves, take the derived relative space of maps from
the universal curve to $X$, impose the open stability condition,
and select the prescribed curve class. Its truncation is the classical
stack of Section~\ref{sec:op}. Relative to curves, the tangent complex
is the perfect complex $R\pi_*f^*TX$ of amplitude $[0,1]$. As the
curve stack is smooth, the absolute tangent complex has no degrees
above one. The degree $-1$ infinitesimal automorphisms vanish by
stability in characteristic zero. This gives quasi-smoothness.
The obstruction theory induced on the truncation is the ordinary
one \cite[Section~2.2, following Definition~2.6]{STV}. We continue
to take virtual integrals on the classical truncations.

\subsection{Cofactors in families}

For a perfect complex $B$ let $K^B=\det B^\vee$. We use graded
determinants, with the symmetry for ranks $e,f$ given by $(-1)^{ef}$.
Thus the determinant of a two-term complex $[B^0\to B^1]$ is
$\det B^0\otimes(\det B^1)^{-1}$. We use the additivity
isomorphisms for exact triangles and their compatibility with
filtrations, obtained by applying the determinant to algebraic
$K$-theory \cite[Theorem~3.9 and (24)]{Hel}.

\begin{lemma}\label{lem:cof}
Let $B$ be perfect of Tor amplitude in $[0,1]$ and virtual rank
$d\geq0$. There is a base-change compatible map
\[
 \cof_B:\bigwedge^d B^\vee\longrightarrow K^B .
\]
For $B=[B^0\xrightarrow{u}B^1]$ it evaluates $d$ rows
$h:B^0\to\cO^d$ by the determinant of $\binom{u}{h}$,
using the corresponding order for the determinant factors.
Write $d_B=\cof_B(1)$ when $d=0$.
If $B'\to B\to B''$ is an exact triangle of such complexes,
take first the $\rk B''$ rows pulled back from $B''$ and then
$\rk B'$ arbitrary rows. The result is the product of the cofactor
on $B''$ with the cofactor of the remaining rows restricted to $B'$,
under the graded determinant isomorphism with this order.
\end{lemma}

\begin{proof}
First work on the ordinary matrix charts of the stack of two-term
complexes. In rank zero the determinant of the differential gives
a section of $K^B$. It is compatible with changes of bases, with
chain isomorphisms, and with adjoining a summand
$[F\xrightarrow{\id}F]$. To compare two presentations at a point,
split off the invertible blocks there, shrinking the chart to keep
them invertible. The remaining complexes have zero differential at
the point. A quasi-isomorphism between them is an isomorphism in
both degrees there, hence near the point. This proves invariance
under equivalences. The determinant identifications used in splitting
are precisely the additivity isomorphisms above.

For a map $B\to\cO^d$ use the determinant section of its fiber.
A representative consists of the $d$ rows $h$. If an identity block of rank $l$ is added after $u$, moving
its rows past the $d$ input rows contributes $(-1)^{ld}$, which
is also the sign in the determinant identification of the fiber.
A homotopy changes
$h$ by rows through $u$, leaving the determinant unchanged. This
construction gives an alternating expression of degree one in each
row. To see that it gives a map of complexes, consider the stack
parametrizing one row. Locally it is
\[
 [(B^0)^\vee/(B^1)^\vee],
\]
where translation is by $u^\vee$. Its linear functions form the
complex $[B^0\to B^1]$. Indeed the degree-one part of the
cosimplicial functions for the action groupoid in degree $j$ is
$B^0\oplus(B^1)^{\oplus j}$, whose normalized complex has just these
two terms. For $d$ rows take the multidegree $(1,\ldots,1)$
and then the alternating summand. In characteristic zero this gives
$\bigwedge^d B$ with the graded symmetry. The section thus defines
a map $\bigwedge^d B^\vee\to K^B$.

For clarity, these charts compute the universal construction on
derived test bases. Locally choose a map $E^1[-1]\to B$ surjective
on $H^1$ of all geometric fibers and frame its cofiber $E^0$,
a bundle by the fiber criterion. The triangle gives a matrix
$E^0\to E^1$. The space of choices before framing is open in the
stack of sections of $(E^1)^\vee\otimes B[1]$, of amplitude
$[-1,0]$, hence has the smooth quotient charts just described.
For the triangle in the statement use a pair of matrices and a
map $B''\to B'[1]$. The latter parameter complex is concentrated
in degrees $-2,-1,0$. The degree-zero term is a smooth cover,
as the negative terms parametrize homotopies and homotopies between
them. More explicitly, the fiber over a represented point is given
by the negative terms shifted to end in degree zero, and the same
argument for the shorter complex ends with a vector bundle.
The resulting ordinary charts have independent matrix entries.
This description also works for the finite thickenings used in
Section~\ref{sec:transfer}.

On such a chart the middle differential is block triangular.
Expansion with the indicated rows proves the product formula.
These identities descend as maps. In fact on an ordinary chart a map
from a nonpositive complex to a discrete sheaf is determined by its
map on the zeroth cohomology sheaf, and the space of comparisons is
discrete. This applies on the iterated smooth charts as well.
Pulling back the resulting universal maps gives the asserted
identities over a derived base, including their action on
hypercohomology classes.
\end{proof}

We use the coherent realization of $H^{p,q}$ as $H^q(\Omega^p)$,
with $d\log$ representing the first Chern class and with the product
of the total Hodge complex. Equivalently, one keeps the exterior
degree as well as the cochain degree when permuting factors.
In particular all signs in passing between a tensor of insertions
and its cup product are fixed before applying the cofactor.

\subsection{Parameter stacks of curves and bundles}\label{subsec:paramstack}

We explain one base change convention used throughout the proof.
The parameter spaces for the local calculations will be ordinary
smooth stacks. We need their universal diagrams also for families
over a derived base. In particular, classifying a bundle by its
restriction to the classical truncation would not suffice.

\begin{lemma}\label{lem:params}
On the stack of prestable curves with disjoint smooth sections,
the relative derived stack of vector bundles of any fixed rank on
the universal curve is smooth and classical. The same holds for
finitely many such bundles. In particular we may use its universal
bundle to classify bundles on the pullback of the curve to a
derived base.
\end{lemma}

\begin{proof}
Work over a smooth affine chart $U$ of finite type over $\C$
in the stack of prestable curves \cite[Tag 0DSX]{Stacks}.
For the universal curve $C_U\to U$ use the relative mapping stack
with target $B\mathrm{GL}_e\times U$ for bundles of rank $e$.
This is an algebraic derived stack locally almost of finite
presentation by \cite[Example~4.3.3(1), Theorem~5.1.1]{HLP}.
Indeed $C_U$ is proper and flat, the target is of finite presentation
with affine diagonal, and a smooth affine chart of finite type
over $\C$ is excellent with a dualizing complex. These verify
the formal properness, Tor amplitude zero and base conditions of
that theorem. Its relative tangent at a bundle $E$ is
\[
               R\pi_*\mathcal End(E)[1]
\]
by \cite[Proposition~5.1.10]{HLP}. In fact the tangent of the
classifying stack pulls back to $\mathcal End(E)[1]$ by the
frame torsor triangle, and pairing with modules from the base
gives the displayed pushforward. This is perfect with amplitude
$[-1,0]$, since $\pi$ is a proper flat family of curves and
$\mathcal End(E)$ is locally free. On ordinary charts use
\cite[Tag 0E4U]{Stacks}, and for the derived statement one can
test the almost perfect cotangent complex on geometric fibers.
The latter test uses finite Tor amplitude, as is seen by choosing
successive finite free generators over a local connective ring,
minimal modulo its maximal ideal. A generator in a new degree
is needed only when the corresponding fiber cohomology is nonzero,
by Nakayama's lemma applied at each step.

For clarity, take a smooth derived affine atlas of this mapping
stack. The relative tangent of the atlas over $U$ has no positive
degrees on geometric fibers by the tangent triangle. Its cotangent
has no positive degrees since both the atlas and $U$ are derived
schemes. Thus the relative cotangent is a bundle in degree zero.
The classical truncation of the atlas is smooth over $U$.
Indeed the classical stack of bundles is formally smooth over
$U$ since the obstruction to lifting transition matrices through
a square-zero extension with ideal $J$ lies in
$H^2(C,\mathcal End(E)\otimes\pi^*J)=0$ over an affine test base.
To see this obstruction, lift the matrices on an affine cover.
Their defects on triple overlaps form an additive two-cocycle
with these coefficients, and a one-cochain correction restores
the cocycle equation. The vanishing follows from the cohomological
dimension of the fibers, or locally by covering the projective
curve family by the two affine complements of disjoint relative
hyperplane sections of high degree. Such sections can be chosen
over a neighborhood of a given fiber by taking two hyperplanes
with empty common intersection on it and using properness.
The atlas on the truncation is smooth over this classical stack.

The map from the restriction of the relative cotangent of the
atlas to that of its truncation is an isomorphism, since both
are bundles in degree zero and the degree-zero map is the
identity on ordinary differentials. Thus the relative cotangent
of the truncation immersion vanishes. A morphism of connective
algebras inducing an isomorphism on $\pi_0$ and with zero relative
cotangent is an equivalence, as in the last step in the proof of
\cite[Proposition~2.3.8]{KR}. This makes the atlas classical.
Its smooth nerve is then classical as well. The argument is
relative over every chart $U$, so it descends. Finite products
over the curve stack remain smooth and classical by flatness.
\end{proof}

In particular, the lines $L,\omega_\pi$ and the bundle $f^*TX$
used below define actual maps from the derived base to these
stacks. For the curve itself we use the family pulled back from
the stack of prestable curves in the definition of the derived
mapping stack. No lifting of a map from a truncated base is
required.

\section{The deformation complex of a pointed map}\label{sec:liftjet}

From now on $C$ denotes the universal curve and $D$ its relative
tangent complex. The divisor denoted by $C$ in Section~\ref{sec:geo}
will be written $f^*c$. The combinations $A_m$ of divisors retain
their meaning. The symbols $X,Y$ in formal Taylor expansions
denote scalar displacements. The target $X$ and the space $Y$ of
maps on the cut curve will always be specified separately.

\subsection{The map to deformations of the curve with a line bundle}
\label{subsec:liftjet}

Let $\pi:C\to M$ and $f:C\to X$ denote the universal curve and
map for the derived stable map stack with sections $s_i$.
All complexes and pullbacks in this construction are derived.
Write
\[
 D=\TT_{C/M},\qquad N_i=s_i^*D,\qquad
 V=f^*TX\oplus\bigoplus_i s_{i*}N_i .
\]
Here $N_i$ is a line bundle since $s_i$ lies in the smooth locus.
The identity $d\pi\,ds_i=\id$ gives the projection
$\nu_i:s_i^*\TT_C\to N_i$ onto the relative summand, with kernel
the image of $ds_i$. Use the same letter for its adjoint on $C$.
Set
\[
 b=(df,(-\nu_i)_i):\TT_C\longrightarrow V,\qquad
 N=\cofib(D\xrightarrow{\,b|_D\,}V),\qquad A=R\pi_*N.
\]
The following construction takes place on the original source curve,
including all its rational tails. We give the construction without imposing any evaluation quotients.

The map $b$ gives the comparison of triangles
\begin{equation}\label{eq:ksb}
 \begin{array}{ccccc}
 D&\longrightarrow&\TT_C&\longrightarrow&\pi^*\TT_M\\
 \Vert&&\downarrow b&&\downarrow u\\
 D&\longrightarrow&V&\longrightarrow&N .
 \end{array}
\end{equation}
Its adjoint $\TT_M\to A$ is an equivalence. We recall why the
particular arrow $u$ has this property. Both complexes are perfect,
so we can test the equivalence at geometric points. Over a fixed
unmarked prestable curve the map and the smooth disjoint markings
vary with tangent complex
$R\Gamma(f^*TX)\oplus\bigoplus_i N_i$.
This follows by differentiating the relative mapping stack of
\cite[Definition~2.4]{STV} and the open space of disjoint smooth
points. On this relative complex $b$ induces the identity. In fact
on the product with the fixed curve a horizontal vector has normal
projection equal to minus the motion of the section. On the quotient,
both triangles use the deformation complex $R\Gamma(D)[1]$ of the
unmarked source, and the comparison there is the identity by
naturality of the tangent triangle for the universal curve. This
proves the equivalence on the middle terms. Eliminating the marking
summands also gives the pointed presentation
\[
 N\simeq\cofib\left(D\left(-\sum_i s_i\right)
                 \xrightarrow{df}f^*TX\right)
\]
of \cite[\S2.2, after Definition~2.6]{STV}, since the fiber of
$D\to\bigoplus_i s_{i*}N_i$ is $D(-\sum_i s_i)$.

For the insertion $\tau_{a_i}(x_i)$ with $x_i$ of type $(p_i,q_i)$ put
$\ell_i=p_i+a_i$ and $d_i=\ell_i-1$. The line bundles needed below are
\begin{equation}\label{eq:effectiveline}
 L=f^*\det TX\otimes\cO_C\Big(-\sum_i d_i s_i\Big),\qquad
 \Lambda=L\otimes\omega_\pi
        \simeq\det N\otimes\cO_C\Big(-\sum_i\ell_i s_i\Big).
\end{equation}
Indeed $\det(s_{i*}N_i)=\cO_C(s_i)$ by the exact sequence
$\cO_C\to\cO_C(s_i)\to s_{i*}N_i$, and
$\det D=\omega_\pi^{-1}$ by the relative hypersurface presentation.
In particular $N$ has rank $n-1$. The correction by $\ell_i$ in
\eqref{eq:effectiveline} will come from the rows inserted into the
cofactor.

For a line bundle $B$ on a space $Y$, write
$\kappa(B):\TT_Y\to\cO_Y[1]$ for the boundary of the tangent
extension of its frame torsor. Explicitly, the middle complex
$\operatorname{At}(B)$ is the descent of the tangent complex of
$B^\times$ along $B^\times\to Y$, and the vertical summand is
identified with $\cO_Y$ by the infinitesimal scalar action.
Restriction of the extension for $L$ to $D$ defines
\[
 \mathcal A=\fib\big(D\xrightarrow{\kappa(L)|_D}\cO_C[1]\big).
\]
For frames $e_j=g_{ij}e_i$ and fiber coordinates $v_i=g_{ij}v_j$,
a lift of a derivation $\xi$ with vertical part
$m_i v_i\partial_{v_i}$ satisfies
$m_i=m_j+\xi(g_{ij})/g_{ij}$. This fixes the convention on
$\mathcal A$. The pair $(C,L)$ has a Kodaira--Spencer map
$\pi^*\TT_M\to\mathcal A[1]$ given by the boundary in the upper row
of \eqref{eq:kslift} below. Indeed the transitivity triangle for
$L^\times\to C\to M$ over $M$, followed by descent of the tangent
triangle for $L^\times\to M$, gives precisely this row. The same
description on the universal curve with its universal line bundle
pulls back by the classifying map of $(C,L)$, with the rightmost
arrow on tangent complexes induced by its differential.

\begin{proposition}\label{prop:kslift}
There is a map $\theta:N\to\mathcal A[1]$ such that
$\theta u$ is the Kodaira--Spencer map of $(C,L)$, with a
specified homotopy. Its composition with the symbol
$\mathcal A[1]\to D[1]$ is the boundary $N\to D[1]$ in
\eqref{eq:ksb}. These comparisons are compatible with tensoring by
a vector bundle on $C$ and with base change of the triangles.
\end{proposition}
\begin{proof}
First construct $a:V\to\cO_C[1]$ with a specified comparison
$a b\simeq\kappa(L)$. For the divisor $s_i$, its line with
canonical section defines a map to $[\mathbb A^1/\mathbb G_m]$.
The tangent of this quotient pulls back to the cone of
$\cO_C\to\cO_C(s_i)$, which is $s_{i*}N_i$ in degree zero
relative to the derived base, by the Cartier sequence. The
differential to this cone is $\nu_i$. In a local equation $z=0$
it is differentiation of $z$ modulo $z$, and it kills the tangent
of the section by restriction of the canonical section to zero.
Let $\partial_i:s_{i*}N_i\to\cO_C[1]$ be the differential for
forgetting the canonical section, with the vertical generator of
the frame torsor used above. Thus
$\partial_i\nu_i\simeq\kappa(\cO_C(s_i))$. This definition of
$\partial_i$ fixes the sign independently of the convention for
writing a mapping cone. Set
\[
 a=f^*\kappa(\det TX)\oplus\bigoplus_i d_i\partial_i ,
\]
where the component maps are summed in the common target.
The minus in $b$ and the tensor product description of $L$ give
the desired comparison. More precisely, tensor product and inversion
of frame torsors identify their infinitesimal scalar actions by
addition and negation. Differentiating the specified presentation
of $L$ gives a homotopy of maps on $\TT_C$, hence also its
restriction to $D$.

Put $B=\fib(a)$. Taking fibers of the maps to $\cO_C[1]$ on
$D,\TT_C,V$ gives a diagram of exact triangles
\begin{equation}\label{eq:kslift}
 \begin{array}{ccccc}
 \mathcal A&\longrightarrow&\operatorname{At}(L)&\longrightarrow&
       \pi^*\TT_M\\
 \Vert&&\downarrow&&\downarrow u\\
 \mathcal A&\longrightarrow&B&\longrightarrow&N\\
 \downarrow&&\downarrow&&\Vert\\
 D&\longrightarrow&V&\longrightarrow&N .
 \end{array}
\end{equation}
For example the cofiber of $\mathcal A\to B$ is $N$ since the
cofiber of the identity on $\cO_C[1]$ is zero. The right vertical
map in the upper square is $u$ because this identification of
cofibers is functorial in the entire diagram over $\cO_C[1]$.
Take $\theta$ to be the middle boundary. Naturality of boundaries
gives both assertions, including the homotopy with the upper
boundary. No rotation of one of the triangles relative to the
others is needed. Exactness of derived pullback and tensor product
gives the last assertion.
\end{proof}

In particular let $J$ be a vector bundle with quotient $J\to\cO_C$,
and let $U$ be a perfect complex on $M$. If
$w:\pi^*U\to N\otimes J$ projects to
$u\,\pi^*w_0$ for $w_0:U\to\TT_M$, then
$(\theta\otimes\id_J)w$ projects to the Kodaira--Spencer map
applied to $\pi^*w_0$. Its symbol is computed using the boundary
of the lower triangle in \eqref{eq:ksb} on every row. At a node
$xy=q$, the relative tangent complex is
$[\cO_C^2\xrightarrow{(y,x)}\cO_C]$ in degrees zero and one.
After restriction to the node the degree-one quotient is the
smoothing line. Thus projecting the symbol to that line after the
shift gives exactly the smoothing projection of $N$, also when
the equation $q=0$ is pulled back in the derived sense.

\section{The cofactor with descendant insertions}\label{sec:psirows}

We leave all evaluation and cotangent conditions out of the
deformation complex. Instead we insert their differentials directly
into the cofactor. This makes it possible to use a shifted row for
each copy of a cotangent class.

\subsection{The two rows at a marking}

Write $S=\sum_i s_i$, $E=f^*TX$, $E_i=s_i^*E$ and $N_i=s_i^*D$,
where $D=\TT_{C/M}$. We use the pointed presentation
\[
 N=\cofib\left(D\xrightarrow{(df,-\mathrm{res})}
         E\oplus\bigoplus_i s_{i*}N_i\right)
 \simeq\cofib\left(D(-S)\xrightarrow{df}E\right).
\]
The second presentation follows by taking the fiber of restriction
to the markings in the first one. The identification
$A=R\pi_*N\simeq\TT_M$ uses the Kodaira--Spencer map of the family, as in
\eqref{eq:ksb}.

\begin{lemma}\label{lem:psirows}
There are maps of complexes on $C$
\[
 \epsilon_i:N\longrightarrow s_{i*}E_i,\qquad
 \rho_i:N\longrightarrow s_{i*}\cO_M[1]
\]
which after pushforward give $d\ev_i$ and the differential of
the classifying map of $s_i^*\omega_\pi$, respectively.
The maps commute with derived pullback of the pointed family.
\end{lemma}

\begin{proof}
On the first presentation the evaluation map is induced by
$(v,(u_j))\mapsto v|_{s_i}+df(u_i)$, using the restriction
square of $df$ for the null-homotopy on $D$. In the second
presentation it is restriction on $E$ with the factor $-S$
providing the null-homotopy. Under the Kodaira--Spencer map this
is the differential of $f s_i$.

To describe the cotangent row, let
\[
 B_S=\fib\left(\TT_C\longrightarrow\bigoplus_i s_{i*}N_i\right),
\]
where the map is the normal projection along each section.
There is a triangle
\[
 D(-S)\longrightarrow B_S\longrightarrow\pi^*\TT_M
             \xrightarrow{\partial}D(-S)[1].
\]
The map $B_S\to E$ induced by $df$ gives the pointed
Kodaira--Spencer arrow $\pi^*\TT_M\to N$. Its composite with
$N\to D(-S)[1]$ is $\partial$, by the map of triangles.
We identify the restriction of this last boundary at $s_i$.

A Cartier section $s_i$ defines a morphism from $C$ to
$[\mathbb A^1/\mathbb G_m]$ by its line and defining section.
The differential is the normal projection, since the target
tangent complex pulled back to $C$ is
$[\cO_C\to\cO_C(s_i)]$ in degrees $-1,0$, representing $s_{i*}N_i$.
After derived restriction to $s_i$ it is
$\cO_M[1]\oplus N_i$, with zero differential.
All other section terms vanish there. Use $ds_i$ to split
$s_i^*\TT_C=\TT_M\oplus N_i$. The map to the second summand of
the target is the identity on $N_i$ and zero on $\TT_M$.
On $\TT_M$ the first component is $c_1(N_i)$, since the composite
classifies the pair $(N_i,0)$ and the projection to
$B\mathbb G_m$ forgets the section. Eliminating the identity
summand identifies $s_i^*B_S\to\TT_M$ with the fiber of
$c_1(N_i):\TT_M\to\cO_M[1]$. This computation gives the
identification of the boundary, including the choice of its sign.

Let $j_i:s_i^*D(-S)[1]\to\cO_M[1]$ be the identification of
the boundary targets just obtained, followed by the differential
of inversion on $B\mathbb G_m$. Then
$j_i s_i^*\partial=c_1(N_i^\vee)=\psi_i$. The required map
$\rho_i$ is the composite
\[
 N\longrightarrow D(-S)[1]\longrightarrow
 s_{i*}s_i^*D(-S)[1]\xrightarrow{s_{i*}j_i}s_{i*}\cO_M[1].
\]
We make the sign explicit in the frame convention of
Proposition~\ref{prop:kslift}. For a field $\Xi$ preserving the
mark, put $b_z=(\Xi z/z)|_{s_i}$ in a relative coordinate vanishing
at the mark. If $z'=u z$, then
$b_{z'}=b_z+\Xi(\log u)|_{s_i}$, where $\Xi(\log u)=\Xi(u)/u$.
The normal frame $\partial_{z'}$ equals $u^{-1}\partial_z$ on
the section. Thus $b_z$ has exactly the transition of the
infinitesimal scaling of a normal vector. Indeed the induced
action on the normal frame is the differential of the flow at
the section. The vertical field $z h(z)\partial_z$ acts on
that frame by $1+\varepsilon h(0)$ to first order in
$\varepsilon$. Inversion on the frame torsor yields
$-h(0)$ for the cotangent scaling, as used in $j_i$.
These formulas are the differential of the functorial action
on the normal line of the Cartier divisor, so they give the
same identification of extensions as the zero-section
calculation above. The constructions use maps of triangles,
restriction to a Cartier section and the splitting by its differential. These commute with derived pullback,
with the tangent data of the original family pulled back along
the base change.
\end{proof}

\subsection{The determinant after inserting the rows}

Let $P$ be a line on the family, trivial modulo a nilpotent
ideal on the base. Put $P_i=s_i^*P$ and
$A_P=R\pi_*(N\otimes P)$. This is perfect of Tor amplitude
$[0,1]$ and rank $r$ since this holds for $A$ on every
geometric fiber. Tensor Lemma~\ref{lem:psirows} with $P$ and
apply $R\pi_*$. We obtain
\[
 \epsilon_{i,P}:A_P\longrightarrow E_i\otimes P_i,\qquad
 \rho_{i,P}:A_P\longrightarrow P_i[1].
\]
In particular a cotangent row takes exactly the same line factor
as one holomorphic evaluation differential. There is no derivative
of a frame of $P_i$, since the map $\rho_i$ is $\cO_C$-linear
before twisting.

Let $x_i\in H^{q_i}(X,\Omega_X^{p_i})$ and let $a_i$ be the
descendant exponents. For $L_1$ put
\[
 \ell_i=p_i+a_i,\qquad d_i=\ell_i-1,\qquad
 \sum_i\ell_i=\sum_i(q_i+a_i)=r-1,\qquad T_P=\bigotimes_i P_i^{\ell_i}.
\]
Pull back $x_i$ by $\ev_i$ as a class with coefficients in
$\bigwedge^{p_i}E_i^\vee$ and use the $p_i$th exterior power
of $\epsilon_{i,P}$ to form a class on $A_P$ with coefficient
$P_i^{p_i}$. Multiply by $\rho_{i,P}^{a_i}$ and take the product
in label order, obtaining
\[
 \Gamma_P\in H^{r-1}
  \left(\bigwedge^{r-1} A_P^\vee\otimes T_P\right).
\]
All these products use the total Hodge grading. Equivalently the
piece of exterior degree $j$ is
$\Sym^j(A_P^\vee[-1])=(\bigwedge^j A_P^\vee)[-j]$.
The row $\rho_{i,P}$ has total degree two. Thus its power
is the ordinary cup power, with no factorial.
At $P=\cO_C$ this construction gives precisely the class
$\Gamma=\prod_i\psi_i^{a_i}\ev_i^*x_i$.

Define $\mathcal D_P=\det A_P\otimes T_P^{-1}$. Using the cofactor of
Lemma~\ref{lem:cof}, leave the first row free and insert
$\Gamma_P$ in the remaining rows. More explicitly the map
\[
 A_P^\vee[-1]\longrightarrow \mathcal D_P^\vee[-r+2(r-1)],
 \qquad u\longmapsto \cof_{A_P}(u\,\Gamma_P)
\]
gives by duality a morphism
\begin{equation}\label{eq:psiweight}
 w_P:\mathcal D_P\longrightarrow A_P[r-1].
\end{equation}
We use this transpose convention also when pairing with a shifted
free row. The inserted block has even total degree. Thus no
permutation of individual odd labels is involved when taking
the free row first. At the trivial twist, pairing \eqref{eq:psiweight}
with a one-form of cohomological degree one computes the cofactor
of its product with $\Gamma$, in the displayed order.
The adjoint of \eqref{eq:psiweight} is a map
$\pi^*\mathcal D_P\to N\otimes P[r-1]$ on the curve. All comparisons of
its jet coefficients retain this common shift.

The determinant used for changes of frame can be calculated by
the auxiliary perfect complex
\[
 Q=N\oplus\bigoplus_i s_{i*}\cO_M^{\oplus\ell_i}[-1].
\]
Indeed, in the fixed order of the summands determinant additivity gives
\begin{equation}\label{eq:psidet}
 \begin{gathered}
 \det R\pi_*(Q\otimes P)=\mathcal D_P,\qquad
 \rk Q=n-1,\qquad \rk R\pi_*Q=1,\\
 \det Q=\omega_\pi\otimes f^*\det TX
                      \otimes\cO_C\Big(-\sum_i d_i s_i\Big).
 \end{gathered}
\end{equation}
For the last equality, the resolution of a section gives
$\det(s_{i*}N_i)=\cO_C(s_i)$ and
$\det(s_{i*}\cO_M^{\oplus\ell_i}[-1])=\cO_C(-\ell_i s_i)$.
The two local frames of a line on the section in its length-one
resolution cancel. Also $\det D=\omega_\pi^{-1}$ by the relative
cotangent presentation at a node. The complex $Q$ is used only
for its determinant. The section in \eqref{eq:psiweight} takes
values in the actual twisted deformation complex.

Thus the line used for the Atiyah calculation is precisely
$\det Q\otimes\omega_\pi^{-1}=L$ of \eqref{eq:effectiveline}.
This explains why its coefficient at $s_i$ is $-d_i$, including
the full contribution of the descendant exponent.

\section{Vertical contraction and the inserted cofactor}
\label{sec:vertical}

We describe the contraction on a family of nodal curves in a form
which is natural for base change of the tangent triangle. We need
it in exterior degrees two and three. Write
\[
 D=\TT_{C/B}\longrightarrow P=\TT_C\longrightarrow Q=\pi^*\TT_B,
 \qquad \det D=\omega_\pi^{-1}.
\]
First we specify the morphism for this triangle and all its base
changes. For a complex $V$ put
$\mathscr S(V)=\Sym(V[-1])$, graded by symmetric degree,
called weight here. Its weight $b$ part is
$(\bigwedge^b V)[-b]$. Set $\mathscr D=\mathscr S(D)$.

\begin{lemma}\label{lem:vertical}
There is a natural contraction
\[
 \rho_{m+1}:\bigwedge^{m+1}P^\vee\longrightarrow
              \bigwedge^m Q^\vee\otimes\omega_\pi
\]
with vertical factor first. It restricts to ordinary contraction
on the universal smooth charts, with
$dx\wedge dy\mapsto dq\otimes dx/x$ at a node $xy=q$.
If $P,Q$ have tangent amplitude $[0,1]$, with $\rk Q=r\geq m$,
then for $\eta$ of exterior degree $m+1$ on $P$ and $\gamma$ of
exterior degree $r-m$ on $Q$,
\begin{equation}\label{eq:vertical}
 \cof_P(\eta\wedge\gamma)
  =\pm\cof_Q\big(\rho_{m+1}(\eta)\wedge\gamma\big)
\end{equation}
using $\det P^\vee=\omega_\pi\otimes\det Q^\vee$.
The sign is fixed by the orders of rows and determinant factors
and depends at most on $r,m$. This is an equality of maps of
complexes and applies to classes with nonzero cohomological degrees.
\end{lemma}

\begin{proof}
We use a graded $\mathscr D$-module map
\[
 \cO_C\otimes\det D[-1]\longrightarrow\mathscr D,
\]
where $\cO_C$ has the augmentation action and its indicated twist
is placed in weight one. On the ordinary universal curve the
complex of weight-preserving maps of this type is a line in
degree zero. To check this locally write
$D=[D^0\to D^1]$ with ranks $e,f$, $e-f=1$.
Put $R=\Sym(D^1[-2])$ with generators in weight one. Projecting
the product of two elements of $\mathscr D$ onto the top exterior
power of $D^0$ gives a perfect pairing over $R$ with values in
$R\otimes\det D^0[-e]$ with weight shift $e$. Indeed $\mathscr D$
is a finite free graded $R$-module on the exterior monomials,
and its differential decreases exterior degree in $D^0$.
Filtering by that degree computes derived Hom over $R$ by ordinary
Hom. Adjunction therefore reduces the calculation to
$R\mathcal Hom_R(\cO_C,R)$ with the indicated twist. The Koszul
resolution of the polynomial generators gives
$(\det D^1)^{-1}[f]$ in weight $-f$, proving the assertion.

Normalize the map by the inclusion of the relative tangent line
in weight one at smooth points. We check explicitly that it
extends. At $xy=q$ use $D^0=\langle e_x,e_y\rangle$, $D^1=\langle f\rangle$
in frames with differential $(y,x)$. Choose signs on the shifted
generators of $\mathscr D$ so that their differentials are
$d e_x=y f$, $d e_y=x f$. Resolve the augmentation by adjoining
$s_x,s_y$ in degree zero and $\tau$ in degree one, each in
weight one, with
\[
 ds_x=e_x-y\tau,\qquad ds_y=e_y-x\tau,\qquad d\tau=f .
\]
This is a free filtered resolution, as is also seen by replacing
$e_x,e_y$ by $ds_x,ds_y$ and contracting the three pairs of
generators. Use the frame of $\det D$ corresponding to $dx/x$
by duality. Place the resolution to the left of the source twist
$\det D[-1]$ so the map is a degree-zero left module map.
In this order its values are
\[
 1\longmapsto v=xe_x-ye_y,\qquad
 \tau\longmapsto-e_x e_y,
\]
and it vanishes on monomials containing $s_x$ or $s_y$.
The equations for $d$ verify the chain rule, using
$e_xv=-y e_xe_y$ and $e_yv=-x e_xe_y$. It gives the chosen
normalization on the smooth locus. The calculation of the complex
of maps shows that the extensions on smooth charts glue uniquely,
since the complement of the nodes is dense and the mapping
spaces on affine charts are discrete. Use derived pullback of this
map on every family.

Applying $\mathscr S$ to the cofiber description of $Q$ gives
$\mathscr S(Q)=\mathscr S(P)\otimes_{\mathscr D}^{\mathbf L}\cO_C$
by the free algebra property. Tensor the normalized module map
with $\mathscr S(P)$ and take weight $m+1$, placing the twist
first. The dual of the resulting map
$\det D\otimes\bigwedge^m Q\to\bigwedge^{m+1}P$ is $\rho_{m+1}$.
This construction is functorial for maps of triangles fixing
the relative complex. On the smooth scheme charts of the universal
curve it is the stated formula, since the latter is regular and
agrees on the smooth locus of the family.
For a smooth presentation of the base and an \'etale cover of
the pulled back curve, the map of tangent triangles on each
level of the nerve fixes $D$. Consequently the chart contractions
represent this same morphism on the stack, using the cotangent
descent calculation of Section~\ref{sec:picardtrace}. The density
argument just given is applied to the chart contractions, whose
source and target there are vector bundles.

To check \eqref{eq:vertical}, use the ordinary parameter charts
of two-term complexes with extension as in the proof of Lemma~\ref{lem:cof}. More explicitly for
$Q=[Q^0\xrightarrow{u}Q^1]$ the extension is given by an arbitrary
matrix $b:Q^0\to D^1$ and the differential on $P$ has blocks
$(d_D,b;0,u)$. These charts are smooth over the universal curve,
since $\mathcal Hom(Q,D[1])$ is nonpositive, and choosing a
representative for the extension amounts to taking its
degree-zero term. To see smoothness one lifts a cocycle locally
and observes that the remaining homotopies are parametrized
successively by the negative terms of the complex. This is the
same chart construction as in the proof of Lemma~\ref{lem:cof}.
The source of the two maps in \eqref{eq:vertical} is nonpositive
and the determinant target is a line in degree zero. Consequently
comparison on the charts has no higher ambiguity. It can be
checked on the free degree-zero generators, and for these it is
enough to check the matrix formula on the dense locus of smooth
points of the curve with $u$ surjective. Surjectivity is dense
because $\rk Q\geq0$ and $u$ is an arbitrary matrix. There the
claim is exterior contraction for a vector space with a given
line and a quotient. Equivalently expand the determinant along
the first vertical column, on which the rows from $\gamma$ are
zero. The block rule of Lemma~\ref{lem:cof} fixes the determinant
identification by the same order on all the presentation charts.
This proves the comparison before pullback, as required.
\end{proof}

\section{The two evaluations on a nodal curve}\label{sec:logjet}

We construct the lift of the contracted cofactor by evaluating at a
fixed point while the two divisors of a degree-zero twist move. We
keep the original curve, including all its rational components.
In particular the construction treats separating and nonseparating
nodes in the same way.

\subsection{The effective determinant and the displacement}

Use $Q$ and $\mathcal D_P$ from \eqref{eq:psidet}, and put
$d=n-1$, $\Lambda=\det Q=L\otimes\omega_\pi$.
Pullbacks of $\mathcal D_{\cO}$ to the curve will be implicit.
In \eqref{eq:psiweight} the free row comes first. The shift and
the inserted rows are the same for both evaluations below.

We first use the ordinary stack of prestable marked curves with
a rank $n$ bundle $E$, later pulled back with $E=f^*TX$.
For calculations of determinants on this stack use
\[
 Q^{\rm par}= E\oplus\bigoplus_i s_{i*}s_i^*\TT_{C/B}
       \oplus\TT_{C/B}[1]\oplus\bigoplus_i(s_{i*}\cO^{\ell_i})[-1]
\]
over a smooth chart $B$. The expression for $N$ as a cofiber
identifies the determinant for $Q$ with that for $Q^{\rm par}$ by
additivity, also after twisting and pushing forward. We take the
graded determinant with the conventions of Section~\ref{sec:cof}.
These identifications commute with restriction to a section and with
the normalization triangle. Indeed applying either operation to the
triangle defining $N$ gives two successive filtrations. The same
permutation of the graded factors occurs in the determinants for
$P$ and for $\cO$, so the symmetry signs cancel in their ratio.
All classes in the direct sum and their twists are perfect, and
proper pushforward preserves perfectness on the ordinary charts
\cite[Tag~0E4U]{Stacks}. To see base change one may use projective
curve charts, obtained by auxiliary smooth markings on every
component. The finite affine \v Cech complex computes the pushforward
and commutes with derived tensor product, since the curves are flat
over the charts. On the derived base the defining triangles then
give the same assertions for $N$ and $Q$.

The curve stack is smooth \cite[Tag~0DSX]{Stacks}. The smoothing
parameters of the nodes are independent, since the local-to-global
obstruction to prescribing them lies in the second cohomology
of the tangent sheaf of a curve. Prescribing a bundle adds smooth
parameters because $H^2(\operatorname{End} E)=0$. Thus on these
charts the total curve is regular, with local equation $xy=q$
at a node, where $q$ is a parameter. We use the following extension
property on the charts. Removing the locus $x=y=0$ leaves sections
of a vector bundle unchanged, by the intersection of the local
rings at codimension one on a normal scheme
\cite[Tag~0BCS]{Stacks}. This applies on any finite locally free
thickening over the total curve by taking its finite direct image.
It also applies on $C\times_B C$ with the node locus in the first
factor removed. Indeed this locus has codimension two by flatness,
and at a pair of copies of one node the equation is $xy=uv$,
a hypersurface regular in codimension one and hence normal by
Serre's criterion. At distinct nodes the two parameters are
independent. We extend isomorphisms of lines by extending both
directions. Uniqueness gives descent on smooth charts.

For $j=1,2$ write $p:E_j\to C$ for the following displacement space.
Over the smooth locus it is the order $j$ neighborhood of the
diagonal with first projection $p$ and second projection $h$.
In a coordinate $u$ we write $h=u+t$ and $t^{j+1}=0$.
Around $xy=q$ put $E_j=\Spec_C\cO_C[t]/(t^{j+1})$ locally and set
\[
             h=(e^t x,e^{-t}y).
\]
The maps lift uniquely on \'etale charts because they are specified
modulo the nilpotent ideal. On the complement of the node these
are coordinates on the usual displacement space, using $x$ or $y$
when the respective coordinate is invertible. The transition maps
of the finite free algebras extend by the extension property, as do
their inverses. The formulas for $h$ agree on overlaps by uniqueness
of regular functions, working locally at the common reduction.
At a node we write $u=\log x$ for this convention. The associated
differential is $dx/x=-dy/y$ and differentiation is
$x\partial_x-y\partial_y$. Only Taylor coefficients are used, so
no logarithm of a nonunit is evaluated. The graded pieces of the
ideal filtration of $p_*\cO_{E_j}$ are $\omega_\pi^i$,
$0\leq i\leq j$.

On the curve over $E_j$ let $P=\cO(p-h)$ when the center is smooth.
At the node use coordinates $(u,v)$ in the second copy of the curve
with $uv=q$. Use the frame $1$ off the common reduced graph. Near
the graph glue a frame $R$ by the formula
\begin{equation}\label{eq:logR}
 R=\frac{u-e^t x}{u-x}=e^t\frac{v-e^{-t}y}{v-y}.
\end{equation}
The expressions are used on the respective opens where the
denominators are invertible. They coincide on the overlap by
$uv=xy$, and are units since they reduce to $1$. In \'etale
coordinates one shrinks around the graph to remove the other
components of the inverse image of the diagonal. The frame
restricts to a generator of $\cO(p-h)$ at every smooth center.
Hence the isomorphisms on the overlaps of these constructions
extend and satisfy the cocycle by the extension property on the
fiber product. At $t=0$ we have the specified trivialization of $P$.
The involution $\iota$ on $E_1$ sending $t$ to $-t$ gives
\begin{equation}\label{eq:logPfirst}
              P^{-1}|_{E_1}\simeq\iota^*P .
\end{equation}
Indeed the rational frames $1$ agree, and replacing $t$ by $-t$
in \eqref{eq:logR} gives $R^{-1}$ modulo $t^2$.

\subsection{The bundle of coefficients}

For a point $z=p$ or $h$, put $P_z=z^*P$. On $E_2$ we have
\begin{equation}\label{eq:logdet}
 \mathcal D_P\,\mathcal D_{\cO}^{-1}
      \simeq \Lambda_p\Lambda_h^{-1}P_p^d,\qquad
 \mathcal D_{P^{-1}}\mathcal D_{\cO}^{-1}
      \simeq \Lambda_h\Lambda_p^{-1}P_h^{-d}.
\end{equation}
For smooth centers compare $Q^{\rm par}(-h)$ with $Q^{\rm par}$
and $Q^{\rm par}(p-h)$. The quotient terms are the derived
restrictions at $h$ and $p$, the latter tensored with $P_p$.
Taking their determinants proves the first identity, and exchanging
the sections gives the second. This works when either section meets
a marking, since we tensor the two divisor sequences with a perfect
complex. At $p=h$ the sequences coincide and give the identity
comparison. Extend both formulas on the ordinary charts before
pullback, using the extension property on $E_2$.

Consider the two lines on $E_2$
\[
 \mathcal R_+=P_p\,\mathcal D_{\cO}\,\mathcal D_P^{-1},
 \qquad
 \mathcal R_-=P_p^{-1}\,\mathcal D_{\cO}\,\mathcal D_{P^{-1}}^{-1}.
\]
By \eqref{eq:logPfirst} the second line restricts to the pullback
of the first along $\iota$ at order one. In particular we can take
the fiber product
\[
 J' =p_*\mathcal R_+
     \mathop{\times}_{p_*(\mathcal R_+|_{E_1})} p_*\mathcal R_- ,
\]
using this involution in the second arrow. Both restriction maps
are surjections of vector bundles. Thus this is also a homotopy
fiber product, locally free of rank four and preserved by arbitrary
derived pullback.

We describe the frames in this fiber product. For a smooth
coordinate $u$ at the center and $v$ in the second copy use the
generator $(v-u-t)/(v-u)$ of $P$, together with one frame of
$\Lambda$ at both sections in \eqref{eq:logdet}.
In a logarithmic coordinate the corresponding generators at the
sections are
\begin{equation}\label{eq:loggenerators}
 R_{\log,p}=R|_p\,e^{-t/2}S(t)^{-1},\qquad
 R_{\log,h}=R|_h\,e^{-t/2}S(t),\qquad S(t)=2\sinh(t/2)/t .
\end{equation}
Indeed at $x\ne0$ the logarithmic generator is
$(\log(u/x)-t)/\log(u/x)$. Divide $R$ by this generator and cancel
the local equations at $x$ and $e^t x$, respectively, obtaining
$(e^t-1)/t$ and $te^t/(e^t-1)$. This calculation uses series in the
difference of two coordinates and holds in the formal neighborhood
of the graph. The displayed frames extend across the node.

In these frames the comparison at order one has scalar $1$ after
$t\mapsto-t$. To check this for the determinant, take a smooth
center $z$ and two points $z+\epsilon,z+\eta$ over
$(\epsilon,\eta)^2=0$. Their difference line is identified with
that for $z,z+\eta-\epsilon$ using the rational frames $1$.
Indeed the ratio of the two equations is
$1-(\eta-\epsilon)/(v-z)$ off the graph, for either presentation.
Compare the two determinant frames from \eqref{eq:logdet} under
this isomorphism. They agree when $\epsilon=0$ and when
$\epsilon=\eta$, the latter by the identity comparison on the
diagonal. A scalar over this first-order ring which is $1$ on these
two lines equals $1$ throughout. Taking $\eta=0$ proves the claim
for the opposite displacement. The frames at the output point
agree by the same ratio of equations. The claim extends to every
center before derived pullback.

Thus the two components of a section of $J'$ are written
\[
 w+t w_1+t^2w_2^+,\qquad w-t w_1+t^2w_2^- .
\]
For a change of coordinate $u_j=f(u_i)$ and of frame of $\Lambda$
by $e_j=g e_i$, use primes for relative derivatives in $u_i$.
Write
\[
 k=f''/f',\quad a=g'/g-\tfrac{d-1}{2}k,\quad
 \alpha=\tfrac{3-d}{2},\quad l=a-\alpha k,\quad
 \mathcal S_f=k'-k^2/2 .
\]
In log coordinates $f'$ denotes the ratio of the dualizing frames.
With $z=u_i(p)$ and $F=(f(z+t)-f(z))/(tf'(z))$, the factors
converting from frame $j$ to $i$ are
\[
 \frac{g(z+t)}{g(z)}F^{1-d},\qquad
 \frac{g(z)}{g(z+t)}
 \left(\frac{f'(z+t)}{f'(z)}\right)^d F^{-1-d}.
\]
This follows from \eqref{eq:logdet} because the factors for $P_p$
and $P_h$ are respectively $F$ and $f'(z+t)/(Ff'(z))$. The formulas
are regular in the logarithmic charts, where they follow by
restriction to the smooth centers. In the calculation of $F$ one
takes the third Taylor coefficient of the coordinate change before
dividing by $t$.

After identifying the line factors $\omega_\pi^j$ for coefficients
of order $j$, the transitions are
\[
 \begin{aligned}
 w_{1,i}&=w_{1,j}+a w,\\
 w_{2,i}^{\pm}&=w_{2,j}^{\pm}+(a\pm k/2)w_{1,j}
       +\left(\frac{a^2\pm a'}2+\frac{d\mp1}{12}\mathcal S_f\right)w .
 \end{aligned}
\]
Indeed $[t^2]\log F=k'/6+k^2/24$, and the linear term in the second
component is $-w_1$. The projection
\[
 w_2=\frac{d-2}{2}w_2^++\frac{4-d}{2}w_2^-
\]
therefore defines a bundle quotient $J'\to J$ of rank three with
\begin{equation}\label{eq:logtransition}
 w_{2,i}=w_{2,j}+l w_{1,j}+b w,\qquad
 b=a^2/2-\alpha a'+\mathcal S_f/4 .
\end{equation}
In particular the transitions of $J$ only require the pair
$(C,L)$ with $L=\Lambda\otimes\omega_\pi^{-1}$. All the data defining
this quotient are pulled back from the ordinary stack of such pairs.

\begin{proposition}\label{prop:globaljet}
On the derived stable map family there is a morphism
\begin{equation}\label{eq:logW}
                 W:\mathcal D_{\cO}\longrightarrow N\otimes J[r-1]
\end{equation}
whose projection to the constant term is the adjoint of the
contracted cofactor for $P=\cO$.
\end{proposition}
\begin{proof}
Pull the two families of twists and the preceding line comparisons
to the derived base. The twisted pushforwards are perfect and retain
amplitude $[0,1]$, since at every geometric point the twist is
trivial. Take the adjoint of the contracted cofactor for each of
$P,P^{-1}$ and restrict both at the fixed point $p$. These give
maps from $p^*\mathcal D_{\cO}$ to $p^*N\otimes\mathcal R_\pm[r-1]$.
At order one the isomorphism \eqref{eq:logPfirst} of the twists
identifies all the rows under $\iota$. Functoriality in the twist
of the cofactor, the two adjunctions and restriction supplies a
specified homotopy of the resulting maps. Applying $p_*$ and the
projection formula gives a morphism to $N\otimes J'[r-1]$, since
tensoring with $N$ preserves finite homotopy limits. Projection to
$J$ gives \eqref{eq:logW}. Restriction to $t=0$ gives the stated
constant term. This argument uses the identification of the two
twists over the first thickening, so no extension of a morphism
between complexes across a closed locus of the derived base has
been used.
\end{proof}

\subsection{The comparison in the smoothing direction}

On the stack of ordered nodes choose the branch $y=0$ first.
Use its residue to trivialize $\omega_\pi$ at the node, with
$dx/x$ of residue $1$. Write $\nu:\widehat C\to C$ for the
partial normalization at this node. On the node the displaced
point stays fixed. The pullback of $P$ to the normalization has
a frame $1$ extending the rational frame away from the endpoints,
since \eqref{eq:logR} is $1$ on the punctured first branch and
$e^t$ on the punctured second branch at $x=y=0$. Thus the frame
\[
                p_t=e^{t/2}\cdot 1
\]
has values $e^{t/2}$ and $e^{-t/2}$ in the node frame $R$.
Use $p_t$ on the normalization and $R$ at the node to identify
$\mathcal D_P$ with $\mathcal D_{\cO}$ by the triangle
\[
 Q\otimes P\longrightarrow \nu_*\nu^*(Q\otimes P)
            \longrightarrow (Q\otimes P)|_{\rm node}.
\]
The node term is understood as a direct image, with derived
restriction. The triangle follows by tensoring the ordinary
normalization sequence on the ordered boundary and then making
derived base change. We call this the balanced identification.
Let $W_{\rm bal}(t)$ be the adjoint of the contracted cofactor at the node,
in this identification on its input and in frame $R$ on its
output. Thus $W_{\rm bal}(t)$ is a polynomial modulo $t^3$ of maps
$\mathcal D_{\cO}\to N|_{\rm node}[r-1]$.

\begin{proposition}\label{prop:jetbalanced}
In the local logarithmic frame the two components before taking
the quotient to $J$ are
\[
              S(t)^{1-d} W_{\rm bal}(t),\qquad
              S(t)^{-1-d} W_{\rm bal}(-t).
\]
In particular the second coefficient of \eqref{eq:logW} on this
chart is $[t^2]S(t)^{-3}W_{\rm bal}(t)$. This remains true after projecting
$N|_{\rm node}$ to the smoothing line by
$N\to\TT_{C/M}[1]$ and the node quotient.
\end{proposition}
\begin{proof}
It suffices to compare the input lines on the ordinary parameter
stack using $Q^{\rm par}$, as the output line is accounted for by
\eqref{eq:loggenerators}. Fix the node in the family and let the
center approach it on the first branch in the normalization,
with coordinates $x$ and $e^t x$ for the two points. On the
normalization the line of their difference extends at $x=0$
with both sections coinciding. In fact the generator near the
first endpoint is $(u-e^t x)/(u-x)$ and near the second it is
$e^t$ times the rational frame $1$. Gluing these two generators
at the endpoints gives exactly $P$, including at $x=0$. One
can work throughout in the formal disk in $x$ at the first
endpoint, with $t^3=0$.

For $x\ne0$ the divisor triangles of \eqref{eq:logdet} commute
with normalization because the two sections miss the chosen node.
Use one frame of $\Lambda$ near the node and use $R|_p$ as the
frame in the first formula of \eqref{eq:logdet}. The determinant
frame on $C$ is the corresponding frame on $\widehat C$ times the
inverse node determinant taken with rational frame $1$. This is
obtained by taking the normalization triangle of each term of the
divisor triangles. At the node $1=e^{-t}R$ while $x\ne0$, so the
inverse node determinant contributes $e^{dt}$ relative to $R$.
This last scalar is regular on the entire disk. At $x=0$ the
comparison on the normalization is the identity by coincidence
of the divisors, with $R$ equal to $1$ on their branch.
All these comparisons extend over the disk, since they are
equalities of sections of lines and $x$ is a nonzerodivisor,
also modulo $t^3$.

Replacing the normalization frame $1$ by $p_t$ changes its
determinant frame by $e^{(d+1)t/2}$, since the normalization
triangle gives $\chi(\nu^*Q^{\rm par})=1+d$. The input frame
using $R$ is therefore $e^{(d-1)t/2}$ times the balanced one.
For the inverse twist the factor is $e^{-(d-1)t/2}$ by the
same calculation with the two sections exchanged and generator
$R^{-1}$. The point on the normalization is smooth even when
the partial normalization is disconnected. Thus the calculation
applies to both types of nodes and allows arbitrary other nodes.

Finally change to the logarithmic generators. For the first
evaluation use \eqref{eq:loggenerators} at $p$ for both input
and output. For the second use the inverse generator at $h$ on
the determinant input and at $p$ on the output. The respective
factors are
\[
 \begin{aligned}
 e^{(d-1)t/2}(e^{t/2}S(t))^{-d}e^{t/2}S(t)&=S(t)^{1-d},\\
 e^{-(d-1)t/2}(e^{-t/2}S(t))^{-d}e^{-t/2}S(t)^{-1}&=S(t)^{-1-d}.
 \end{aligned}
\]
At the node the inverse twist with frame $R^{-1}$ has the same
gluing as the twist with parameter $-t$, by the two endpoint
values, including its balanced frame. These line comparisons
pull back to the actual family and act on the contracted maps
by functoriality. Since $S(t)=1+t^2/24$ modulo $t^3$, the weighted
average of the exponents is
\[
       \tfrac{d-2}{2}(1-d)+\tfrac{4-d}{2}(-1-d)=-3.
\]
Taking the quadratic coefficient proves the assertion. Projection
of the cofactor output is linear and preserves this calculation.
\end{proof}

\section{The quadratic class on the stack of curves with a line bundle}
\label{sec:picardtrace}

We compare the quadratic class with a connecting homomorphism
before imposing the equations for a map to $X$. The use of absolute
one-forms in this calculation determines the extension across the
node locus. In particular, no vanishing of a trace of a derivative
on an overlap is required.

Let $\pi:C\to B$ be the universal family on the stack of projective
prestable curves with a line bundle $L$. We may work on bounded
opens throughout. Write $\omega=\omega_\pi$, $K=c_1(\omega)$,
$M=c_1(L)+\alpha K$ for a rational number $\alpha$, and put
\[
 D=\TT_{C/B},\qquad P=\TT_C,\qquad
 \mathcal A=\operatorname{At}_{\rm rel}(L),\qquad
 \widetilde{\mathcal A}=\operatorname{At}_{P}(L).
\]
The last two complexes are the fibers of the relative and absolute
differentials of the classifying map of $L$ to $B\mathbb G_m$.
Thus on a smooth chart they describe invariant vector fields on
the frame bundle of $L$, with the equation of the curve retained
in the relative complex. Denote by $\kappa_L$ the last arrow in
\[
 \mathcal A\longrightarrow\widetilde{\mathcal A}
 \longrightarrow\pi^*\TT_B
 \xrightarrow{\kappa_L}\mathcal A[1].
\]
The stack of prestable curves is smooth \cite[Tag~0DSX]{Stacks}.
The obstruction to lifting the line bundle is in $H^2(\cO)$ of
a curve and vanishes. The smoothing parameters are independent,
since the obstruction to prescribing the local deformations of
the nodes lies in $H^2$ of the tangent sheaf. Hence near a chosen
node we have a chart $xy=q$ where $q$ is a smooth parameter on
the base. The singular locus $i:\Sigma\to C$ of the fibers is a
regular immersion of codimension two. Its map $j=\pi i$ to the base
locally has one Cartier branch $q=0$ for each distinguished node.
Let $\mathcal N$ denote the smoothing line on $\Sigma$, locally
the normal line to this branch. Write
\[
 \partial_j:Rj_*\mathcal N\longrightarrow\cO_B[1]
\]
for the sum of the Cartier connecting maps. The nodes here have
unordered branches.

We recall the transitions of the bundle $J$ needed below. Take
local frames $\omega_i$ of $\omega$ and $e_i$ of $L$, with
$\omega_j=f_{ij}\omega_i$, $e_j=g_{ij}e_i$. Let $v_i$ be the
vertical vector field dual to $\omega_i$, using the map from
relative differentials to the dualizing line. At $xy=q$ and
$\omega_i=dx/x=-dy/y$ this gives $v_i=x\partial_x-y\partial_y$.
On an overlap set
\[
 r=d\log g_{ij},\qquad t=d\log f_{ij},\qquad
 u=r+\alpha t,\qquad z=-\alpha u+t/4.
\]
These are \emph{absolute} one-forms. In the frame at $i$ put
\[
 a=u(v_i),\qquad k=t(v_i),\qquad l=r(v_i),\qquad p=z(v_i).
\]
The corresponding relative forms are obtained by multiplying
these coefficients by $\omega_i$. Throughout an overlap calculation
we express every tensor in the frame at $i$ before adding terms.
The entries of $J$ have line factors $\cO,\omega,\omega^2$ and
their transitions in this notation are
\begin{equation}\label{eq:picardjets}
 w_{0,i}=w_{0,j},\quad
 w_{1,i}=w_{1,j}+a w_0,\quad
 w_{2,i}=w_{2,j}+l w_{1,j}+b w_0,\qquad
 b=\frac{a^2}{2}+v_i(p)-\frac{k^2}{8}.
\end{equation}
Indeed $v_i(p)=-\alpha v_i(a)+v_i(k)/4$, giving the indicated
Schwarzian term in a coordinate frame. The transition law follows
also from $v_i(f_{ij}h)=f_{ij}^2v_j(h)+k f_{ij}h$ for a scalar $h$.
At a node all off-diagonal coefficients vanish since $v_i$ vanishes
there. The square of the residue at either branch trivializes
$\omega^2|_\Sigma$. We obtain projections $\operatorname{pr}_0:J\to\cO$
and $\operatorname{pr}_2:J|_\Sigma\to\cO_\Sigma$, the latter defined
only at nodes.

The map $\mathcal A[1]\to D[1]\to i_*\mathcal N$ is the smoothing
component, given in the presentation $D=[\cO^2\xrightarrow{(y,x)}\cO]$
by passage to the last term modulo $(x,y)$. Combine it with
$\operatorname{pr}_2$ to obtain
\begin{equation}\label{eq:picardsymbol}
 \sigma_2:(\mathcal A\otimes J)[1]\longrightarrow i_*\mathcal N.
\end{equation}
Write $\rho:\bigwedge^2\LL_C\to\pi^*\LL_B\otimes\omega$ for contraction
in the order vertical, horizontal. In absolute one-forms it sends
$\xi\wedge\eta$ to $(\xi(v_i)\eta-\eta(v_i)\xi)\omega_i$, with the
horizontal factor regarded as a base covector. At a node this sends
$dx\wedge dy$ to $dq\otimes dx/x$. This is the dual of the map
obtained by descending $v_i\wedge-$ through the relative tangent
complex, including the homotopy on its degree-one term
Lemma~\ref{lem:vertical}. In fact on the universal charts
the displayed formula agrees over the smooth locus and both maps
take their values in a vector bundle. We always pull back this map
itself, even to a base on which $q$ vanishes.

\begin{proposition}\label{prop:picardtrace}
Let $Q$ be a perfect complex on $B$. Suppose that
$h:\pi^*Q\to\pi^*\TT_B$ and $w:\pi^*Q\to(\mathcal A\otimes J)[1]$
satisfy $\operatorname{pr}_0w=\kappa_L h$. Then, as maps
$Q\to\cO_B[1]$, we have
\begin{equation}\label{eq:picardtrace}
 \Tr_\pi\left(\rho\left(\frac{M^2-K^2/4}{2}\right)h\right)
       =\varepsilon\,\partial_j\big(\sigma_2 w\big).
\end{equation}
On both sides adjunction precedes the displayed trace or boundary.
The sign $\varepsilon\in\{1,-1\}$ depends only on the fixed orders
in contraction, shifts and connecting homomorphisms. In particular
it is independent of genus, $\alpha$, $Q$ and the topological type
of the node. The formula holds after derived base change, using the
differential of the family on the new base in the hypothesis.
\end{proposition}

\subsection{An absolute lift}

We give the cochain calculation underlying the proposition.
Use a smooth presentation $U\to B$ and an \'etale cover $Y\to C_U$
with the indicated frames. Write $Y_\bullet$ and $U_\bullet$ for
the nerves over $C$ and $B$, respectively. Each $Y_a$ is \'etale
over $C_{U_a}$. The cotangent sequence for the frame torsor on
these charts is
\[
 0\longrightarrow\pi_a^*\Omega^1_{U_a}
 \longrightarrow\widetilde{\mathcal A}_a^\vee
 \longrightarrow\mathcal A^\vee|_{Y_a}\longrightarrow0 .
\]
Here the middle term uses absolute differentials on $Y_a$.
The sequence is exact even at $xy=q$ because
$dq=y\,dx+x\,dy$ gives an injection of the corresponding free
summand. In particular $\mathcal A^\vee$ is a sheaf before base
change.

We explain why these cochains compute the cotangent triangle
on the stack. With $b_a:Y_a\to C$, the cone of
$b_a^*\LL_C\to\Omega^1_{Y_a}$ is $\Omega^1_{Y_a/C}$ by
transitivity. The same cone occurs for the middle term of the
display, by trivializing the line, and for its first term by
\'etaleness over $C_{U_a}$. For each $p>0$ the totalization of
$Rb_{a*}\Omega^p_{Y_a/C}$ is zero, also after tensoring with a
fixed perfect complex from $C$. Indeed after smooth base change
by $Y\to C$ the covering has a section. Inserting the section as
an extra first vertex contracts the augmented complex of relative
forms. Its augmentation for $p>0$ is zero. Flat base change applies
at every level and the complexes are uniformly bounded below,
so only a finite truncation is needed in each cohomological degree.
We may make this argument with quasi-compact presentations on the
bounded opens. Descent for the terms pulled from $C$ now identifies
the totalized sequence with the dual triangle. The filtration on
exterior powers for transitivity gives the same calculation for
$\bigwedge^2\LL_C$ and $\bigwedge^3\LL_C$. The contracting
homotopy by the extra vertex works for every positive tensor
power of the relative forms and its symmetric summands, so it
also applies to the symmetric powers used below. Thus absolute transition differentials and
their cup products can be computed in this model. All cochains
below use the alternating differential with
$(\delta H)_{ij}=H_j-H_i$.

In a trivialization of $L$ let $m_i$ be the invariant covector
giving the infinitesimal change of the fiber coordinate divided
by that coordinate. The convention $e_j=g_{ij}e_i$ gives
$m_i=m_j+r$. For an absolute form $\eta$ set
\[
 \Theta_i(\eta)=\mathcal L_{v_i}\eta\otimes\omega_i.
\]
Since $v_j=f_{ij}^{-1}v_i$, the Lie derivative of a one-form gives
\[
 \Theta_j(\eta)=\Theta_i(\eta)-\eta(v_i)t\otimes\omega_i .
\]
This equality is regular at the nodes. On the overlap define
the cochain with values in $\widetilde{\mathcal A}^\vee\otimes\omega$
by
\begin{equation}\label{eq:picardprimitive}
 B_{ij}=\left(a m_j+\frac12(a u-k t/4)+p t\right)\otimes\omega_i
              -\Theta_i(z).
\end{equation}
In the calculation on a triple overlap we omit the common frame
of $\omega$. The coboundary of the first term is $a_{ij}r_{jk}$.
The last two terms $p t-\Theta_i(z)$ have coboundary
$-p_{ij}t_{jk}$, since the change of Lie derivative cancels
$-p_{jk}t_{ij}$. As $a_{ij}r_{jk}-p_{ij}t_{jk}
=a_{ij}u_{jk}-k_{ij}t_{jk}/4$, the full coboundary is
\[
 (\delta B)_{ijk}=\frac12\left(
 a_{ij}u_{jk}-a_{jk}u_{ij}
 -\frac14(k_{ij}t_{jk}-k_{jk}t_{ij})\right).
\]
It is horizontal, and is precisely the vertical-first contraction
of the two cup squares in \eqref{eq:picardtrace}. Here the
exterior factors are written in the order of the \v Cech cup
product. The same convention is used for both squares.

Consequently the relative image $\bar B$ is a cocycle. It gives
a map $\mathcal A[1]\to\omega[2]$ whose composite with $\kappa_L$
is the contracted quadratic class, up to the uniform sign from
dualizing the triangle. This compares the absolute class on the
whole family. No differential of a singular coordinate such as
$d\log x$ has been used as an absolute form.

\subsection{Restriction to relative vector fields}

Put $F=\mathcal H^0(\mathcal A)$. The vertical symbols in $F$
are exactly the multiples of $v_i$. Indeed at a node the kernel
of $(y,x)$ is generated by $(x,-y)$. Dually the presentation
\[
 \cO\xrightarrow{(y,x)^{\rm t}}\cO^2\xrightarrow{(x,-y)}\cO
\]
is exact at the middle term, with last cokernel $\cO_\Sigma$.
Including the infinitesimal scaling of $L$ gives an exact sequence
\begin{equation}\label{eq:picardquot}
 0\longrightarrow\mathcal A^\vee\otimes\omega
 \longrightarrow F^\vee\otimes\omega
 \longrightarrow i_*\omega^2|_\Sigma\longrightarrow0 .
\end{equation}
The last arrow takes the coefficient of the symbol at the node.
There the change of the fiber coordinate contributes zero to this
coefficient, since $r(v_i)$ vanishes.

For an element of $F\otimes J$ write its three rows as
$(\xi,m),(\rho_1,\nu),(\tau,\zeta)$, with the first entries the
coefficients of the vertical symbols and the second entries the
changes of the fiber coordinate. Define $H_i=\nu_i-\tau_i$ in
the frame at $i$, as a functional with values in $\omega$. By
\eqref{eq:picardjets} the difference $H_i-H_j$ is
\[
 a m_j+(a l-b)\xi
  =a m_j+\left(\frac{a^2-k^2/4}{2}+p k-v_i(p)\right)\xi .
\]
On the other hand $\mathcal L_{v_i}(z)(v_i)=v_i(p)$.
Thus this difference is exactly the restriction of
$\operatorname{pr}_0^*\bar B_{ij}$ to $F\otimes J$.
In \eqref{eq:picardquot} tensored by $J^\vee$, the image of
$-H_i$ is $\operatorname{pr}_2$ under the residue-square
trivialization. With our choice of $\delta$ this proves
\begin{equation}\label{eq:picardclass}
 \operatorname{pr}_0^*[\bar B]=\partial_{\rm rel}(\operatorname{pr}_2)
 \quad\text{in }H^1(C,\mathcal A^\vee\otimes J^\vee\otimes\omega),
\end{equation}
where $\partial_{\rm rel}$ is the boundary of that exact
sequence. In particular the coboundary is computed before
passing to the singular fibers, on which the injection of
\eqref{eq:picardquot} need not stay injective.

\subsection{The boundary under relative duality}

We check the unit in the comparison of
$\partial_{\rm rel}$ with $\partial_j$. Work first with a single
node, in the frame $\sigma=dx/x$. The vertical part of
\eqref{eq:picardquot} is the truncation of the Koszul resolution
\[
 [\,\cO\xrightarrow{(y,x)^{\rm t}}\cO^2
                   \xrightarrow{(x,-y)}\cO\,]
       \longrightarrow i_*\cO_\Sigma
\]
in degrees $-2,-1,0$. The boundary from $i_*\cO_\Sigma$ to
$D^\vee\otimes\omega[1]$ is represented on the first two
terms by identity matrices with the shift signs and the factor
$\sigma$. Under tensor-Hom adjunction it gives
\[
 D[1]\longrightarrow
 R\mathcal Hom(i_*\cO_\Sigma,\omega[2])
      \simeq i_*\mathcal N .
\]
Indeed dualizing the resolution leaves its last cohomology,
and the map sends the equation generator to the top Koszul
generator times $\sigma$ modulo $(x,y)$, with coefficient
$1$ up to orientation. To identify the generator, embed
$xy=q$ in the smooth relative plane with coordinates $x,y$.
The top normal element of $x,-y$ paired with
$\sigma=\pm(dx\wedge dy)/(xy-q)$ leaves the generator dual
to $xy-q$. On setting $x=y=0$ the equation becomes $-q$.
Thus the resulting element is the smoothing generator dual to
$q$ up to a fixed sign. This computation is unchanged by
permuting the branches, since both the normal order and
$\sigma$ change sign.

The trace of the resulting duality class is the Cartier
connecting map. For example in the same plane the Koszul
equations $(x,-y,xy-q)$ can be replaced by $(x,y,q)$ using
elementary operations and the two displayed changes of sign.
The trace in the two relative coordinates takes the Koszul
class of the zero section to $1$, leaving the one-equation
resolution of $q$. This is the composition calculation for
the ordinary nodal family in Appendix~\ref{subsec:tracenode}. It checks the comparison of dualizing
lines on the ordinary charts, so it persists on all intersections
of boundary branches. The components are summed by the trace
of the finite map $j$, and no choice of ordering of branches
is part of this sum.

The scaling summand of $\mathcal A$ does not enter the quotient
in \eqref{eq:picardquot}. Tensoring with $J$ inserts exactly
$\operatorname{pr}_2$. Thus \eqref{eq:picardclass} paired with
$w$ and traced gives the right side of \eqref{eq:picardtrace}.
The comparison with the absolute cocycle gives the left side.
All orders of the fixed triangles and the two Koszul generators
were chosen before composing with $Q$ or $w$.

Finally pull back the equality of morphisms, using the displayed
resolutions of the node and of the Cartier branch. The original
relative complexes $D,\mathcal A$ and the map $\sigma_2$ undergo
derived base change. The triangles defining $\kappa_L$ are
functorial for the differential of the classifying map of the
family, as are the absolute first Chern classes. The contraction
$\rho$ is natural here by the vertical wedge construction and its
fixed node homotopy. The relative traces commute with this pullback
by the same Koszul models and relative duality for nodal curves
\cite[Tags~0E6N and~0E6R]{Stacks}. This proves
Proposition~\ref{prop:picardtrace}.

\section{The smoothing row on the ordered boundary}\label{sec:cutjet}

We compute the restriction at one node, allowing the partial
normalization to be disconnected. The cut preserves every component.
We first compare the two descriptions of the tangent complex at the
cut. We then use Theorem~\ref{thm:trace} and \eqref{eq:trace-common}
to pass from the coherent trace to the graded diagonal formula.

\subsection{The two presentations of the cut}

Use the stable map family $\pi:C\to M$ with the original sections
$s_i$, and write $r=\vd M$, $\ell_i=p_i+a_i$,
$\sum_i\ell_i=\sum_i(q_i+a_i)=r-1$. In this section we use
\[
 D=\TT_{C/M},\qquad V=f^*TX\oplus\bigoplus_i s_{i*}s_i^*D,\qquad
 N=\cofib\big(D\xrightarrow{(df,-\mathrm{res})}V\big).
\]
In particular $R\pi_*N=\TT_M$ by \eqref{eq:ksb}.
Let $\iota:Z\to M$ choose a node and order its branches.
This denotes the derived pullback from prestable curves of the
locus with such a choice. Write $\nu:\widehat C\to C_Z$ for partial
normalization, $z_+,z_-$ for its new sections,
$\xi:Z\to C_Z$ for the node, and
\[
 U_\pm=z_\pm^*\TT_{\widehat C/Z},\qquad
 \Theta=U_+\otimes U_-,\qquad H=\xi^*f^*TX.
\]
The normal line of the chosen branch of the boundary is $\Theta$.
In $xy=q$, with $x$ the coordinate on the plus branch, the
smoothing parameter gives the frame
$\partial_x\otimes\partial_y$ of $\Theta$.

Let $Y$ parametrize stable maps on the cut curve. For a
nonseparating cut it is $\cM_{g-1,k+2}(X,\beta)$. For a separating
cut take the product of the two stable map stacks, with all
ordered distributions of genera, degrees and labels. All these
stacks are taken with their derived structures. On each piece
\[
 Z=Y\times^R_{X^2}X,\qquad j:Z\to Y,\qquad
 Y\xrightarrow{(\ev_+,\ev_-)}X^2,\quad X\xrightarrow{\Delta}X^2 .
\]
Indeed the ring at the glued curve is the homotopy pullback of
the ring on the two branches and the ring at the node over the
two endpoint rings. This presentation holds on ordinary charts by
surjectivity of evaluation and persists under derived base change
by exactness of tensor product on modules. Applying mapping spaces
out of the coordinate ring of an affine neighborhood of the common
image, and gluing with the complement of the node, gives the stated
presentation. Stability persists since each new marking
replaces exactly one branch.

Work modulo $t^3$. On the chosen node locus let $P_t$ be the
displacement line of Proposition~\ref{prop:jetbalanced}. Use its
frame $R$ at the node and its balanced frame $p$ on $\widehat C$.
The values of $p$ in $R$ are
$\lambda_+=e^{t/2}$ and $\lambda_-=e^{-t/2}$.
These are identifications of line bundles over the ordered node
locus. All the pushforwards to this locus are denoted by
$R\Gamma$. Set
\[
 A_t=R\Gamma(N\otimes P_t),\qquad B=j^*\TT_Y,\qquad
 u_t=\lambda_+d\ev_+-\lambda_-d\ev_-: B\longrightarrow H .
\]
The two identifications of the endpoint tangent spaces with $H$
use the specified homotopies in the derived fiber product.
The smoothing map $\sigma_t:A_t\to\Theta$ is restriction to
$\xi$, followed by the boundary to $\xi^*D[1]$ and projection to
the smoothing line in the frame $R$.

\begin{lemma}\label{lem:normaljet}
There is an equivalence
\begin{equation}\label{eq:normaljet}
 \fib(\sigma_t)\simeq\fib(u_t)
\end{equation}
specializing at $t=0$ to the two tangent descriptions of $\TT_Z$.
The original evaluation and cotangent rows, restricted to the
left-hand fiber and expressed in $p$ at the markings, are the
restrictions of the corresponding rows from $Y$.
\end{lemma}
\begin{proof}
Put $E=z_++z_-$, $D'=\TT_{\widehat C/Z}(-E)$,
$\widehat V=\nu^*V$, $T_t=R\Gamma(D\otimes P_t)$ and
$V_t=R\Gamma(V\otimes P_t)$. The conductor ideal
$I=\fib(\cO_{C_Z}\to\xi_*\cO_Z)$ equals
$\nu_*\cO_{\widehat C}(-E)$. The differential of partial normalization gives the map
\[
 \nu_*D'\xrightarrow{\nu_*(d\nu\otimes1)}
    \nu_*(\nu^*D\otimes\cO_{\widehat C}(-E))
       \simeq D\otimes I\longrightarrow D.
\]
The isomorphism uses the projection formula for the finite map
and the perfect complex $D$. In the local complex
$D=[\cO^2\xrightarrow{(y,x)}\cO]$ its composite sends branch
fields to $(x a(x),y b(y))$. These give the entire kernel,
and the cokernel of the differential is the smoothing line at
the node. Tensoring the resulting triangle with $P_t$ yields
\begin{equation}\label{eq:cutDprime}
 R\Gamma(D')\longrightarrow T_t\longrightarrow\Theta[-1] .
\end{equation}
The last arrow is projection onto the value of the equation at
the node. All these descriptions are obtained on ordinary
node charts before derived pullback.

Let $V'=R\Gamma(\widehat V)$. Normalization of $V\otimes P_t$
gives $V_t=\fib(V'\to H)$ with arrow
$\lambda_+\mathrm{res}_+-\lambda_-\mathrm{res}_-$.
The composite $R\Gamma(D')\to T_t\to V_t$ is induced from the lift
\[
 R\Gamma(D')\longrightarrow R\Gamma(\widehat V(-E))
          =\fib(V'\longrightarrow H\oplus H).
\]
Indeed the differential on the normalized curve is the composite
of $d\nu$ and the pulled-back differential. Tensoring with the
endpoint ideal gives the lift by the conductor factorization.
This specifies the zero homotopy at both endpoints.

The cofiber of $R\Gamma(D')\to V'$ is $B$, and the arrows to
$H\oplus H$ induced by this lift are the evaluation differentials.
To see this, one can first allow moving endpoints, adding
$U_+\oplus U_-$ to $V'$ and using unrestricted relative vector
fields on the normalization. Their endpoint components are the
negative restrictions. The differential of evaluation is the
sum of the map variation and $df$ on the endpoint displacement.
Taking the fiber of the restriction of relative vector fields to
the two endpoints eliminates their displacements and gives
exactly the preceding lift. Consequently
\[
 \cofib(R\Gamma(D')\to V_t)=\fib(B\xrightarrow{u_t}H).
\]
Taking cofibers in \eqref{eq:cutDprime} with the compatible arrows
to $V_t$ identifies the left side with $\fib(\sigma_t)$.

For the specialization at zero, write the gluing on an affine
chart over a ring $A_0$ as $B_c=B_0\times^h_{A_0^2} A_0$, with
$B_0$ the ring on the normalization. Put $J=\fib(B_0\to A_0^2)$.
Take a connective $A_0$-module $K$ and use the split square-zero
extension $A_0'=A_0\oplus K$. Its expression as
$A_0\times^h_{A_0\oplus K[1]}A_0$ uses the two zero sections and
the identification of the loop of $K[1]$ with $K$. Tensor this
square over $A_0'$ with any flat lift of $B_0$. The underlying
square of modules remains cartesian. The side rings are $B_0$,
and the lower right ring is $B_0\oplus(B_0\otimes_{A_0}K)[1]$
using the first section. The other section then gives the
relative derivation describing the lift. Lifts of the two
endpoints supply homotopies trivializing its two restrictions.
Thus we obtain a derivation with values in
$J\otimes_{A_0}K[1]$. Its composite
\[
 \LL_{B_c/A_0}\longrightarrow\LL_{B_0/A_0}
 \longrightarrow J\otimes_{A_0}K[1]
 \longrightarrow B_c\otimes_{A_0}K[1]
\]
is the glued derivation. Indeed the deformation defined by a
derivation is the homotopy pullback of that section and the zero
section in the split square-zero algebra. Use the pointed
derivation on $B_0$ and zero on $A_0^2,A_0$. Taking this pullback
and the gluing pullback in either order gives the displayed map,
since tensoring with $K$ preserves the underlying finite limits
of modules. Applying the mapping space functor from the target
coordinate ring to this comparison shows that the homotopies
of the endpoint evaluations are precisely those of the conductor
lift. The normal map takes a lift of
$xy=0$ to the product of the lifted coordinates modulo $(x,y)$,
which is $\delta q$ for the deformation $xy=\delta q$.
This identifies the unit of the smoothing map. The argument uses
only the pair of branches and applies verbatim when the two
branches lie on different connected components.

At an old section normalization is an isomorphism. The evaluation
row uses restriction and the displacement of this section, while
the cotangent row uses the first derivative of a relative vector
field vanishing there. Multiplying the latter field by a unit
multiplies its first derivative at the section by the value of
that unit. Both rows therefore commute with the chosen
trivialization $p$. The restriction maps are precisely the rows
on the normalization, since the new endpoint ideal is trivial
on the old sections.
\end{proof}

\subsection{Compatibility of the two determinant frames}

The determinant frame from normalization of $N$ is induced by
\begin{equation}\label{eq:balN}
 \det A_t\simeq
 \det R\Gamma(\nu^*N)\otimes(\det \xi^*N)^{-1}
\end{equation}
using $p$ and $R$. The determinant of \eqref{eq:normaljet}
gives another frame, with line
$\det B\otimes(\det H)^{-1}\otimes\Theta$.
We compare both to their values at zero.

\begin{lemma}\label{lem:cutdetjet}
The relative change between these frames is constant in $t$.
\end{lemma}

\begin{proof}
The determinant of a cone is the ratio of the determinants of
its two terms. On $V$, both comparisons use the same
normalization triangle with quotient
$\lambda_+\mathrm{res}_+-\lambda_-\mathrm{res}_-$.
On $D$ compare \eqref{eq:cutDprime} with its normalization triangle
by mapping $R\Gamma(D')$ to each of $T_t$ and
$R\Gamma(\nu^*D)$. Let
$Q=\cofib(D'\to\nu^*D)$. The remaining triangle is
\[
 \Theta[-1]\longrightarrow R\Gamma(Q)
                    \longrightarrow\xi^*D .
\]
Only the two endpoints occur in $Q$. At the plus endpoint the
complex on the normalized branch is
$[\cO^2\xrightarrow{(0,x)}\cO]$, and the submodule defining $D'$
is generated by $x\partial_x$. The quotient has cohomology
$U_+$ in degree zero and $\Theta$ in degree one. The minus
endpoint gives $U_-$ and $\Theta$. The target $\xi^*D$ has
$U_+\oplus U_-$ in degree zero and $\Theta$ in degree one.
Thus on degree zero the comparison is
$\operatorname{diag}(\lambda_+,-\lambda_-)$ and on degree one
it is the sequence
\[
 0\longrightarrow\Theta
 \xrightarrow{(\lambda_+^{-1},\,\lambda_-^{-1})^{\rm t}}
 \Theta\oplus\Theta
 \xrightarrow{(\lambda_+,\,-\lambda_-)}
 \Theta\longrightarrow0 .
\]
The first column is restriction of a smoothing value in frame
$R$ to the two branches in frame $p$. With lift
$(\lambda_+^{-1},0)^{\rm t}$ of the last generator the determinant
is $-(\lambda_+\lambda_-)^{-1}$. The degree-zero determinant is
$-\lambda_+\lambda_-$. Both have their values at zero.
These computations use the cohomology filtration on the ordinary
ordered node chart. The maps and filtrations for the $D$ terms
come from this chart independently of the map to $X$, so the
determinant identities pull back to the derived node locus.
All other nodes are untouched by this normalization. This proves
the assertion also over loci where several nodes persist.
\end{proof}

\subsection{The coefficient after taking the trace}

Write $\Gamma$ for the product of the original insertions in
label order on $Y$. Define
\[
 D_Z(t)=
 \cof_{B}\big(\textstyle\bigwedge^n u_t^\vee,\ j^*\Gamma\big)
 \in H^{r-1}(Z,\omega_Z)[t]/(t^3),
 \qquad \omega_Z=\det\LL_Z .
\]
Here the first block includes $\det H$, and
$\omega_Z=\det B^\vee\otimes\det H$ is identified at zero.
Let $W_{2,\rm sm}$ denote the smoothing component of the combined
second jet at the node. Thus one evaluates its free row by
$\sigma_t$ in the first expansion and by $\sigma_{-t}$ in the
second, in the corresponding log frames. One takes the quadratic
coefficients with weights $(d-2)/2$ and $(4-d)/2$, where $d=n-1$.
Ordering the two branches trivializes the dualizing line at the
node by the residue on the plus branch. The target of this
coefficient is $\det(\iota^*\TT_M)^\vee\otimes\Theta=\omega_Z$.

\begin{proposition}\label{prop:smoothtrace}
In the convention with the free row first one has
\begin{equation}\label{eq:cutW2}
 W_{2,\rm sm}=[t^2]\,S(t)^{-3}D_Z(t),
 \qquad S(t)=\frac{2\sinh(t/2)}{t}.
\end{equation}
Consequently the sum with the multiplicity of unordered nodes is
\begin{equation}\label{eq:cuttrace}
 \frac12\sum_{\text{\rm ordered cuts}}\Tr_Z W_{2,\rm sm}
   =\frac14\cB(\mu^2-1/4).
\end{equation}
Here $\cB$ includes both connected and disconnected normalizations
and counts both branch orders. On each ordered cut $\Tr_Z$ means
the coherent trace of the ordered stack, without a further factor
for the two branches.
\end{proposition}

\begin{proof}
First calculate in the balanced frame. Trivialize
$\det A_t\otimes\bigotimes_i(P_t|_{s_i})^{-\ell_i}$ using
\eqref{eq:balN} and $p$ at all old markings.
By the block rule of Lemma~\ref{lem:cof} the cofactor with first
row $\sigma_t$ and the old rows is the cofactor on
$\fib(\sigma_t)$ of the restricted old rows. The latter equals
the cofactor on $\fib(u_t)$ by Lemma~\ref{lem:normaljet}.
The block rule now inserts the $n$ rows of $u_t$ first on $B$,
giving $D_Z(t)$. The two uses of this rule employ the transitivity
isomorphisms of the triangles of the two fibers. At $t=0$ each
identifies its expression with $\cof_{\TT_Z}(\Gamma|_Z)$ under
the tangent equivalence of Lemma~\ref{lem:normaljet}.
This fixes the determinant comparison by the actual identification
of complexes, even when that last cofactor vanishes. There is no
$t$-dependent scalar by Lemma~\ref{lem:cutdetjet}.
The block rule is an identity of morphisms on exterior powers,
so it applies also to the shifted rows giving the powers of $\psi_i$.
The list of old rows keeps its order throughout.

For the change to the log frame, Proposition~\ref{prop:jetbalanced}
gives the factors $S(t)^{1-d}$ and $S(t)^{-1-d}$. In particular
the scalar $e^{t/2}$ relating the rational frame on the normalization
to $p$ enters the determinant input with exponent
$\chi(\nu^*N)-\sum_i\ell_i=(r+d)-(r-1)=d+1$.
This is why the exponents are unaffected by the number of
descendants. We obtain
\[
 W_{2,\rm sm}
 =[t^2]\left(
  \frac{d-2}{2}S(t)^{1-d}D_Z(t)
  +\frac{4-d}{2}S(t)^{-1-d}D_Z(-t)\right).
\]
The two powers of $S$ are even and $S(t)=1+t^2/24\bmod t^3$.
The weighted mean of their exponents is $-3$, proving
\eqref{eq:cutW2}.

For the trace apply \eqref{eq:trace-common} and \eqref{eq:weighted}
to the ordered cut, taking $g=(\ev_+,\ev_-)$.
The required virtual dimension of $Y$ is $r-1+n$. The faithful
bundles on the two factors give a faithful direct sum on the
product, and the exterior product of their polarizations pulls
back an ample line on the product of the coarse spaces. Thus
\eqref{eq:weighted-K} applies also in the separating case and gives
\[
 \Tr_Z D_Z(t)=\sum_\alpha(-1)^{|\gamma_\alpha|}e^{t\mu_\alpha}
 \int_{[Y]^\vir}\Gamma\,
             \ev_+^*\gamma_\alpha\,\ev_-^*\gamma^\alpha .
\]
The two node entries together have even parity. Thus placing
their block after the original insertions introduces no sign.
For a separating cut $\Gamma$ is the product of the pullbacks in
the original order, which incorporates the sign for distributing
odd inputs. Reversing the branch order negates the difference map
and the identification of the diagonal normal at zero, and sends
$t$ to $-t$. The signs of the two determinant identifications
therefore cancel. Since
$[t^2]S(t)^{-3}e^{t\mu}=(\mu^2-1/4)/2$, summing and dividing
by two for the ordering gives \eqref{eq:cuttrace}.
\end{proof}

\section{A cubic change of coordinates for \texorpdfstring{$L_2$}{L2}}\label{sec:cubic}

The calculation for $L_2$ on a smooth curve involves two evaluations
of the \emph{same} twisted cofactor. We give a change of coordinates
identity on the formal neighborhood of the small diagonal. It
retains a derivative in the first evaluation variable.

\subsection{Two evaluation variables and two divisor variables}

Use a relative coordinate $z$ on a smooth curve, a line $L$,
$\Lambda=L\otimes\omega$ and an integer $d$. In the application
$d=n-1$. Put $\alpha=(4-d)/2$. Thus if
$c_1(L)=f^*c-\sum_i d_i s_i$, then $c_1(L)+\alpha K=A_2$.
The symmetric trilinear form used below is
\[
 p\big((u_1,v_1),(u_2,v_2),(u_3,v_3)\big)
 =u_1u_2u_3-\frac13\sum_{\rm cyc}u_1v_2v_3.
\]
Its diagonal value at $(A_2,K)$ is the cubic $A_2^3-A_2K^2$.

Write the two moving points of the divisor as $x=z+X$ and
$y=z+Y$. Evaluate the first tensor factor at $z+U$ and the second
at $z$. We use the Atiyah algebra of $L$, in the convention of
vector fields on its total space invariant under fiber scaling.
In local coordinates $(z,v)$ a section is
$\kappa\partial_z+m v\partial_v$. In this section $\kappa,m$
index the two rows of a column vector. Denote the four entries
of a tensor $W$ by $W_{\kappa\kappa},W_{\kappa m},W_{m\kappa},W_{mm}$.
Each entry is a power series in $U,X,Y$ with coefficients depending
on $z$. Impose only that $W(U,X,X)=W(U,0,0)$.

On changing coordinates by $z_j=f(z_i)$ and frames of $\Lambda$
by $e_j=G e_i$, write $z=z_i$ and define
\[
 \phi(t)=f(z+t)-f(z),\qquad
 \phi[u,v]=\frac{\phi(u)-\phi(v)}{u-v},\qquad
 k=\frac{f''}{f'},\qquad l=\frac{G'}G-k.
\]
In particular $l$ is the logarithmic derivative of the frame
change of $L$. Put
\[
 B(t)=
 \begin{pmatrix}1/\phi'(t)&0\\ l(z+t)/\phi'(t)&1\end{pmatrix},
 \qquad R(t)=\frac{\phi[t,Y]}{\phi[t,X]},
 \qquad
 S=\frac{G(z+Y)}{G(z+X)}
       \left(\frac{\phi'(X)}{\phi[X,Y]}\right)^d R(U)R(0).
\]
The transition under consideration is
\begin{equation}\label{eq:cub-trans}
 W_i(U,X,Y)
 =S\,\big(B(U)\otimes B(0)\big)
     W_j(\phi(U),\phi(X),\phi(Y)).
\end{equation}
The base point in $W_j$ is $f(z)$. All quotients are expansions
of units. The matrices $B$ follow by differentiating the change of
coordinates on the total space of $L$.

For an explanation of $S$, let $N$ be a bundle of rank $d$ with
$\det N=\Lambda$, and suppose $\chi(N)=2$ on each fiber.
Put $P=\cO(x-y)$ and $A_P=R\pi_*(N\otimes P)$. The two section
sequences from $N(-y)$ to $N$ and to $N(x-y)$ give
\[
  \frac{\det A_P}{\det R\pi_*N}
   \simeq\Lambda_x\otimes\Lambda_y^{-1}\otimes P_x^d .
\]
The change of the generator $(u-y)/(u-x)$ of $P$ at $u=z+t$ is
$R(t)$. The inverse determinant change contributes
$G(z+Y)G(z+X)^{-1} R(X)^{-d}$ to the components of a map out of
$\det A_P$. The two output lines contribute $R(U)R(0)$.
These are the scalar factors for evaluating
$\det A_P\to\bigwedge^2 A_P$ in the two variables and then applying
an Atiyah row in each variable. When $x=y$ the generators and
determinant comparison are the identity, explaining the
diagonal condition. Our calculation uses only \eqref{eq:cub-trans}
and that condition.

\subsection{The overlap identity}

Write $[V]$ for extraction of the coefficient of a monomial $V$
in $U,X,Y$. Define $H_i$ by applying the following four operators
to the respective entries of $W_i$ and summing their values.
\begin{align*}
 H_{\kappa\kappa}
  &=2[Y^3]+(\alpha+1)([XY^2]+[X^2Y])\\
  &\qquad +2(1-\alpha^2)
       \big([UY^2]+\tfrac12[UXY]+[U^2Y]\big),\\
 H_{\kappa m}&=\tfrac12[XY]-\alpha[UY]-\tfrac23[U^2],\\
 H_{m\kappa}&=2\alpha[Y^2]+(\alpha+\tfrac12)[XY]
                 +\alpha[UY]-\tfrac23[U^2],\\
 H_{mm}&=[Y].
\end{align*}
In the following expressions we evaluate at $X=Y=U=0$ after
differentiating. Use the notation
\[
 h_1=-\partial_U\kappa_1,\qquad
 h_2=-(\partial_z-\partial_U)\kappa_2,\qquad
 T_b=(m_b+\alpha h_b,h_b)\quad(b=1,2).
\]
These are row operations on the two tensor legs. For example
$h_1m_2=-[U]W_{\kappa m}$ and
$h_1h_2=\partial_z[U]W_{\kappa\kappa}-2[U^2]W_{\kappa\kappa}$.
The second differentiation fixes the first point, since the
coordinates of the two evaluation points are $z+U,z$.
The diagonal condition removes dependence on the common divisor
point. Put
\[
 \begin{gathered}
 a=l+\alpha k,\qquad \mathbf a=(a,k),\qquad
 J=\alpha a-k/3,\qquad B_0=(\alpha^2-1/3)a-2\alpha k/3,\\
 D_0=a^2/2-k^2/6,\qquad
 R_0=\alpha a^2/2-ak/3-\alpha k^2/6,\qquad
 F_0=(a^3-ak^2)/3 .
 \end{gathered}
\]

\begin{lemma}\label{lem:cub-overlap}
With the rows on the right computed in frame $i$, we have
\begin{equation}\label{eq:cub-overlap}
 \begin{aligned}
 H_i-f'(z)H_j
  ={}&\int_0^1 p\big(\mathbf a,T_1-t\mathbf a\kappa_1,
                               T_2-t\mathbf a\kappa_2\big)\,dt\\
   &+\partial_z\big((Jm_1+B_0 h_1-R_0\kappa_1)\kappa_2\big).
 \end{aligned}
\end{equation}
Here the integral is the coefficientwise integral of a polynomial
in $t$. The identity holds without a symmetry assumption on the two
tensor legs.
\end{lemma}

\begin{proof}
The integrand gives, after integration,
\[
 \begin{aligned}
 &a m_1m_2+J(h_1m_2+m_1h_2)+B_0h_1h_2\\
 &\quad-D_0(\kappa_1m_2+m_1\kappa_2)
       -R_0(\kappa_1 h_2+h_1\kappa_2)+F_0\kappa_1\kappa_2 .
 \end{aligned}
\]
Adding the derivative in \eqref{eq:cub-overlap} cancels every
$\partial_z W_i$. The resulting linear functional has the table
below. Row $(r,s)$ lists the values on tensors having a single
nonzero entry in that row. A dash means the total order is already
at least the order used in $H_{rs}$, in which case the two
leading terms agree.
\[
\begin{array}{c|ccc|cccc}
 &1& U & U^2 &Y-X& U(Y-X)&X(Y-X)&Y(Y-X)\\ \hline
 \kappa\kappa& F_0-R_0'&-B_0'&-2B_0&0&0&0&0\\
 \kappa m&-D_0&-J&-&0&-&-&-\\
 m\kappa&J'-D_0& J&-&0&-&-&-\\
 mm&a&-&-&-&-&-&-
\end{array}
\]
The entries exhaust the possibilities since every input minus its
restriction to $X=Y=0$ is divisible by $Y-X$.

We give the coefficient calculation on the left as well. A constant
rescaling of $z_j$ allows us to set $f'(z)=1$ at the chosen point,
since the extraction order in each row exceeds its number of
$\kappa$ indices by one. Write
$\chi=\phi^{-1}$ and $D(t)=\log\phi'(t)$, and use the polynomials
\[
 \begin{aligned}
 \chi(t)&=t-kt^2/2+(k^2/3-k'/6)t^3+O(t^4),\\
 D(t)&=kt+k't^2/2+k''t^3/6+O(t^4),\\
 G_0(t)&=\log(G(z+t)/G(z))
          =D(t)+lt+l't^2/2+l''t^3/6+O(t^4).
 \end{aligned}
\]
For $e_b(u,v)=\sum_{i=0}^b u^i v^{b-i}$, put
\[
 A_1=\tfrac k2e_1,\qquad A_2=\tfrac{k'+k^2}{6}e_2,\qquad
 A_3=\tfrac{k''+3kk'+k^3}{24}e_3 .
\]
Then $Q(u,v)=\log\phi[u,v]$ equals
$A_1+A_2+A_3-A_1^2/2-A_1A_2+A_1^3/3$ through degree three.
In particular $\log S^{-1}$ to this order is
\[
 Z=G_0(X)-G_0(Y)+d(Q(X,Y)-D(X))
        +Q(U,X)-Q(U,Y)+Q(0,X)-Q(0,Y).
\]
For explicit multiplication let $M_{rs}^{ab}$ be the product of
the entries $(a,r)$ and $(b,s)$ of the two lower triangular matrices
\[
 \begin{pmatrix}e^{D(U)}&0\\ -l-l'U-l''U^2/2&1\end{pmatrix},
 \qquad \begin{pmatrix}1&0\\-l&1\end{pmatrix}.
\]
These matrices are the inverses of $B(U),B(0)$ to the orders
needed. For column $V$ and row $(r,s)$ in the table, the coefficient
of $H_i-f'H_j$ is obtained by summing the following four terms.
\[
 -H_{ab}\left(
   \left.
     (1+Z+Z^2/2+Z^3/6)M_{rs}^{ab} V
   \right|_{(U,X,Y)=(\chi(U),\chi(X),\chi(Y))}
         \right),\qquad a,b\in\{\kappa,m\}.
\]
Indeed $H_i$ itself is zero on every column below its extraction
order. Expanding this formula with $d=4-2\alpha$ gives the displayed
table. For example the $mm$ entry on $1$ is $-[Y]Z=a$.
For $\kappa m$ on $U$ the two contributions are
$-\alpha a+k/3$ and $0$, the $k/3$ coming from the quadratic
coefficient of $e^{D(\chi(U))}\chi(U)$.
For $\kappa\kappa$ on $U^2$ the four contributions are
$2(1-\alpha^2)a,-2l/3,-2l/3,0$, with the common minus sign
on the first term accounted for by $[Y]Z=-a$.
Their sum is $-2B_0$.
This proves \eqref{eq:cub-overlap}.
\end{proof}

The calculation is local on the smooth locus. In particular, an
application to a nodal curve requires the two evaluation variables
and both divisor variables to be retained before restricting to the
node. Setting $U=0$ before forming $H_i$ loses the terms involving
$[U^2]$ and need not give the cubic overlap.

\section{Transgression of a cubic on a pair of line bundles}
\label{sec:cubicpic}

We give the comparison between the cubic intersection and the
relative cocycle in the overlap calculation. It holds on the
universal nodal curve. It uses the \emph{simultaneous} deformation
of two line bundles. The distinction between this extension and
the single-line extension of Section~\ref{sec:picardtrace} is
relevant even when one of the two lines is the relative dualizing
line.

Work first on the stack of curves equipped with two independent
lines $L,H$. Use the notation of Section~\ref{sec:picardtrace} with
the frame torsor of the pair replacing the frame torsor of $L$.
Write $U$ for its relative invariant cotangent complex,
$W$ for its absolute invariant cotangent complex, and
$Z=\pi^*\LL_B$. Thus $Z\to W\to U\to Z[1]$ is an exact triangle.
The relative complex $U$ is the dual of the simultaneous relative
Atiyah complex. We use the same chartwise interpretation of this
sequence as in Section~\ref{sec:picardtrace}. Put
\[
 M=c_1(L)+\alpha c_1(H),\qquad K=c_1(H),\qquad
 F(u,v)=u^3-uv^2 .
\]
We use $\rho_3$ for vertical-first contraction of three absolute
covectors, taking values in $\bigwedge^2 Z\otimes\omega$. This
map is regular at the node. Indeed in the coordinates $xy=q$,
$dx\wedge dy\wedge\gamma$ for a base covector $\gamma$ goes to
$dq\wedge\gamma$ times the frame $dx/x$. For one vertical and
two base factors one applies the relative differential map to
the vertical factor. These formulas agree with contraction away
from the node and hence glue on the universal charts.

Let $m_i,h_i$ be the two fiber covectors on a chart. For a
relative invariant field with vertical symbol $\xi v_i$, and
frames $e_j^L=g_{ij}e_i^L$, $e_j^H=f_{ij}e_i^H$, put
\[
 T_i=(m_i+\alpha h_i,h_i),\qquad
 T_i-T_j=\mathbf a\,\xi,\qquad
 \mathbf a=\big((d\log g_{ij}+\alpha\,d\log f_{ij})(v_i),
                         (d\log f_{ij})(v_i)\big).
\]
Here $T_i$ is evaluated on the field. The notation $p_F$ denotes
the symmetric polarization of $F$, normalized by
$p_F(T,T,T)=F(T)$.

\begin{proposition}\label{prop:cubicpic}
The following rule on relative fields determines a cocycle with
values in $\Sym^2 U\otimes\omega$ on the entire universal family:
\begin{equation}\label{eq:cubicpic}
 C_{ij}=\frac{F(T_i)-F(T_j)}{3\xi}\,\omega_i
 =\int_0^1p_F\big(\mathbf a,T_i-t\mathbf a\xi,
                      T_i-t\mathbf a\xi\big)\,dt\ \omega_i .
\end{equation}
The quotient is polynomial, and polarization gives the value on
two rows. Under the map induced by $U\to Z[1]$, the class of $C$
maps to
\[
 \pm\frac13\rho_3(M^3-MK^2)
   \quad\text{in}\quad H^3(C,\textstyle\bigwedge^2Z\otimes\omega).
\]
Here squares in the symmetric algebra are products in the
quotient of the tensor algebra, and the identification
$\Sym^2(Z[1])=\bigwedge^2 Z[2]$ sends products of shifted
vectors to wedges up to the shift sign. If one evaluates the
symmetric form by the averaged two orders and the exterior form
by the determinant, the coefficient on the latter is $1/6$
instead of $1/3$.
\end{proposition}

\begin{proof}
On a trivializing chart $U$ is the sum of two free scaling
summands and the relative differential sheaf. The latter is
$I\omega$ where $I$ is the ideal of the node locus by the
presentation of \eqref{eq:picardquot}. Its derived symmetric
square is $I^2\omega^2$, concentrated in degree zero. To see
this, use the free resolution $[\cO\to\cO^2]$ with column
$(y,x)^{\rm t}$. Its symmetric square has one negative term,
mapping by multiplication by $y e_1+x e_2$ in the polynomial
algebra on $e_1,e_2$. This is injective. In the quotient the
three degree-two monomials map to $x^2,-xy,y^2$. If
$A x^2-Bxy+C y^2=0$, reduction modulo $y$ and $x$ gives
$A=yA'$ and $C=xC'$ since $x,y$ is a regular sequence in either
order. Then $B=xA'+yC'$, giving exactly the two relations already
imposed. This proves the assertion. In particular evaluation on
relative fields detects sections of $\Sym^2 U$, and no torsion
supported at nodes may be discarded.

By polynomial polarization it suffices to work with the cube of
one line $E$. More explicitly a product of three linear forms is
a linear combination of cubes by expanding
$(x+y+z)^3-(x+y)^3-(x+z)^3-(y+z)^3+x^3+y^3+z^3$.
Use integral tensor powers and invert scalars to cover rational
linear combinations of Chern classes. Let $m_i$ now denote the
fiber covector of this one line, $r_{ij}=m_i-m_j$ its absolute
transition differential and $a_{ij}=r_{ij}(v_i)$. On the absolute
frame torsor put
\[
 \widetilde C_{ij}=\tfrac13 a_{ij}
            (m_i^2+m_i m_j+m_j^2)\otimes\omega_i .
\]
Its relative image gives the required rule. For a triple overlap
write $H_{ijk}=\rho(r_{ij}\wedge r_{jk})$, so in a common frame
$H_{ijk}=a_{ij}r_{jk}-a_{jk}r_{ij}$. Direct subtraction gives
\[
 3(\delta\widetilde C)_{ijk}=H_{ijk}(m_i+m_j+m_k).
\]
In fact the coefficient of $a_{ij}$ in the difference is
$(m_j-m_k)(m_i+m_j+m_k)$ and the coefficient of $a_{jk}$ is its
counterpart with $m_k$ replaced in the difference by $m_i$.
Thus the relative cochain is closed.

On the smooth presentation of the base, the symmetric square of
the cone $[Z\to W]$ has terms
\[
 \textstyle\bigwedge^2 Z\longrightarrow Z\otimes W
                            \longrightarrow\Sym^2 W
\]
in degrees $-2,-1,0$, with the antisymmetric inclusion up to sign
and multiplication as differentials. Projection to the first
term with its shift represents the map in the statement.
Lift $3\delta\widetilde C$ to
$H_{ijk}\otimes(m_i+m_j+m_k)$. On a fourfold overlap the
coboundary of this lift is
\[
 -H_{jkl}\otimes r_{ij}
 +\rho(r_{ij}\wedge r_{kl})\otimes r_{jk}
 -H_{ijk}\otimes r_{kl}.
\]
Expanding the contractions shows that this is the antisymmetric
image of $-\rho_3(r_{ij}\wedge r_{jk}\wedge r_{kl})$. This
last expression is regular in $\bigwedge^2 Z\otimes\omega$,
including at $xy=q$ by the formula above. Projection of the
total cocycle now gives the asserted factor. For the pairing
convention, the tensor representing the symmetric product
$u_1u_2$ is $(u_1\otimes u_2+u_2\otimes u_1)/2$. After shifting
both inputs it becomes the antisymmetric tensor with coefficient
$1/2$, whereas determinant evaluation uses the antisymmetric
tensor with coefficient $1$.

The same smooth nerve argument as in
Section~\ref{sec:picardtrace} applies to the cone and its
symmetric square. In particular the expressions compute the
maps of cotangent complexes and hence pull back to derived bases.
For the application take $H=\omega_\pi$ only after forming the
comparison. This pullback includes the differential of the
classifying map of $\omega_\pi$, which is part of the simultaneous
Kodaira--Spencer map.
\end{proof}

On a smooth coordinate patch with $H=\omega_\pi$ the induced
infinitesimal change on the coefficient of a cotangent vector is
$h_i=-\partial_{z_i}\xi_i$ for the vertical field
$\xi_i\partial_{z_i}$. Indeed the frame transition is $f'$ for
$z_j=f(z_i)$ and
$-\partial_{z_j}(f'\xi_i)=-\partial_{z_i}\xi_i-(f''/f')\xi_i$.
This is a differential operator in the symbol. It is not
$\cO_C$-linear in that symbol. In particular the preceding
proposition alone does not produce a map to the simultaneous
Atiyah complex from the single-line lift.

\section{The dualizing line and logarithmic jets}\label{sec:divjet}

We explain how to lift the differential of the pair $(C,L)$ to
the differential of $(C,L,\omega_\pi)$. On a smooth coordinate
patch this operation differentiates the coefficient of a vertical
vector field. At a node one must specify which jets admit such
an operation.

Use the universal curve $\pi:C\to B$ with one line $L$, as in
Section~\ref{sec:picardtrace}. Write $\omega=\omega_\pi$,
$\mathcal A=\mathcal A_L$, $F=\mathcal H^0(\mathcal A)$ and
$T=i_*\mathcal N$, where $i:\Sigma\to C$ is the node locus and
$\mathcal N$ is the smoothing line. Write
$\mathcal A_{L,\omega}=\mathcal A_L\times^h_D\mathcal A_\omega$
for the relative tangent extension with both frames and use a
tilde for the absolute extension. Denote their boundaries, as in
\eqref{eq:kslift}, by $\kappa_L$ and $\kappa_{L,\omega}$.
In particular the symbols of these extensions take values in
$D=\TT_{C/B}$, including its degree-one term.

\subsection{Constant smoothing}

For $j=1,2$ use the displacements $p,h:E_j\to C$ of
Section~\ref{sec:logjet}. Define
\[
 J^j_{\log}G=p_*h^*G,\qquad
 J^j_{\rm c}\mathcal A=J^j_{\log}\mathcal A
       \times^h_{J^j_{\log}(T[-1])}T[-1] .
\]
The first map to the common target uses the smoothing projection
$\mathcal A\to T[-1]$. The second is inclusion of the constant
coefficient. In fact $p^{-1}\Sigma=h^{-1}\Sigma$ and the two
maps to $\Sigma$ coincide there, as seen from
$h=(e^U x,e^{-U}y)$ at $xy=q$. Both projections are finite flat,
since displacement can be reversed. Thus $J^j_{\log}T$ equals
$T$ tensored on $\Sigma$ with the truncated parameter algebra.
Write $\operatorname{val}$ for restriction to $U=0$.

In a local frame of $L$ the relative complex is
$\mathcal A=\cO_C\oplus D$. On the nodal chart
$D=[\cO_C^2\xrightarrow{(y,x)}\cO_C]$ in degrees zero and one.
In the jets of $D$ replace the two coefficients $a(U),b(U)$
in degree zero by $e^{-U}a(U),e^Ub(U)$, respectively. The
differential
\[
  e^{-U}y\,a(U)+e^Ux\,b(U)
\]
is then the same row $(y,x)$ on each coefficient. Projection
to smoothing is reduction of the degree-one term modulo $(x,y)$.
Hence the local form of the two complexes is
\begin{equation}\label{eq:divsplit}
 J^j_{\log}\mathcal A\simeq\bigoplus_{t=0}^j U^t\mathcal A,
 \qquad
 J^j_{\rm c}\mathcal A\simeq
       \mathcal A\oplus\bigoplus_{t=1}^j U^t F .
\end{equation}
Indeed, in each positive order the fiber of
$\mathcal A\to T[-1]$ is $F$, a vector bundle on the universal
chart since $\ker(y,x)$ is generated by $(x,-y)$ there. In this
description $\operatorname{val}$ is projection to the zeroth
factor. In particular all extra smoothing terms in the positive
orders have been removed, while the original one is retained.
After derived base change $F$ in \eqref{eq:divsplit} means its
pulled back bundle. Taking the kernel anew on the singular fiber
would change the calculation.

If $Q$ is perfect on $B$ and $w:\pi^*Q\to\mathcal A$ is a map,
there is a natural lift
\[
 j^j_{\rm c}w:\pi^*Q\longrightarrow J^j_{\rm c}\mathcal A.
\]
Its first component is adjoint to $h^*w$ using
$p^*\pi^*Q=h^*\pi^*Q$. Its second is the smoothing projection of
$w$. The required comparison follows by restricting to
$p^{-1}\Sigma$ where $h=p$, including the equality of their
composites with $\pi$. Equivalently apply this construction to
the counit $\pi^*R\pi_*\mathcal A\to\mathcal A$ and precompose
with the pullback of the adjoint of $w$. This also works for
shifted complexes.

\subsection{The lift to two frames}

\begin{proposition}\label{prop:divjet}
There is a map $\Phi:J^j_{\rm c}\mathcal A\to\mathcal A_{L,\omega}$
over $\operatorname{val}$ in the first frame. In a coordinate $z$,
or a logarithmic coordinate with $dz=dx/x$ at the node, its
scaling of the second frame $dz$ on a symbol
$\kappa(U)\partial_z$ is $-[U]\kappa(U)$. We have a comparison
over $\kappa_L$
\begin{equation}\label{eq:divks}
 \Phi[1]\,(j^j_{\rm c}\kappa_L)\simeq\kappa_{L,\omega}.
\end{equation}
These statements hold after derived base change with the tangent
differential of the new base.
\end{proposition}

\begin{proof}
Use \eqref{eq:divsplit}. The first positive symbol coefficient
lies in the line spanned by $x\partial_x-y\partial_y$ even at
the node, so its coefficient $\kappa_1$ is defined in the free
summand of $F$. Map to the first frame by $\operatorname{val}$ and
use $-\kappa_1$ for the second scaling. This is a morphism of
complexes on the chart. In particular its second scaling vanishes
on the pure degree-one smoothing generator in the zeroth factor.
Its symbol in $D$ is the value, so the generator itself survives.

On the smooth locus a change $z_j=f(z_i)$ gives
$U_j=f(z_i+U_i)-f(z_i)$ and
$\kappa_j(U_j)=f'(z_i+U_i)\kappa_i(U_i)$. Hence
\[
 -[U_j]\kappa_j=-[U_i]\kappa_i
                    -\frac{f''(z_i)}{f'(z_i)}\kappa_i(0),
\]
the required frame rule for $\omega$. To extend this comparison
across nodes, the space of lifts over $\operatorname{val}$,
when nonempty, is a torsor under the mapping space from
$J^j_{\rm c}\mathcal A$ to $\cO_C$. Locally the dual in
\eqref{eq:divsplit} is a sheaf in degree zero. Its only summand
requiring a check is $D^\vee$, identified with the ideal
$(x,y)$ times the frame of $\omega$ by the Koszul complex.
Thus this mapping space is discrete on the ordinary universal
charts and the sections are determined off the nodes. This proves
gluing, also on the overlaps of smooth presentations of the base.

We prove \eqref{eq:divks} directly on the nodal charts. Truncation
to the first jet respects the smoothing comparison, so it suffices
to treat $j=1$. Write $J=J^1_{\log}$ for the duration of this
proof and put $T_+=JT/T$, using the inclusion of constants.
For a smooth presentation $S\to B$ let $C_S=C\times_B S$,
$Q_S=\pi_S^*\TT_S$ and let $\widetilde{\mathcal A}_{L,S}$ be
the absolute Atiyah bundle on $C_S$. The constant jet of a
complex from the base is defined by $\pi_Sp=\pi_Sh$.
Form the homotopy pullback
\[
 G_S^+=J\widetilde{\mathcal A}_{L,S}
                  \times^h_{J Q_S} Q_S .
\]
The triangle $J\mathcal A\to G_S^+\to Q_S$ has boundary the
jet of the boundary for $L$ composed with the constant jet on
$Q_S$. Its induced map $Q_S\to JT$ is the smoothing map
followed by inclusion of constants. In the equation $xy=q$
it sends a base vector $Y$ to $Y(q)$ modulo $(x,y)$, with the
sign of the chosen boundary. This follows by applying the
differential of $xy-q$ to a lift in the ambient space.
Since $q$ is a smooth parameter, its image is all of $T$.
Thus $\mathcal H^1(G_S^+)=T_+$, and the composite
$J\mathcal A\to G_S^+\to T_+[-1]$ is the defining projection
for the constant-smoothing jets. Here both maps to the sheaf in
degree one are determined by their effect in that degree, by
truncation. Taking fibers gives a triangle
\[
 J^1_{\rm c}\mathcal A\longrightarrow
 G_S:=\mathcal H^0(G_S^+)\longrightarrow Q_S.
\]
Its boundary is $j^1_{\rm c}\kappa_{L,S}$. Indeed it projects
to the jet boundary above, and the comparison with constant
smoothing is unique since maps $Q_S\to T_+$ form a discrete space.

We construct a map of this triangle to the absolute tangent
triangle for the two frames, over the identity of $Q_S$.
An element of $G_S$ is a first jet of an absolute invariant
field with constant base projection $Y$. In a nodal chart write
its two tangent coefficients as $a(U),b(U)$ and set
\[
 e^{-U}a(U)=a_0+Ua_1,\qquad e^U b(U)=b_0+Ub_1.
\]
The projection condition reads
$ya_0+xb_0=Y(q)$ and $ya_1+xb_1=0$. The latter equation gives
$a_1=x\kappa_1$, $b_1=-y\kappa_1$ for a unique regular
$\kappa_1$, by the regular sequence $x,y$. These equations also
give a free presentation of $G_S$ by taking $a_0,b_0,\kappa_1$,
the remaining base components, and the two scaling coefficients
of $L$ as coordinates. Use the value of the field in the first
frame and the coefficient $-\kappa_1$ in the frame $dx/x$ of
$\omega$. On $x\ne0$ this is the negative linear coefficient
of $a(U)/(e^Ux)$, as required in the logarithmic coordinate.
On $y\ne0$ the same statement holds using $-b(U)/(e^{-U}y)$.

In a smooth coordinate $z$ the rule is $-[U]\xi(U)$ for the
vertical coefficient $\xi(U)$. Under $z_j=f(z_i,s)$ the new
vertical coefficient is
\[
 f_z(z_i+U_i,s)\xi(U_i)+Y(f)(z_i+U_i,s).
\]
Since $U_j=f_z(z_i,s)U_i$ to first order, the second scaling
changes by $-(\xi(0)\partial_{z_i}+Y)\log f_z$, where the
logarithmic derivative means division by the unit $f_z$.
This is the frame rule for $\omega$. The maps
$G_S\to\widetilde{\mathcal A}_{L,\omega,S}$ therefore agree on
overlaps by density, since they are maps of bundles. On the
relative fibers the resulting map lies over
$\operatorname{val}$ and agrees with $\Phi$ on the smooth locus.
The uniqueness for lifts proved above identifies it with $\Phi$
everywhere.

We give the descent argument since the base has stabilizers.
Form $G^+$ on $B$ by the same homotopy pullback using
$Q=\pi^*\TT_B$, and put $G=\tau_{\leq0}G^+$. For the map
$C_S\to C$ the fiber of $Q_S\to Q|_{C_S}$ is
$K_S=\pi_S^*\TT_{S/B}$. Comparison of the two triangles with
common first term $J\mathcal A$ shows that the fiber of
$G_S^+\to G^+|_{C_S}$ is also $K_S$. This bundle is in degree
zero. Hence the map on degree-one cohomology is an isomorphism,
and the same fiber $K_S$ occurs for $G_S\to G|_{C_S}$.
It occurs as well for the absolute two-frame bundles mapping
to the pulled-back stack complex, by transitivity. The map
$K_S\to G_S$ is the constant-base jet of the infinitesimal
motion over $C$ fixing the pulled-back frame of $L$. Its image
in the two-frame bundle is the motion fixing both pulled-back
frames. Indeed on the smooth locus this follows by differentiating
the coordinate and frame changes along that motion, as in the
formula for $Y(f)$, and the two maps out of $K_S$ agree everywhere
by density. Taking cofibers of the maps from $K_S$ gives the
comparison on the pulled-back stack triangles. All these diagrams
commute under the face maps of the smooth nerve by the chain rule
on the smooth locus and equality of bundle maps on the charts.
In particular one can take the cofibers on the nerve itself,
since the diagrams of bundles have discrete mapping spaces.
The boundary of the upper stack triangle is $j^1_{\rm c}\kappa_L$
by the same fiber construction, as $Q$ is in degrees $-1,0$
and the smoothing comparison again has discrete mapping space.
Naturality of the boundaries proves \eqref{eq:divks}.
We pull back the resulting diagram and precompose with the
tangent differential for a derived base. All truncations used
in its construction were made on the ordinary universal family.

\end{proof}

\section{Transferring the second derivative before taking the trace}
\label{sec:cubparts}

We show that the derivative in \eqref{eq:cub-overlap} does not
alter the trace of the cubic. The comparison takes place on the
universal stack of curves with the single line $L$. We pull back
the simultaneous construction of Proposition~\ref{prop:cubicpic}
by the pair $(L,\omega)$ and use the jets of
Section~\ref{sec:divjet}. All symmetric tensors in this section
are identified with the invariant summand by averaging, unless
the alternating input is explicitly written as a difference.

For $j=1,2$ put
\[
 \mathcal E_{j,0}
 =(J^j_{\rm c}\mathcal A\otimes\mathcal A)
       \times^h_{\mathcal A\otimes\mathcal A}\Sym^2\mathcal A,
 \qquad \mathcal E_0=\mathcal E_{2,0}.
\]
The map to the common target is evaluation of the first jet at
$U=0$. The symmetry is imposed only at that value. Let $I$ be
the ideal of the node locus. The splitting \eqref{eq:divsplit}
gives locally
\[
 \mathcal E_{j,0}\simeq
   \Sym^2\mathcal A\ \oplus\
   \bigoplus_{b=1}^j U^b(F\otimes\mathcal A),\qquad
 F=\mathcal H^0(\mathcal A).
\]
Their duals are sheaves determined by restriction off the node
locus. Indeed by Proposition~\ref{prop:cubicpic} the two-symbol
coefficient of the dual of the first summand is in $I^2$ in
a local frame. The single-symbol coefficients there are in $I$.
For each positive power of $U$, only the symbol in the second
leg requires a coefficient in $I$. These conditions are also
sufficient by the same presentation. Keeping the unsymmetrized
tensor square at the constant coefficient would leave torsion in
$I\otimes I$, invisible on the smooth locus.

\subsection{Two cochains}

Use the polynomials $J,B_0,D_0,R_0,F_0$ of
Lemma~\ref{lem:cub-overlap}, where $J$ in the present section
denotes the coefficient $\alpha a-k/3$. With primes denoting
differentiation by $v_i$, define a functional $C^\sharp_{ij}$ on
$\mathcal E_0$ with values in $\omega$ by the following table in
the frame at $i$:
\[
\begin{array}{c|ccc}
 &1& U & U^2\\ \hline
 \kappa\kappa& F_0-R_0'&-B_0'&-2B_0\\
 \kappa m&-D_0&-J&0\\
 m\kappa&J'-D_0& J&0\\
 mm&a&0&0
\end{array}
\]
Entries are applied to the coefficients of the indicated monomials.
Define also a functional on $\mathcal E_{1,0}$ with scalar values by
\[
 Q_{ij}=(Jm_1+B_0 h_1-R_0\kappa_1)\kappa_2,\qquad
 h_1=-[U]\kappa_1(U).
\]
The notation is bilinear, with each undifferentiated factor
evaluated at $U=0$. Both formulas define maps on the indicated
complexes. In fact $a,k$ vanish at every node, and
$v_i(I^s)\subset I^s$. Thus $J,B_0$ and their derivatives belong
to $I$, $D_0,R_0,R_0'$ to $I^2$, and $F_0$ to $I^3$.
These are precisely the bounds needed in the two local splittings.

Both cochains are cocycles. For $Q$ write
\[
 Q_{ij}=p\left(\mathbf a,(\alpha,1),
               \frac{T_{1,i}+T_{1,j}}2\right)\kappa_2 ,
\]
where $p$ is the polarization of the cubic. On passing from
$j$ to $i$, $T_{1,i}-T_{1,j}=\mathbf a\kappa_1$ by
Proposition~\ref{prop:divjet}. The addition law for $\mathbf a$
and symmetry of $p$ now give $\delta Q=0$. For $C^\sharp$ the
overlap formula identifies it with the difference of the two
functionals $H_i,H_j$ after projection to $X=Y=0$. This proves
the cocycle identity over the smooth locus, since one can locally
extend any tensor at $X=Y=0$ by a tensor independent of $X,Y$.
All such extensions satisfy the diagonal condition of
Section~\ref{sec:cubic} and the differences are independent of the
extension. The dual sheaves just described prove the cocycle
identities everywhere.

\subsection{The comparison on the symmetric square of the jets}

Set $\mathcal S_2=\Sym^2(J^2_{\rm c}\mathcal A)$. Denote by
$\lambda:\mathcal S_2\to\mathcal E_0$ the map retaining the first
jet through order two and evaluating the second leg at the center.
There is also a map
\[
 \chi:\mathcal S_2\longrightarrow J^1_{\log}\mathcal E_{1,0}.
\]
To construct it, introduce a displacement $V$ of the center with
$V^2=0$ and a further displacement $U$ of that point with $U^2=0$.
Evaluate the first leg at $V+U$ and the other at $V$. This is
defined through order two because $(V+U)^3=0$. In logarithmic
coordinates the composition law follows from
$e^V e^U=e^{V+U}$, and over a smooth center it is the composition
of the two infinitesimal displacements. The two descriptions glue
because they agree over smooth centers and use finite locally
free parameter algebras on the ordinary charts. The first leg
retains its prescribed constant smoothing in $U$ since the original
smoothing is constant in the combined displacement. At $U=0$
both legs have been evaluated at the same shifted center for
every $V$, so the symmetry comparison comes from the symmetric
source. These two comparisons define the map to the homotopy
pullback, including its identifications at $V=0$.

Write $D_1:J^1_{\log}\cO_C\to\omega$ for projection to the
linear coefficient, using the constant splitting by the first
projection. With $C$ as in \eqref{eq:cubicpic}, there is an
identity of cocycles on $\mathcal S_2$,
\begin{equation}\label{eq:parts}
 C^\sharp_{ij}\lambda
     = C_{ij}\Sym^2\Phi+D_1(J^1_{\log}Q_{ij})\chi .
\end{equation}
The map $\Phi$ uses the first coefficient in each of the two jets.
On the smooth locus the identity is integration by parts in
the second leg, as we now check. For two Taylor series at the
center the first summand on the right has the value in
\eqref{eq:cub-overlap} before the total derivative. In the last
summand differentiate $Q_{ij}$ with the two centers displaced
together. Differentiating $\kappa_2$ gives $-h_2$ and cancels all
terms involving $h_2$ in the first summand. Differentiating the
first factor gives
\[
 (J'm_1+J[U]m_1+B_0'h_1-2B_0[U^2]\kappa_1
       -R_0'\kappa_1+R_0h_1)\kappa_2 .
\]
Combining these terms with the terms independent of $h_2$ gives
the displayed table. This check applies to arbitrary Taylor
coefficients by bilinearity. By \eqref{eq:divsplit} the dual of
$\mathcal S_2$ is a sum locally of $\Sym^2\mathcal A^\vee$,
copies of $\mathcal A^\vee$ and free summands. It is a
torsion-free sheaf in degree zero, so the identity of morphisms
holds on the nodal charts. Application of $J^1_{\log}$ to the
cochain $Q$ represents its application to the class of $Q$.
Indeed the two projections of the displacement agree on the
reduction, and the lifts of the relative \'etale charts to the
displacement are canonically identified by formal \'etaleness.

\begin{proposition}\label{prop:parts}
With the ordered alternating input
$x\wedge y\mapsto x\otimes y-(-1)^{|x||y|}y\otimes x$,
take the second constant-smoothing jet of $\kappa_L$ on the
first leg and its value on the second. Collect the two shifts
to obtain
\[
 W_0:\pi^*\textstyle\bigwedge^2\TT_B\longrightarrow\mathcal E_0[2].
\]
As maps $\bigwedge^2\TT_B\to\cO_B[2]$ we have
\begin{equation}\label{eq:partstrace}
 \Tr_\pi(C^\sharp W_0)
      =\pm\frac13\Tr_\pi\left(\rho_3(M^3-MK^2)\right).
\end{equation}
The same formula holds after derived base change and composition
with the exterior square of the tangent differential.
\end{proposition}

\begin{proof}
First work with both legs lifted by $j^2_{\rm c}\kappa_L$, so
the collected tensor takes values in $\mathcal S_2[2]$.
Its projection by $\lambda$ is $W_0$. By \eqref{eq:divks}
the first term on the right of \eqref{eq:parts} applied to this
tensor is the simultaneous cocycle paired with the two
Kodaira--Spencer maps for $(C,L,\omega)$. Proposition~\ref{prop:cubicpic}
computes this term. With determinant evaluation, the averaged
alternating input gives the coefficient $1/6$. The ordered
difference in the statement doubles this coefficient.

The map $\chi$ applied to the two lifted legs gives the first
logarithmic jet of the tensor with only the first leg lifted
to order one. This follows by pulling the two original maps back
to the two displacements, where the factors from $B$ have identical
pullbacks. Hence, after adjunction, the last term on the right of
\eqref{eq:parts} followed by trace factors through
\[
 R\pi_*\cO_C\xrightarrow{R\pi_*d_{\rm rel}}R\pi_*\omega
                    \xrightarrow{\Tr_\pi}\cO_B[-1]
\]
with the common shift. Indeed the first jet of a map out of a
base complex uses the constant splitting on that complex, and
$D_1$ applied to the first jet of a function is its relative
derivative. This argument applies to the class of $Q$ since
$Q$ is a cocycle on the indicated complex.

Here $R\pi_*d_{\rm rel}$ denotes the map on the base obtained
by pulling a function to its first jet by $h$ and applying
$R\pi_*D_1$, using $\pi h=\pi p$. In coordinates this differentiates
relative \v Cech cochains. Only linearity over the base is required.
The displayed composite vanishes on the ordinary universal
stack. Its source is concentrated in degrees zero and one and
its target in degree one, so it is determined by the map on
$\mathcal H^1$. The latter is a map of bundles by
\cite[Tags~0E1J and~0E6N]{Stacks}. It vanishes on smooth fibers
by the residue formula for Serre duality
\cite[(12.1.3) and Theorem~12.1.4]{EHKT}, since the derivative
of a Laurent series has residue zero. The smooth fibers are
dense on the ordinary smooth charts, proving the vanishing.
This gives \eqref{eq:partstrace} on the universal base. Pull back
this equality of maps after pushforward. The jet comparisons,
cup products and relative trace on its two sides commute with
derived base change. In particular no assertion about differentiating
a newly chosen representative on a derived boundary is needed.
\end{proof}

\section{The bilocal cofactor and its restriction to a node}
\label{sec:bijet}

We now take $\sum_i\ell_i=\sum_i(q_i+a_i)=r-2$. The same effective
determinant $\mathcal D_P$ and complex $Q$ as in
\eqref{eq:psidet} have $\rk Q=d=n-1$ and $\chi(Q)=2$.
For each twist $P$ we use the ordered free rows $u,v$ in
$\cof_{A_P}(u\,v\,\Gamma_P)$. The resulting transpose is
\[
 w^{(2)}_P:\mathcal D_P\longrightarrow
             \bigwedge\nolimits^2 A_P[r-2].
\]
We use the alternating map to the tensor square normalized by
$x\wedge y\mapsto x\otimes y-(-1)^{|x||y|}y\otimes x$ on
homogeneous vectors. Thus the evaluation on two ordered covectors
is their exterior product, with no factor $1/2$.
Apply the two counits $\pi^*A_P\to N\otimes P$ after pullback
to the two factors of the fiber square of the curve. This gives a
morphism there with values in
$(N\otimes P)\boxtimes (N\otimes P)[r-2]$, where the indicated
shift applies to the tensor product. Its two evaluations use the
same twist and the same cofactor.

\subsection{Three displacements}

Use the order-three version of $E_j$ in Section~\ref{sec:logjet}.
The constructions there apply to any finite order, since the
exponential, all the transition units and the extension arguments
work coefficient by coefficient. Take the triple fiber product
over the center and truncate by the fourth power of the ideal
of the common zero section. Call this space $T$. Its coordinates
are $(z;U,X,Y)$ with $(U,X,Y)^4=0$. Write $h_0,h_U,h_X,h_Y$
for the four sections given in a smooth coordinate by
$z,z+U,z+X,z+Y$. In the nodal chart for $ab=q$,
$h_V=(e^V a,e^{-V}b)$ for each parameter $V$. In particular
$T$ is finite locally free over the center.

Use $h_X$ as center and $h_Y$ as displaced point for the line
$P$ of \eqref{eq:logR}. This defines a morphism from $T$ to the
order-three displacement space with coordinate $Y-X$ in the given
chart. The local maps agree for a change of charts since they
agree over smooth centers and were constructed on the universal
ordinary family. The same reasoning applies to the change of
center
\[
 (z;U,X,Y)\ \longmapsto\
        (z+U;-U,X-U,Y-U).
\]
It is an involution of $T$ exchanging $h_U,h_0$ and fixing
$h_X,h_Y$. Its pullback preserves $P$ with its specified
trivialization off the graph.

Pull the bilocal morphism back at $(h_U,h_0)$. Including the two
line factors this gives a morphism
\begin{equation}\label{eq:bijetW}
 W^{(2)}:\mathcal D_{\cO}
 \longrightarrow
      (h_U^*N\otimes h_0^*N\otimes\mathcal R)[r-2],
 \qquad
 \mathcal R=P_{h_U}P_{h_0}\mathcal D_{\cO}\mathcal D_P^{-1}.
\end{equation}
This is a map on the whole displacement space, with the
following properties.
\begin{enumerate}[label=\textup{(\roman*)}]
\item On $X=Y$ it is identified with the pullback of the untwisted
bilocal morphism on $C\times_M C$ at $(h_U,h_0)$, independently
of the common value $X=Y$.
\item Under the change of center just given, the tensor changes by
minus the graded transposition. After composing the two factors
with $\theta:N\to\mathcal A[1]$ of Proposition~\ref{prop:kslift}
and collecting shifts, the corresponding tensor in
$h_U^*\mathcal A\otimes h_0^*\mathcal A$ changes by the graded
transposition, with total shift $r$.
\item On the smooth locus, the latter tensor in local frames
satisfies \eqref{eq:cub-trans}.
\end{enumerate}
Indeed at $X=Y$ the unit of the twist and the determinant
identification on coincident sections pull back the untwisted
construction itself. This gives the comparison in (i) before any
restrictions on the two evaluation points. In (ii) the sign change
after collecting the shifts is the symmetry on a pair of copies
of $\cO[1]$. For (iii), \eqref{eq:logdet} gives the inverse
determinant factor $G(z+Y)G(z+X)^{-1}R(X)^{-d}$ in the notation
of \eqref{eq:cub-trans}. The two output frames contribute
$R(U)R(0)$, and the two Atiyah components transform by $B(U)$
and $B(0)$. The line comparison here is made on the ordinary
parameter stack before pullback. All comparisons in (i) and (ii)
are induced by isomorphisms of the input data and the symmetry of
the tensor product, so they include the homotopies of the maps on
the derived family.

\subsection{The balanced scalar and the remaining row}

On the ordered node locus use the notation of
Section~\ref{sec:cutjet}. In this subsection put
$t=Y-X$ and $S(t)=2\sinh(t/2)/t$. Let $B_2(t)$ denote the two
evaluations of $w^{(2)}_{P_t}$ at the node, in the balanced input
identification and the node frame $R$ on both outputs. It has
values in $\bigwedge^2 \xi^*N[r-2]$ before the alternating map
to the tensor square.

\begin{lemma}\label{lem:biscalar}
In logarithmic coordinates at the ordered node,
\eqref{eq:bijetW} is the alternating tensor of $B_2(t)$
multiplied by
\begin{equation}\label{eq:biscalar}
  F(U,X,Y)= S(t)^{-d}\,
       \frac{S(U-Y)S(Y)}{S(U-X)S(X)}
   = 1+\frac{-d t^2+2(Y^2-X^2)-2Ut}{24}
       \pmod{(U,X,Y)^4}.
\end{equation}
\end{lemma}
\begin{proof}
All four sections of the family over the node are the node
section itself, even over the thickening. The line in the rational
frame on the partial normalization and its gluing to the frame
$R$ depend only on $t$. We compute the changes of frames as in
Proposition~\ref{prop:jetbalanced}. On the first branch the marked
divisor points have coordinates $e^X a,e^Y a$. The node determinant
still gives $e^{dt}$, whereas the balanced input on the
normalization now uses $\chi(\nu^*Q)=d+2$. Thus the relative input
factor using $R$ is $e^{(d-2)t/2}$. At a point with coordinate
$e^V a$ the ratio of the local generator $R$ to the logarithmic
generator is
\[
 \frac{e^V-e^Y}{e^V-e^X}\frac{V-X}{V-Y}
       = e^{t/2}\frac{S(V-Y)}{S(V-X)} .
\]
This is an identity of units by cancellation before truncation,
also for $V=X,Y$. The change of input to log coordinates uses the
inverse $d$th power of the ratio at $V=X$. The two output changes
use the ratios at $V=U,0$. The exponential factors cancel and the
remaining product gives \eqref{eq:biscalar}.
\end{proof}

Put $N_\xi=\xi^*N$, let $\sigma:N_\xi\to\Theta$ be the node
quotient, and put $F_\xi=\fib(\sigma)$. The relative tangent
presentation at $ab=q$ gives
\[
 F_\xi=\cofib(U_+\oplus U_-\xrightarrow{df_++df_-}H).
\]
Indeed the fiber of $\xi^*D[1]\to\Theta$ is
$(U_+\oplus U_-)[1]$, and the induced map from the unshifted
branch tangent lines to $H$ is the restriction of $df$.
This identification uses only the truncation triangle on the
ordinary node chart and its derived pullback. It does not require
a splitting of the smoothing direction.

\begin{proposition}\label{prop:bisigma}
The double smoothing component of \eqref{eq:bijetW} has a
canonical zero homotopy on the ordered node locus.
Smoothing the first output gives a map to
$\Theta\otimes F_\xi[r-2]$, whose composite with the inclusion
of the fiber is the ordinary contraction on the first output.
It equals $F(U,X,Y)$ times the following one-row construction.
Take the cofactor on
\[
 K_t=\fib(A_t\xrightarrow{\sigma_t}\Theta)
         \simeq \fib(B\xrightarrow{u_t}H)
\]
with the old rows restricted and one row left free. Apply to
that free output the map $K_t\to F_\xi$ induced by restriction
to the node. Under the equivalence on the right the map factors as
\begin{equation}\label{eq:biresidual}
 K_t\longrightarrow B
 \xrightarrow{\ \lambda_+d\ev_+\ } H\longrightarrow F_\xi,
 \qquad\lambda_\pm=e^{\pm t/2}.
\end{equation}
The minus evaluation with multiplier $\lambda_-$ gives an
identified composite. Smoothing the second output gives minus
the transposed answer before applying the Atiyah maps.
\end{proposition}
\begin{proof}
For a fiber sequence $K\to A\xrightarrow{\sigma}\Theta$ with
$\Theta$ a line in degree zero the exterior square filtration
gives a map
\[
 \bigwedge^2 A\longrightarrow \Theta\otimes K .
\]
To describe its homotopy, take the alternating tensor on $A$,
apply $\sigma$ on the first factor and observe that the composite
with $\id\otimes\sigma$ factors through
$\bigwedge^2\Theta=0$. This is the map to the indicated fiber.
It is natural for morphisms of fiber sequences. In our case both
outputs are restrictions by the same map $A_t\to N_\xi$ in the
node frame. We can therefore make this contraction already on
$A_t$. The block rule with the smoothing row first identifies
the resulting $\Theta\otimes K_t$ component with the one-free-row
cofactor on $K_t$, using $\det A_t\simeq\Theta\otimes\det K_t$
in this order. More explicitly, one can pair with a local row
lifting a row of $K_t$. Changing the lift by a row through
$\Theta$ gives two smoothing rows and vanishes by the same
alternating projection. Equivalently the block rule on the
exterior filtration gives this equality of maps. The line
comparison to the presentation by $u_t$ is unchanged by
Lemma~\ref{lem:cutdetjet}. The scalar \eqref{eq:biscalar}
accounts for the remaining change of frames.

For the restriction of $K_t$, use the conductor presentation in
Lemma~\ref{lem:normaljet}. Before pushforward the fiber of
$D\to \xi_*\Theta[-1]$ is $\nu_*D'$ with
$D'=\TT_{\widehat C/Z}(-z_+-z_-)$. Its map to
$\xi_*(U_+\oplus U_-)$ is zero since its vector fields are
$(a u(a),b v(b))$. This is an equality of sheaf maps on the
ordinary chart. The induced null-homotopy of the map to
$\xi_*\xi^*D$ agrees with that from the endpoint ideal. In fact
the source is a sheaf and the target is in degrees zero and one
on the chart, so the space of homotopies between the same maps
has no ambiguity. Pull this comparison back before composing
with $df$. The resulting map of cofibers to $F_\xi$ factors
through the restriction of $V\otimes P_t$ to $H$ in frame $R$,
with the vanishing at the endpoints just specified. In the
normalization triangle of $V\otimes P_t$ this restriction is the
common endpoint value, with the homotopy between
$\lambda_+\mathrm{res}_+$ and $\lambda_-\mathrm{res}_-$ given by
the fiber of their difference. Passing to the cofibers of the
pointed differential gives exactly \eqref{eq:biresidual}.
The last assertion follows from antisymmetry.
\end{proof}

\section{Duality for the two smoothing terms}\label{sec:bires}

Here we compute the local connecting map for the cubic jet.
The square of the node ideal is needed in this calculation.
In particular the result is sensitive to the first derivatives
of the remaining vector field on the normalization.

\subsection{The two local complexes}

Work over an ordinary smooth chart of the universal family of
curves with a line. Write $R$ for the local ring of the total curve
at $xy=q$, $I=(x,y)$, and $\bar R=R/(q)$. Take the frame
$\omega_i=dx/x=-dy/y$ and trivialize $L$. The relative Atiyah
complex and its zeroth cohomology here are
\[
 \mathcal A=[R e_x\oplus R e_y\oplus R e_m
             \xrightarrow{(y,x,0)}R f],\qquad
 F_{\log}=R v\oplus R e_m,\qquad v=xe_x-ye_y ,
\]
where $f$ is in degree one. The two local complexes to be
considered are
\[
 E_s=\Sym^2\mathcal A,\qquad
 E_l=F_{\log}\otimes\mathcal A .
\]
The corresponding bundles of logarithmic fields are
$G_s=\Sym^2 F_{\log}$ and $G_l=F_{\log}\otimes F_{\log}$.
In the bilocal calculation the first complex occurs for the
constant term in $U$ after transport of the first factor. The
second occurs for positive powers of $U$ after lifting the
first factor through its zero smoothing component. We use
indices $\kappa,m$ on $F_{\log}$ dual to $v,e_m$.

For $e=s,l$ the map $E_e^\vee\to G_e^\vee$ is injective on
degree-zero cohomology, and $E_e^\vee$ has no other cohomology.
The quotients, in the indicated frames, are
\begin{equation}\label{eq:biquot}
 \begin{array}{ll}
 Q_s=(R/I^2)\{\kappa\kappa\}\oplus(R/I)\{\kappa m\},
       &\kappa m=m\kappa,\\
 Q_l=(R/I)\{\kappa\kappa\}\oplus(R/I)\{m\kappa\}.
 \end{array}
\end{equation}
Indeed the symbol covectors $dx,dy$ map to $x,-y$.
For the symmetric square the resolution of their products
is the one in Proposition~\ref{prop:cubicpic}, and for the
mixed entries one uses the original two-generator resolution.
The second complex has only the second slot to resolve.
These calculations also show that $\mathcal H^1(E_e)$ is
$\mathcal Ext_R^2(Q_e,R)$. This is the map dual to the connecting
map $Q_e\to E_e^\vee[1]$ with the shift included. It is computed
by dualizing the resolution formed by appending $G_e^\vee$ to
$E_e^\vee$.

\subsection{The coefficient of the first derivatives}

Fix the smoothing generator $f$ and use the residue of $\omega_i$
on the $x$ branch for the dualizing frame.
For $E_s$ use the symmetric tensor
$f\otimes w+w\otimes f$ of degree one, and for $E_l$ the tensor
$w_{\log}\otimes f$. Over $\bar R$ let
\[
 w=x a_+(x)e_x+y a_-(y)e_y+m e_m,\qquad
 w_{\log}=\xi v+\nu e_m .
\]
The notation for the branch functions means their respective
restrictions to the normalization. Let $m_0,\xi_0,\nu_0$ be
values at the node. A functional on $G_e$ will be written with
coefficients $h_{ab}$ in the four tensor positions, before
combining equal entries in $G_s^\vee$.

\begin{lemma}\label{lem:bires}
Under the connecting map of \eqref{eq:biquot} tensored with
$\omega$, the two degree-one tensors give the following coefficients
of the Cartier boundary on $q=0$, up to the same sign.
\begin{equation}\label{eq:bires}
 \begin{aligned}
 E_s:\quad
 & h_{\kappa\kappa}\big(a_+(0)-a_-(0)\big)
           +(h_{\kappa m}+h_{m\kappa})m_0,\\
 E_l:\quad
 & h_{\kappa\kappa}\xi_0+h_{m\kappa}\nu_0 .
 \end{aligned}
\end{equation}
All $h$ on the right are evaluated at the node. These are the
coefficients for the indicated tensors. General elements of
$\mathcal H^1(E_s)$ can detect the full quotient $R/I^2$.
\end{lemma}

\begin{proof}
The two resolutions, with the last free module in degree zero,
are
\[
 \begin{array}{rclcl}
 R&\xrightarrow{(y,x)^{\rm t}}&R^2&
                  \xrightarrow{(x,-y)}&R,\\[2pt]
 R^2&\xrightarrow{\left(\begin{smallmatrix}y&0\\x&y\\0&x\end{smallmatrix}\right)}
 &R^3&\xrightarrow{(x^2,-xy,y^2)}&R .
 \end{array}
\]
Write $r_1,r_2$ for the dual generators of the first module in
the second resolution. In its top dual cohomology we have
\[
 y r_1=0,\qquad x r_1+y r_2=0,\qquad x r_2=0 .
\]
The quotient $R/I^2\to R/I$ is lifted by the identity in degree
zero, the matrix
$\left(\begin{smallmatrix}x&0&0\\0&x&-y\end{smallmatrix}\right)$
in degree $-1$, and $(x,0)$ in degree $-2$, as is verified by
multiplying the displayed differentials. Thus the generator of
the first top dual cohomology maps to $r=xr_1=-yr_2$.
In particular the inclusion of this line has coefficient one.

For $E_s$ the first two generators of the second resolution are
the products of the covector dual to $f$ with $dx,dy$,
respectively, with the differential convention of the display.
Evaluation on the symmetric tensor gives $x a_+(x),y a_-(y)$.
Indeed each product of covectors is the average of its two
orders, whereas the tensor to be evaluated is their unaveraged
symmetric sum. Their class is therefore
\[
 x a_+(x)r_1+y a_-(y)r_2=(a_+(0)-a_-(0))\,r .
\]
The mixed entry is given by the first resolution and has value
$m_0$. Both entries are thus annihilated by $I$. For $E_l$ the
two copies of the first resolution give precisely $\xi_0,\nu_0$
in the two entries ending in $\kappa$. These computations use
the same dual differential and the same position of the
degree-one generator, since the other generator has degree zero.

In all entries the trace now uses the first resolution. Its
dual generator tensored with $\omega_i$ is the normal generator
of $q=0$ up to a single orientation sign, by the Koszul calculation
of Section~\ref{sec:picardtrace}. Equivalently one first applies
functoriality for $R/I^2\to R/I$ to the term in $r$ and then uses
the same Cartier trace. This proves \eqref{eq:bires} with the same
normalization in the two lines.
\end{proof}

The calculations are maps before specializing the family.
In fact $q$ annihilates the quotients in \eqref{eq:biquot}
and their top dual cohomology. The classical map to that
cohomology shifted by $-1$ factors by adjunction through derived
restriction to $q=0$. There it is computed on $\mathcal H^1$,
since $E_s,E_l$ are in degrees zero and one and the target is a
sheaf in degree one. This description, with the two resolutions
retained, can be pulled back to a derived family. It does not use
exactness of the resolutions after ordinary specialization.

\subsection{Effect of the displacement of the first output}

In the chart above the change of point to
$(e^U x,e^{-U}y)$ transports the tangent generators by the factors
$e^U,e^{-U}$ and fixes the smoothing and scaling generators.
With the node line frame fixed, consider a remaining field over
$\bar R$ with zero smoothing component, given on the two branches
by $w$ in the lemma. After evaluating at the displaced point and
transporting back, subtract its value at $U=0$. The two symbol
coefficients of the difference are
\[
 x\big(a_+(e^Ux)-a_+(x)\big),\qquad
 y\big(a_-(e^{-U}y)-a_-(y)\big).
\]
Consequently it is a multiple of $v$ whose coefficient has value
zero at the node. Indeed its two restrictions are the first
parenthesis and the negative of the second, both zero at their
common endpoint. The scaling coefficient also has value zero.
Thus in the $E_l$ term of \eqref{eq:bires} the positive powers
of $U$ of this difference give zero. This computation concerns
the field in the node frame. A common scalar converting the
logarithmic frames to this frame must still be retained in
applying the extraction operators.

On the ordinary boundary chart the kernel of the smoothing
projection of $\mathcal A$ is the sheaf of the two pointed
branch fields and a common scaling function. In the difference
above its lift to $F_{\log}$ is determined by the calculation
off the node, because $F_{\log}\otimes\bar R$ is locally free
on the reduced boundary family. The mapping space between these
ordinary sheaves is discrete. This explains why the same
calculation applies to the pulled-back map from the smoothing
kernel, using its specified comparison under the displacement.
Interchanging the two branches reverses the sign of $v$ and
of $a_+(0)-a_-(0)$ and interchanges the residue trivializations.
The same first-resolution calculation in the interchanged chart
therefore uses the same orientation factor. One counts a node
only once before passing to the ordered cover.

\section{The complex of coefficients at the diagonal}\label{sec:refined}

We now combine the prescriptions at $U=0$, at $X=Y$ and at the
node. The purpose of keeping all three prescriptions on the level
of complexes is to determine the extension of the overlap formula.
For example, equality of two functionals on smooth fibers alone
would not detect torsion along the node.

\subsection{The parameter algebra}

Work first over the ordinary stack of prestable curves with $L$,
as in Section~\ref{sec:picardtrace}. Use the triple displacement
of Section~\ref{sec:bijet}, and denote by $\mathscr R$ the subalgebra
in the two divisor variables of order at most three whose restriction
to $X=Y$ is independent of the common value. Locally
\[
 \mathscr R=\cO_C+(Y-X)\cO_C[X,Y]/(X,Y)^4
       \ \subset\ \cO_C[X,Y]/(X,Y)^4 ,
\]
where the right side of the equality means the image in the
truncated ring. Denote by $\mathscr R^{(j)}$ the analogous ring
truncated above order $j$. These are locally free over $\cO_C$
by the basis consisting of $1$ and $(Y-X)X^iY^k$ in the allowed
orders. With $U$ adjoined we use the algebra
$\mathscr R'=\bigoplus_{b=0}^3 U^b\mathscr R^{(3-b)}$ in a chart.
It is intrinsic since the diagonal condition is intrinsic.
Write $T_0',T'$ for the spectra of $\mathscr R,\mathscr R'$ over
$C$. Denote by $p$ the map back to $C$ from either of them.

The line $P$ of the difference of the divisor points descends to
the curve over $T_0'$. Indeed near the graph the frame on a nodal
chart is
\[
 R=\frac{u-e^Yx}{u-e^Xx}
   =e^{Y-X}\frac{v-e^{-Y}y}{v-e^{-X}y},
\]
and on a smooth chart we use $(u-z-Y)/(u-z-X)$. The ratios to
the rational frame away from the graph restrict to $1$ on
$X=Y$. The ratios between graph frames have the same property,
since the identification at coincident sections is the unit.
These are precisely units of the smaller algebra. This argument
works on the ordinary charts and commutes with pullback. In
particular the cofactor over these parameters is obtained by
constructing it directly for this line over $T_0'$.

The line $\mathcal R$ of \eqref{eq:bijetW} can be constructed
on the stack of pairs using the inverse determinant factor
$\Lambda_{h_Y}\Lambda_{h_X}^{-1}P_{h_X}^{-d}$, where
$\Lambda=L\otimes\omega$. Its frames in \eqref{eq:cub-trans}
also descend to $T'$, as the scalar transition is $1$ on
$X=Y$. For the maps to $X$ the identification with the actual
determinant ratio holds over the smaller algebra. One can either
use the section comparisons over the larger algebra with their
identity restriction at $X=Y$, or note that the corresponding
unit in a frame restricts to $1$ there. The calculation is made
on the ordinary bundle charts of Section~\ref{sec:logjet} before
the determinant is pulled back to the mapping family.

\subsection{The two conditions on the tensor}

The two evaluations at $h_U,h_0$ are defined over $T'$, even
though each individual divisor point need not be so defined.
Consider first
\[
 \mathcal V=p_*\left(h_U^*\mathcal A\otimes h_0^*\mathcal A
                                    \otimes\mathcal R\right).
\]
Over the inverse image of $\Sigma$ in $T'$, the two evaluation
maps are the same node map. Moreover, there $\mathcal R$ has a
canonical identification with its value at $U=0$, since $P$ is
pulled back from the family over $T_0'$ and the determinant
factor is independent of $U$. In particular the projection to
smoothing in the first leg has a notion of being constant in
$U$ on this inverse image. We impose this by taking the homotopy
fiber of the projected map modulo its constant summand. More
explicitly, use $h_U^*\mathcal A\to h_U^*i_*\mathcal N[-1]$,
tensor with the second leg and line, and project the result after
$p_*$ onto the kernel of evaluation at $U=0$, using the indicated
constant splitting. Denote this fiber by $\mathcal V_{\rm c}$.
Impose symmetry in the value at $U=0$ by putting
\[
 \mathcal E=\mathcal V_{\rm c}
 \mathop{\times}^h_{p_*((\mathcal A\otimes\mathcal A)
                                \otimes\mathcal R|_{U=0})}
       p_*\big((\Sym^2\mathcal A)\otimes\mathcal R|_{U=0}\big),
\]
where the last two pushforwards are from $T_0'$ and factors
from $C$ are pulled back. The recentering involution of Section~\ref{sec:bijet} preserves
the diagonal condition, so $h_U$ on $T'$ is finite flat. In
particular the pullback of the node sheaf here is the ordinary
one before base change. The symmetric inclusion uses the
invariant summand. Restricting to $X=Y=0$ and then to order
two in $U$ gives $p_0:\mathcal E\to\mathcal E_0$ of
Section~\ref{sec:cubparts}.

In the logarithmic frames, write $F_*(U,X,Y)$ for the unit on
the right of \eqref{eq:biscalar}. In a neighborhood of the
node divide the tensor by $F_*$, and identify its first tangent
components by $e^{-U},e^U$ as in \eqref{eq:divsplit}.
The division uses the very same polynomial on the whole chart.
It represents the constant splitting just described at the node
because the two evaluations of $P$ there use the same frame $R$.
In fact the ratio between this splitting and the log one is
$F_*(U,X,Y)/F_*(0,X,Y)$, independent of any choice of input
determinant. The resulting presentation is
\begin{equation}\label{eq:refinedsplit}
 \mathcal E\simeq
   (\Sym^2\mathcal A)\otimes\mathscr R
   \ \oplus\!
   \bigoplus_{b=1}^3 U^b
       (F_{\log}\otimes\mathcal A)\otimes\mathscr R^{(3-b)},
 \qquad F_{\log}=\mathcal H^0(\mathcal A).
\end{equation}
Indeed the constant coefficient is subject to symmetry alone.
At every positive $U$ order the first factor has been replaced
by the fiber of $\mathcal A\to i_*\mathcal N[-1]$, which is
$F_{\log}$. Tensoring this fiber with the entire second complex
is essential. No vanishing condition is imposed on its second
smoothing component separately. This proves \eqref{eq:refinedsplit}
as an equivalence of complexes. It also proves perfectness.
At a smooth center the same description holds in coordinate
frames with no division by $F_*$ and with $\mathcal A$ a bundle.

\begin{proposition}\label{prop:refined}
On the derived mapping family the two Atiyah images of
\eqref{eq:bijetW} give a map
\[
               W:\pi^*\mathcal D_{\cO}\longrightarrow\mathcal E[r].
\]
Its projection by $p_0$ is the map in Proposition~\ref{prop:parts}
pulled back by the differential of the pair, applied to
$w^{(2)}_{\cO}:\det\TT_M\to\bigwedge^2\TT_M[r-2]$.
\end{proposition}
\begin{proof}
We first construct a map out of the symmetric square of a complex
of sections on the ordinary stack of pairs. We shall use the
cofactor only after this construction. Denote the base of the
ordinary family by $B$ and write
\[
 S=T'_0,\qquad p_S:S\to C,\qquad r_U:T'\to S,\qquad
 p=p_S r_U,\qquad \delta:S\to T'
\]
where $r_U$ forgets the displacement $U$ and $\delta$ sets $U=0$.
In particular $r_U\delta=\id$. Put $C_S=C\times_B S$, with
projections $a:C_S\to C$ and $\pi_S:C_S\to S$. Let
$e_0:S\to C_S$ and $e_U:T'\to C_S$ have components $(p_S,\id)$
and $(h_U,r_U)$, respectively. Thus $e_U\delta=e_0$.
Use the line $P$ on $C_S$ from the parameter construction.
Write $i:\Sigma\to C$ for the node immersion and $\mathcal N$
for the smoothing line. Set
\[
 \mathcal F=a^*\mathcal A\otimes P,\qquad
 \mathcal B=a^*(i_*\mathcal N[-1])\otimes P,\qquad
 H=R\pi_{S*}\mathcal F .
\]
Use subscripts $0,U$ for pullbacks along $e_0,e_U$. The map
$\mathcal F\to\mathcal B$ is the smoothing quotient on the first
factor, tensored with $P$.

\smallskip
\noindent\emph{Restriction to the node.}
There is a canonical isomorphism
\begin{equation}\label{eq:p17smoothing}
             \mathcal B_U\simeq r_U^*\mathcal B_0
\end{equation}
restricting to the identity at $U=0$. To see this, the three maps
$p_S,p,h_U$ are flat. For $p_S$ and $p$ this follows from the
parameter bases, and for $h_U$ it follows by recentering. In the
nodal chart the two ideals $(e^U x,e^{-U}y)$ and $(x,y)$ are equal,
and both maps on the closed subscheme $Z$ they define in $T'$
are the same map to $\Sigma$. These statements also identify the
derived inverse images of $\Sigma$, by the three flatness assertions.
In particular
\[
 r_U^*p_S^*(i_*\mathcal N[-1])=p^*(i_*\mathcal N[-1])
\]
has just one cohomology sheaf, even though $r_U$ itself need
not be flat. The maps $e_U$ and $e_0r_U$ agree on $Z$ as maps
to $C_S$, so the line factors agree there. Both sides of
\eqref{eq:p17smoothing} are the direct image under $Z\to T'$
of this same shifted line. The isomorphism is intrinsic.

Apply $e_U^*$ to the counit $\pi_S^*H\to\mathcal F$ to obtain
$r_U^*H\to\mathcal F_U$, and likewise obtain $H\to\mathcal F_0$.
Under \eqref{eq:p17smoothing} the two maps
\[
 r_U^*H\longrightarrow\mathcal F_U\longrightarrow\mathcal B_U,
 \qquad
 r_U^*H\longrightarrow r_U^*\mathcal F_0\longrightarrow
                   r_U^*\mathcal B_0
\]
have a specified comparison. Indeed by adjunction for $Z\to T'$
they are both the restriction of the counit followed by the
adjoint of the smoothing quotient on the same node graph.
This comparison is the identity after setting $U=0$. In particular
it compares the maps of complexes, including the homotopy used to
impose constant smoothing.

\smallskip
\noindent\emph{The two evaluations.}
Over $S$ form
\[
 J_P=(r_{U*}\mathcal F_U)
             \times^h_{r_{U*}\mathcal B_U}\mathcal B_0 .
\]
The second arrow is the adjunction unit followed by
\eqref{eq:p17smoothing}. The preceding comparison gives
$j_P:H\to J_P$. Let $v:J_P\to\mathcal F_0$ be evaluation at
$U=0$. Then $vj_P$ is the counit at $e_0$. Define
\[
 D_P^{(2)}=(J_P\otimes\mathcal F_0)
       \times^h_{\mathcal F_0^{\otimes2}}\Sym^2\mathcal F_0 ,
\]
where the first arrow is $v\otimes\id$. We have a map
\begin{equation}\label{eq:p17symmetric}
                  \Sym^2 H\longrightarrow D_P^{(2)} .
\end{equation}
Its first component is the invariant inclusion followed by
$j_P\otimes(vj_P)$ and its second is $\Sym^2(vj_P)$. The
comparison follows from naturality of the invariant inclusion.
In particular it uses the same value at $U=0$ in both components.

Let $D$ denote the inverse determinant factor on $S$ in the
definition of $\mathcal R$. Its pullback to the larger parameter
space is $\Lambda_{h_Y}\Lambda_{h_X}^{-1}P_{h_X}^{-d}$.
For precision, the descent of this line and its determinant
comparison can be checked in local frames on the ordinary charts
of Section~\ref{sec:logjet}. The ring for the two divisor
parameters is the fiber product of the full truncated ring and
$\cO_C$ over the ring of the parameter diagonal, with the latter
map given by constants. Thus a transition unit restricting to
$1$ along the diagonal is a unit of the smaller ring, as is its
inverse. The displayed line has such transitions in frames using
one frame of $\Lambda$ and the graph frame of $P$. The actual
determinant ratio has its specified unit on the zero section
of $S$. Choose any frame lifting that unit. The comparison of
the two frames over the larger ring restricts to $1$ on the
diagonal by the equal-section comparison in \eqref{eq:logdet}.
It therefore descends. Uniqueness follows from the inclusion
of the smaller ring in the larger one. This argument takes place
before pullback to the stack of maps.

We claim that
\begin{equation}\label{eq:p17target}
             p_{S*}\big(D_P^{(2)}\otimes D\big)\simeq\mathcal E .
\end{equation}
Indeed $P_U\otimes r_U^*P_0\otimes r_U^*D=\mathcal R$.
Tensor the defining square of $J_P$ by $\mathcal F_0\otimes D$
and apply $p_{S*}$. The projection formula identifies its
upper left input $p_{S*}((r_{U*}\mathcal F_U)\otimes
\mathcal F_0\otimes D)$ with $\mathcal V$. For the smoothing
term the unit into $r_{U*}r_U^*\mathcal B_0$ has a retraction
given by $\delta$, and this splitting persists after tensoring.
Thus taking the pullback over that term against its constant
summand is precisely taking the fiber of projection to its
complement. This gives $\mathcal V_{\rm c}$. The second pullback
imposes symmetry at $U=0$, proving \eqref{eq:p17target}.
Here tensor product is derived and preserves finite homotopy
limits. For the finite maps in this calculation direct image
is restriction of scalars and the projection formula is
associativity of derived tensor product.

\smallskip
\noindent\emph{Application to the cofactor.}
Pull \eqref{eq:p17symmetric} tensored with $D$ back to the family
of stable maps. In doing so we pull back the whole diagram over
$B$. The finite direct images commute with this derived base
change by restriction of scalars. For $H$ this follows from the
flat curve and the affine \v Cech calculation of
Section~\ref{sec:logjet}. The identifications of the node
graphs are pulled back as well. No new kernel of a smoothing
map on a classical special fiber enters the construction.

In this family $D=\mathcal D_{\cO}\mathcal D_P^{-1}$, with the
untwisted determinant pulled back to $S$. Pushing forward
$\theta\otimes\id_P$ gives $A_P\to H[1]$. Compose the twisted
cofactor with the two copies of this map. Explicitly on $S$ the
composite, before tensoring by $D$, is
\[
 \mathcal D_P\xrightarrow{w^{(2)}_P}
     \textstyle\bigwedge^2 A_P[r-2]\longrightarrow
     (\Sym^2 H)[r] .
\]
For the last arrow use the ordered alternating inclusion from
Section~\ref{sec:bijet}, apply the two shifted maps and collect the
shifts. The result is invariant because transposing the two
shifts contributes $-1$. Its factorization through the invariant
summand preserves the ordered tensor. Tensor by $D$, compose
with \eqref{eq:p17symmetric} and use adjunction for $p_S$ and
\eqref{eq:p17target}. This gives $W$ with the claimed source and
target. Naturality of the counit identifies its two components
with the two Atiyah evaluations in \eqref{eq:bijetW}.

Finally $p_0$ sets $X=Y=0$ and truncates the remaining
displacement at order two. At this specialization $P$ and $D$
have their specified units, and $H$ specializes to the pullback
of $R\pi_*\mathcal A$ by the center projection. The construction
of $j_P$ specializes to $j_{\rm c}^2$ on the counit, since
\eqref{eq:p17smoothing} uses the identical node graph. In
particular this specialization is taken on the evaluation
diagram itself. It does not require the formation of
$r_{U*}\mathcal F_U$ to commute with ordinary base change
along the zero section of $S$. More explicitly the restriction
map to the displacement with $X=Y=0$ is induced by the unit
$G\to k_*k^*G$ for its closed immersion $k$ in $T'$, on
both the evaluation and the smoothing terms. Applied to a
counit this is its pullback to the smaller displacement.
Proposition~\ref{prop:kslift} identifies the resulting untwisted
map with $\kappa_L$ composed with the tangent differential of
the pair. The comparison is a homotopy on the whole curve.
The construction of $j_P$ and the invariant inclusion are
functorial in this homotopy, so the comparison holds in both
pullbacks defining $\mathcal E_0$. This proves the assertion
about $p_0W$.
\end{proof}

\subsection{The connecting class of the overlap}

On the ordinary stack write $G=\mathcal H^0(\mathcal E)$, a vector
bundle by \eqref{eq:refinedsplit}. We have an exact sequence
\begin{equation}\label{eq:refinedquot}
 0\longrightarrow\mathcal E^\vee\otimes\omega
 \longrightarrow G^\vee\otimes\omega
 \longrightarrow\mathcal Q\longrightarrow0.
\end{equation}
Here the first term is a sheaf by \eqref{eq:biquot}. The local
summands of $\mathcal Q$ are the quotients there with the
corresponding dual parameter modules and the frame of $\omega$.
In particular $\mathcal Q$ is supported on the first infinitesimal
neighborhood of $\Sigma$.

Apply $H_i$ of Section~\ref{sec:cubic} to the components of $G$ in
the original logarithmic frames, with values in $\omega$. These
define regular local sections of $G^\vee\otimes\omega$. To use
\eqref{eq:refinedsplit} one must first multiply the coefficients
in that splitting back by $F_*$. By Lemma~\ref{lem:cub-overlap}
and the table of Section~\ref{sec:cubparts} one has
\[
                   H_i-H_j=p_0^* C^\sharp_{ij}
\]
as functionals on $G$. Indeed this is an equality on smooth
centers, and both sides are regular on the ordinary charts.
The right hand side belongs to the first term of
\eqref{eq:refinedquot}. The images of $-H_i$ therefore define
a section $\bar H$ of $\mathcal Q$ with
\begin{equation}\label{eq:refinedconnecting}
                 p_0^*[C^\sharp]=\partial\bar H .
\end{equation}
This uses the torsion-free inclusion on the ordinary universal
curve. All maps of complexes in \eqref{eq:refinedconnecting} are
pulled back afterwards. In particular the same conclusion does
not follow by deleting the singular locus on the moduli of maps.

\section{The remaining rows at a normalized node}\label{sec:cutrows}

We determine the endpoint meaning of the two branch derivatives
and the vertical component in the Atiyah algebra. This computation
takes place after imposing the smoothing row. It will also give a
single residue formula for the cut polynomial $W_m$ associated
with $L_m$.

Fix $m\geq1$ and assume
$\sum_i(p_i+a_i)=\sum_i(q_i+a_i)=r-m$. Use the notation of
Section~\ref{sec:cutjet}, now with $t^{m+2}=0$. At the node one
only needs the degree-zero line whose pullback to the partial
normalization has the frame $p$ with endpoint values
$\lambda_\pm=e^{\pm t/2}$ in frame $R$. This description defines
the line directly by gluing, to any order. Lemmas~\ref{lem:normaljet}
and~\ref{lem:cutdetjet} apply without change, since their proofs
use only the invertibility of the two weights and
$\lambda_+\lambda_-=1$. Write
\[
 F_t=\fib(\sigma_t)=\fib(u_t),\qquad
 \rk F_t=r-1,\qquad \rk B=r-1+n .
\]
After the smoothing row and the original insertions there are
$m-1$ free rows on $F_t$.

\subsection{The first derivatives on the two branches}

Let $\mathcal A=\operatorname{At}_{\rm rel}(L)$ and use the
morphism $\theta:N\to\mathcal A[1]$ of
Proposition~\ref{prop:kslift}. Define
\[
 \mathcal K_t=\fib(\mathcal A\otimes P_t\to\xi_*\Theta[-1]),
 \qquad
 \mathcal F_t=\fib(N\otimes P_t\to\xi_*\Theta).
\]
In particular $R\Gamma(\mathcal F_t)=F_t$. The projection of
$\theta$ to $D[1]$ is the boundary in the definition of $N$.
It therefore gives a lift
$\mathcal F_t\to\mathcal K_t[1]$. Choose coordinates $x,y$ at the
branches and a frame for $L$ near $\xi$. In the node frame $R$ the
symbol of a section of $\mathcal K_t$ has branch expressions
$x a_+(x)\partial_x$ and $y a_-(y)\partial_y$.
Denote by $\kappa_\pm$ the two values $a_\pm(0)$, and by $m_0$
the coefficient at the node of the infinitesimal scaling
$v\partial_v$ in the fiber coordinate $v$ of $L$. These are
independent of the coordinates and of the frame of $L$. Indeed
a change of frame adds the derivative of a unit along a field
vanishing at the two endpoints. Use the same notation for the
resulting rows $F_t\to\cO_Z[1]$ after the lift and pushforward.

\begin{lemma}\label{lem:branchrows}
Write $c_\pm=\ev_\pm^*c$, where $c=c_1(TX)$, and denote by
$\psi_\pm$ the new cotangent classes on $Y$. Interpreting their
differentials as rows on $B=j^*\TT_Y$, restricted to $F_t$, we
have
\begin{equation}\label{eq:branchrows}
 \kappa_+=-\lambda_+\psi_+,\qquad
 \kappa_-=-\lambda_-\psi_-,\qquad
 m_0=\lambda_+c_+=\lambda_-c_- .
\end{equation}
\end{lemma}
\begin{proof}
We specify the maps used for the restriction, since an equality
of ordinary fiber values alone would be insufficient here.
Put $\widehat L=\nu^*L$. On the normalized curve let
$\widehat{\mathcal A}'$ be its relative Atiyah complex with symbol
in $D'=\TT_{\widehat C/Z}(-z_+-z_-)$, and set
$\widehat N'=\cofib(D'\to\nu^*V)$. The sheaf version of the
conductor triangle \eqref{eq:cutDprime} gives
\[
 \mathcal K_t=\fib(\nu_*D'\to P_t[1]),\qquad
 \mathcal F_t=\cofib(\nu_*D'\to V\otimes P_t).
\]
In the first formula the arrow is the classifying differential
of $L$ composed with the conductor map and twisted by $P_t$.
In particular on an open trivializing $L$ the first fiber splits
as $P_t\oplus\nu_*D'$. This justifies the evaluation of the
three coefficients, first on the ordinary relative chart and
then by pullback.

Let $a:V\to\cO_C[1]$ be the morphism used in
Proposition~\ref{prop:kslift}. We have a diagram of triangles
\[
\begin{array}{ccccc}
 \mathcal K_t &\longrightarrow& \fib(a)\otimes P_t
                                  &\longrightarrow&\mathcal F_t\\
 \downarrow &&\downarrow&&\downarrow\\
 \nu_*\widehat{\mathcal A}' &\longrightarrow&
 \nu_*\nu^*\fib(a) &\longrightarrow& \nu_*\widehat N'.
\end{array}
\]
Indeed the first two vertical arrows are induced on fibers by
restriction $P_t\to\nu_*\cO_{\widehat C}$ in the frame $p$, with
the identity on the pointed symbol $\nu_*D'$.
The comparison of maps to the shifted structure sheaf is the
restriction of the homotopy from
Proposition~\ref{prop:kslift}. Pullback of the classifying map
for $L$ gives the one for $\widehat L$ without a divisor at either
new endpoint. The differential of the normalized map on $D'$ uses
the endpoint ideal as in Lemma~\ref{lem:normaljet}. These facts
identify the right vertical arrow after pushforward with the map
$F_t\to B$ of that lemma. Hence the lift to the normalized Atiyah
complex is the differential of the normalized pointed pair,
restricted along $F_t\to B$.

For the pointed pair the action on the line $\widehat L|_{z_\pm}$
is evaluation of the scaling coefficient at the endpoint. These
lines are canonically $\ev_\pm^*\det TX$ since the old sections
are disjoint from $z_\pm$. The action on the normal line of the
plus endpoint is evaluation of the coefficient of $x\partial_x$.
In fact the infinitesimal automorphism
$x\mapsto x+\epsilon x a_+(x)$ acts on its tangent frame by
$1+\epsilon a_+(0)$, and the cotangent frame has the inverse
action. Intrinsically this is the first-jet quotient of vector
fields preserving the section by those vanishing to second order,
with the differential of inversion for the cotangent line as in
Lemma~\ref{lem:psirows}. The same calculation applies to $y$.
Thus in the normalization frame the three rows are the
differentials of the two tangent lines and of the endpoint
value of $\widehat L$. Passing to $R$ multiplies each by its
endpoint value $\lambda_\pm$. Differentiating a local extension
of that change of frame adds nothing to the symbol coefficient
because the field vanishes at the endpoint.
Finally, if $h:Z\to X$ is evaluation at the node, let
$\delta:H\to\cO_Z[1]$ be the pullback of the classifying
differential of $\det TX$. The difference
$\lambda_+c_+-\lambda_-c_-$ on $B$ is $\delta u_t$, with the
endpoint identifications of the derived diagonal understood.
The given null-homotopy of $u_t$ on $F_t$ gives the required
homotopy of these two rows. This proves \eqref{eq:branchrows}.
\end{proof}

For $m=2$ it matters that the residual section is retained on the
whole curve. Indeed, before evaluating the two outputs of
$\bigwedge^2 A_t$, contract the first by $\sigma_t$. The composite
with the same smoothing on the second output vanishes through
$\bigwedge^2\Theta=0$, giving the map to $\Theta\otimes F_t$ of
the exterior filtration. By adjunction its second output is a
section of $\mathcal F_t$, with the line and shift of the contracted
cofactor understood. Applying $\theta$ to this section gives a
section of $\mathcal K_t[1]$. In particular the symbol comes from
$\nu_*D'[1]$, and one can take the first derivatives on the
normalization as in \eqref{eq:branchrows}. Retaining only the
ordinary value of that symbol at the node would lose both
derivatives. If the other output is smoothed first, the unshifted
alternating tensor gives the negative of the transposed map.
These statements apply after the twist has been fixed and before
restricting the residual section to any infinitesimal neighborhood.

\subsection{Extraction of the cut polynomial}

For a product $\rho$ of $m-1$ endpoint rows define
\[
 D_Z(t;\rho)=
 \cof_B\big(\textstyle\bigwedge^n u_t^\vee,\rho,j^*\Gamma\big)
                  \in H^{r-1}(Z,\omega_Z)[t]/(t^{m+2}).
\]
A row on $F_t$ in \eqref{eq:branchrows} is inserted using the
indicated row from $B$. By the cofactor block rule the expression
only uses its restriction to $F_t$. Equivalently one may take
the cofactor on $A_t$ with the smoothing row first and then the
rows on its fiber, in the balanced identification. Extend
$D_Z(t;-)$ linearly in its row argument. Define
\[
 \rho_{m-1}(t)=[w^{m-1}]
       \frac{\exp(tw m_0)}{(1+w\kappa_+)(1-w\kappa_-)} .
\]
All these rows have total degree two, so the products are ordinary
symmetric products in the total Hodge grading.

\begin{proposition}\label{prop:cutpoly}
With $\cB(W_m)$ the ordered cut sum in the universal curve formula,
\begin{equation}\label{eq:cutpoly}
 \cB(W_m)=(m+1)![t^{m+1}]S(t)^{-m-2}
   \sum_{\text{\rm ordered cuts}}\Tr_Z D_Z(t;\rho_{m-1}(t)).
\end{equation}
In particular for $m=2$ the extra row is
\begin{equation}\label{eq:cubrow}
 -\kappa_++\kappa_-+t m_0
     =e^{t/2}\psi_+-e^{-t/2}\psi_-+t e^{t/2}c_+ .
\end{equation}
The identity specifies the required trace at the cut. It makes no
assertion that a higher jet on the whole family induces these rows.
\end{proposition}
\begin{proof}
For an indeterminate $z$ we use
\[
 (m+1)![t^{m+1}]\,S(t)^{-m-2}e^{tz}
        =\prod_{h=0}^m(z+h-m/2).
\]
Indeed the coefficient is the residue at $t=0$ of
$e^{tz}dt/(2\sinh(t/2))^{m+2}$. Putting $v=e^t-1$ makes the
residue the coefficient of $v^{m+1}$ in $(1+v)^{z+m/2}$, before
multiplying by $(m+1)!$. By the weighted diagonal calculation
in Proposition~\ref{prop:smoothtrace} the summand indexed by
$\gamma_\alpha$ has weight $e^{t\mu_\alpha}$ with the sign
$(-1)^{|\gamma_\alpha|}$. The term of $\rho_{m-1}$ indexed by
$u,b,j\geq0$ with $u+b+j=m-1$ contributes
\[
 (-1)^b \frac{t^j}{j!} e^{t(u+j-b)/2}
              \psi_+^u\psi_-^b c_+^j .
\]
Using the residue identity with
$z=\mu_\alpha+(u+j-b)/2$ and differentiating $j$ times in $z$
divided by $j!$ gives the scalar
\[
 (-1)^b [a^j]\prod_{h=0}^m
       \big(b_\alpha-b-1+h+a\big),
 \qquad b_\alpha=\mu_\alpha+1/2 .
\]
These are exactly the summands of $W_m$. This proves
\eqref{eq:cutpoly}, and the linear term in $w$ gives
\eqref{eq:cubrow}. Under exchange of the branches and $t\mapsto-t$
the two $\kappa$ rows are exchanged and $m_0$ is preserved by
\eqref{eq:branchrows}. Thus $\rho_{m-1}$ acquires the sign
$(-1)^{m-1}$ by $w\mapsto-w$. The normal determinant signs
cancel as in Proposition~\ref{prop:smoothtrace}, and extraction
of degree $m+1$ gives a second sign $(-1)^{m+1}$. The answer is
independent of the chosen order, with the factor $1/2$ for
unordered nodes still to be applied to \eqref{eq:cutpoly}.
\end{proof}

\section{From the connecting class to the ordered cut}\label{sec:transfer}

Let $W$ be the map of Proposition~\ref{prop:refined}, with both
outputs already mapped to the relative Atiyah complex. Put
\[
 \mathfrak T=\Tr_M\Tr_\pi\big((p_0^*C^\sharp) W\big).
\]
Here and below a cocycle denotes also its class. The source line of
$W$ is $\pi^*\det\TT_M$, so the product inside the two traces is in
$H^{r+1}(C,\omega_\pi\otimes\pi^*\omega_M)$. An evaluation on the closed node alone loses the two derivatives
of the residual field. We determine the comparison on the
thickening defined by the square of the node ideal.

\subsection{The map to the top cohomology sheaf}

For this calculation take the ordinary universal curve with $L$
first. Dualizing \eqref{eq:refinedquot} with values in $\omega$
and using the two free resolutions in Section~\ref{sec:bires} gives
\[
 G\longrightarrow\mathcal E\xrightarrow{\delta}
       \mathcal T[-1],\qquad
 \mathcal T=\mathcal Ext^2(\mathcal Q,\omega)=\mathcal H^1(\mathcal E).
\]
Pairing with $\partial\bar H$ is, up to the connecting sign, projection
by $\delta$ followed by the map to $\omega[1]$ dual to
$\bar H:\cO_C\to\mathcal Q$. Near a specified node the ideal $I^2$
annihilates $\mathcal T$, so $q=xy$ annihilates it. By adjunction
$\delta$ there is computed after derived restriction of its source
to the Cartier divisor $q=0$ on the base. The subsheaf
$\mathcal T[I]$ killed by $I$ is the image of
$\mathcal Ext^2(\mathcal Q/I\mathcal Q,\omega)$, by the explicit
dual resolutions. On this subsheaf the dual of $\bar H$ uses only
its reduction modulo $I$. The trace on this summand is the Cartier
connecting map by Lemma~\ref{lem:bires}. If several nodes are present,
the formal neighborhoods of their sections are disjoint over a chart
distinguishing the nodes. This gives a sum before descending by
permutations of the nodes.

\subsection{Evaluation on finite neighborhoods of the center}

We retain the notation $S,p_S,C_S,\mathcal F,H,D,J_P$ of the proof
of Proposition~\ref{prop:refined}. All the constructions up to the
last paragraph of the proof of Lemma~\ref{lem:transfer} are made on
the ordinary stack of pairs. Let $I$ be the ideal of $\Sigma$ on
$C$ and put $C_2=V(I^2)$, $C_1=\Sigma$. Set
$S_i=S\times_C C_i$ for $i=1,2$ and use $i_2:C_2\to C$
for the closed immersion. We write $I$ also for its extension
to $S$. These conventions concern the center of the displacements.

For the second copy of the curve let $J$ be the ideal of the section
$e_0:S\to C_S$. For $a\geq4$ set
\[
 D_a=V(J^a)\subset C_S,\qquad
 H_a=R(\pi_S|_{D_a})_*\big(\mathcal F|_{D_a}\big).
\]
Here $D_a$ is the ordinary closed subscheme defined by the ideal
power and the restriction of the perfect complex is derived. In particular we do not assume flatness of the terms over $S$.
The map $D_a\to S$
is finite, since locally its ring is generated as a module by
the monomials of degree less than $a$ in differences of algebra
generators from their values on the section. In fact $H_a$ is
perfect. Before adjoining the divisor parameters the neighborhood
is finite over the regular center on the smooth chart, so its
module has locally a finite free resolution
\cite[Tag~00OC]{Stacks}. The neighborhood here is its flat pullback
and the restriction of $\mathcal F$ is locally a bounded complex
of free modules on that neighborhood. The maps $e_U,e_0$ both
land in $D_a$. Indeed $e_U$ maps $J$ into $(U)$ and $U^4=0$.
The two maps into $D_a$ still agree on the inverse image of
$\Sigma$ in $T'$.

It follows that the map $H\to J_P$ factors compatibly through
each $H_a$. To see this, use the counit for the finite map
$D_a\to S$ and pull it to the two graphs. The comparison of
their smoothing projections is the adjunction on the common
node graph of \eqref{eq:p17smoothing}, now applied to this
counit. The restriction $H\to H_a$ respects the two counits
by the unit and counit identities for composition. This proves
the factorization with the specified homotopy. In particular the
map \eqref{eq:p17symmetric} factors through $\Sym^2 H_a$, with
symmetry at zero unchanged. Put
\[
 L_a=H_a|_{S_2},\qquad
 B_a=p_{S*}(\Sym^2 H_a\otimes D).
\]
Let $p_2:S_2\to C_2$ denote the projection. Since $p_S$ is finite
flat, $Li_2^* B_a=p_{2*}(\Sym^2 L_a\otimes D|_{S_2})$ by
associativity of derived tensor product.

\begin{lemma}\label{lem:finitecontrol}
The complex $L_a$ has no cohomology above degree one and
$\mathcal H^1 L_a$ is an invertible sheaf on $S_2$. In particular
$Li_2^*B_a$ has no cohomology above degree one and
\begin{equation}\label{eq:finitemixed}
 \mathcal H^1(\Sym^2 L_a)
      =\mathcal H^1 L_a\otimes\mathcal H^0 L_a .
\end{equation}
Here the ordered sum $f\otimes w+w\otimes f$ has image
$f\otimes w$ under projection onto the first smoothing slot.
Locally at each node the image of
$\mathcal H^0 L_6\to\mathcal H^0 L_4$ is represented by
actual sections of the relative Atiyah complex on the second
curve over $S_2$, on an affine neighborhood of the node.
\end{lemma}

\begin{proof}
We give the computation including the possible higher Tor terms.
Use a nodal chart $xy=q$ for the center, $uv=q$ for the second
curve, and trivialize $L$ and $P$. Denote the coordinate ring of
$S$ in this chart by $A$ and that of the neighborhood on the
second curve by $B$. Thus $B$ is flat over $A$, and locally
\[
 J=(u-x,v-y),\qquad
 B/(u,v)=A/(q).
\]
One may use an \'etale coordinate chart with the chosen lift of
the section, deleting the other sheets over the section. The
displayed identities hold near it, since the diagonal of an
\'etale map is open and the singular section in the chosen chart
has the prescribed lift. Equivalently these are identities of
local rings at the specified section. The finite neighborhoods
are unchanged by such a lift, by formal \'etaleness.

Take the length-two free resolution $K^\bullet$ of $A/I^2$
in degrees $-2,-1,0$ from Section~\ref{sec:bires}. The resolution
is exact over $A$ by flatness over the center. Form
\[
 E^\bullet=K^\bullet\otimes_A
     [B e_u\oplus B e_v\oplus B e_m
                           \xrightarrow{(v,u,0)}B f].
\]
As a complex of $A$-modules $L_a$ is computed by
$E^\bullet/J^aE^\bullet$. We use this model only to compute
cohomology and the restriction maps. The derived symmetric square
in \eqref{eq:finitemixed} is taken over $A/I^2$.
The last term of $E^\bullet$ is $B f$ in degree one and
\[
 d(E^0)=N f,\qquad N=(u,v,x^2,xy,y^2),\qquad J^2\subset N .
\]
Consequently $\mathcal H^1 L_a$ in this frame is $B/N=A/I^2$,
generated by $f$. This line is intrinsic since the quotient
at the second node is the smoothing line with its twist $P$.
Locally the top projection splits by the choice of this
generator in degree one, in the derived category over $A/I^2$.
The other summand has cohomology in degrees at most zero.
The square of the shifted line is zero in the symmetric square,
and the square of the other summand has no positive cohomology.
This proves \eqref{eq:finitemixed}. Intrinsically project the first slot of the invariant tensor to
$\mathcal H^1 L_a[-1]$. Its further projection on the second
slot factors through the symmetric square of this shifted line,
which is zero. This gives the map to
$\mathcal H^1 L_a[-1]\otimes\tau_{\leq0}L_a$. On degree one
it is the isomorphism just computed. Thus the calculation is
independent of the splitting. In particular its
normalization is given by projecting the invariant tensor to the
first smoothing slot.

Take a degree-zero cycle modulo $J^6$, with lift $z\in E^0$.
Then
\[
 dz\in J^6 B f\subset J^4 N f=d(J^4 E^0).
\]
Choose $z'\in J^4 E^0$ with $dz'=dz$. The cocycle $z-z'$
in the untruncated complex has the same image as $z$ modulo
$J^4$. Flatness of $B$ over $A$ identifies the untruncated
complex after augmentation of $K^\bullet$ with the displayed
two-term complex over $B/I^2 B$. Its degree-zero cycles are
the required sections. This argument uses the power six only
to compare with the power four. It makes no assertion that
$D_4$ or $D_6$ is flat.
\end{proof}

\subsection{The connecting morphism on the two evaluations}

Write $\mathcal T=i_{2*}\mathcal T_2$ as above. By adjunction the
morphism to $\mathcal T[-1]$ on $B_a$ is a map
\[
 Li_2^* B_a\longrightarrow\mathcal T_2[-1].
\]
In computing its target we may first restrict $\mathcal E$
and then project to degree one. In fact
$\mathcal H^1(Li_2^*\mathcal E)=i_2^*\mathcal H^1(\mathcal E)
=\mathcal T_2$ by the two-term presentations
\eqref{eq:refinedsplit} and $I^2\mathcal T=0$. The adjoint of
$\delta$ induces the identity on this sheaf. The mapping space
for the displayed map is discrete and its degree-zero morphisms
are exactly the maps from $\mathcal H^1(Li_2^* B_a)$ to
$\mathcal T_2$. Indeed the source lies in degrees at most one
by Lemma~\ref{lem:finitecontrol}, whereas the target is a sheaf
in degree one. The truncation triangle and orthogonality of
degrees give both assertions. This is the reason to pass to the
finite neighborhoods. The symmetric square of the original
proper pushforward can have a nonzero second cohomology sheaf.

\begin{lemma}\label{lem:transfer}
After composition with the two evaluations of the same twisted
section complex the map to $\mathcal T[-1]$ factors through
$\mathcal T[I][-1]$. In the splitting \eqref{eq:refinedsplit},
after division by $F_*$, its positive $U$ components are zero.
At $U=0$ the map takes the smoothing quotient on one leg and
the rows
\[
                    \kappa_+-\kappa_-,\qquad m_0
\]
on the remaining leg, in the two positions of $Q_s$ respectively.
The second row pairs with $h_{\kappa m}+h_{m\kappa}$.
The input uses the ordered alternating tensor of
Section~\ref{sec:bijet}.
\end{lemma}

\begin{proof}
We first define the endpoint map on the finite presentation.
Over $S_1$ restrict $H_a$ to the ordinary neighborhood of the
node, using the canonical map from its derived restriction to
the pushforward from the classical fiber product. This map is
induced by the quotient from a derived tensor product of rings
to its zeroth cohomology. The latter pushforward has the local
presentation
\[
 [B_0^3\xrightarrow{(v,u,0)}B_0],
 \qquad B_0=(B/IB)/(u,v)^a .
\]
Its projection in degree one to the smoothing line is evaluation
at $u=v=0$. On the kernel of this projection in the derived
sense one obtains a sheaf in degree zero, the kernel of the row
$(v,u,0)$. For a vector $(b_+,b_-,m)$ in this kernel, both
$b_+$ and $b_-$ have zero constant term. Indeed the coefficients
of $v,u$ in $v b_++u b_-$ vanish. Define the endpoint rows by
\[
 [u]b_+(u,0),\quad [v]b_-(0,v),\quad m(0,0).
\]
These are intrinsic. The first two are the induced endomorphisms
of the two branch tangent lines, since $b_+(0,v),b_-(u,0)$
vanish modulo $(u,v)^{a-1}$. A change of frame of $L$ adds the
derivative of a unit along a symbol with zero value, which does
not change the last row. Tensoring by $P$ leaves the common value
of its frame at the node. These statements give globally defined
rows on the ordered cover, with the exchange of branches as in
Section~\ref{sec:bires}.

Apply the symmetric square filtration for the smoothing quotient
of this two-term complex. The square of the shifted quotient line
is zero. Its mixed quotient has one smoothing entry and one
kernel entry. Take the difference of the first two rows and the
last row on the kernel entry. The quotient $\mathcal Q\to
\mathcal Q/I\mathcal Q$ gives the inclusion of the dual classes
in $\mathcal T[I]$ of Lemma~\ref{lem:bires}. In local frames
use the constant term in $U$ after the division in
\eqref{eq:refinedsplit}. This describes the candidate map on
$\mathcal H^1(Li_2^*B_a)$ by first restricting to $S_1$.
We verify equality with the given map to $\mathcal T_2$
locally. In particular the calculation will verify descent of
this expression with its indicated coefficient frames.

It suffices to use $a=6$, since the evaluation through $H_6$
factors through $H_4$. By \eqref{eq:finitemixed} and the last
assertion of Lemma~\ref{lem:finitecontrol}, the calculation
after passage to $H_4$ can be made on the ordered sums
$f\otimes w+w\otimes f$ on a single affine neighborhood of
the node. More precisely take the complex of sections of
$\mathcal F$ on that neighborhood. Its maps to $H_4$ and to
the evaluated jets use the same restrictions of sections and
the same comparison on the common node graph. Its top generator
maps to the generator of $\mathcal H^1 L_4$. Every second entry
coming from $L_6$ lifts locally to this complex over $S_2$
by the cycle calculation. Thus no splitting of the global
proper pushforward or of its smoothing map is used.

The line factor on the two evaluations, relative to the node
frame $R$ of $P$ and the local input frame, changes to logarithmic
frames by the product of the two output ratios in the proof of
Lemma~\ref{lem:biscalar} and the inverse $d$th power of the
ratio at $X$. In these frames the product is
$e^{(2-d)t/2}F_*$, with $t=Y-X$. This calculation of transition
units holds in the whole nodal chart by restriction from smooth
centers. After the division by $F_*$ the common factor is
independent of $U$. We keep this factor with the determinant
until restoring its balanced frame at the node.

For the positive $U$ coefficients we spell out the effect of
the lift in Proposition~\ref{prop:refined}. After transport and
division as above, each such coefficient of the first evaluation
is a map into $F_{\log}$ with its parameter coefficients.
Indeed the smoothing comparison is imposed on the first leg
before tensoring, and the positive coefficient is precisely
the lift of the difference from the value at zero. The parameter
modules $\mathscr R^{(3-b)}$ in \eqref{eq:refinedsplit} are free
over the center. Both restrictions $q=0$ and $I^2=0$ are taken
from the center, so on these modules the restrictions are
ordinary, regardless of flatness over $\mathscr R$.
In particular its effect on the free degree-one generator
is zero on cohomology. To calculate on degree-zero cycles,
first restrict the affine section complex to $q=0$. This is
ordinary restriction on its terms by flatness of $B$ over $A$.
In branch coordinates a cycle is
\[
 w=u a_+(u)e_u+v a_-(v)e_v+m(u,v)e_m .
\]
These expressions also represent all degree-zero cycles after
further restriction to $S_2$. For example in the completed ring
the equation $v b_++u b_-=0$ for $uv=0$ separates into the two
pure series, so the kernel consists of the two indicated ideals
and the free scaling summand. The same description holds before
completion by the conductor sequence. The kernel commutes with
this restriction since the cokernel on $q=0$ is a free line on
the parameter base and the terms are flat over that base.

On $q=0$ the map of the pulled-back $F_{\log}$ to the degree-zero
fields is injective. In fact $a\mapsto(xa,-ya)$ has kernel
$\operatorname{ann}(x)\cap\operatorname{ann}(y)=0$ on
$xy=0$, also with the free parameter coefficients. Thus on
degree-zero cycles the lift is forced by the two transported
differences
\[
 x\big(a_+(e^U x)-a_+(x)\big),\qquad
 y\big(a_-(e^{-U}y)-a_-(y)\big).
\]
The logarithmic coefficient is the first parenthesis on the
plus branch and the negative of the second on the minus branch.
Both have zero value at the node. The scaling difference
$m(e^U x,e^{-U}y)-m(x,y)$ also has zero value there. We have
used injectivity over $q=0$ before passage to $I^2=0$.
Injectivity over the latter thickening would in general be false.

Now Lemma~\ref{lem:bires} gives zero in each positive $U$ position,
since the only possible degree-one term there has the lifted
degree-zero field in the first leg and the smoothing in the second.
At $U=0$ the two evaluations are the same. The class in the
two-symbol resolution and the class in the mixed resolution are
respectively
\[
 x a_+(x)r_1+y a_-(y)r_2=(a_+(0)-a_-(0))\,x r_1,
 \qquad m(0,0) .
\]
Here $r_1,r_2$ are the dual generators of Section~\ref{sec:bires}.
Both classes are killed by $I$, and they agree exactly with the
endpoint maps just defined. This proves the asserted factorization
on the top cohomology sheaf. In these frames, at an ordered node the logarithmic derivative of
a change of branch coordinate $x'=xu$ with $u$ a unit is
$1+v(\log u)\equiv1\bmod I$. Every further derivative and every
logarithmic derivative of a change of line frame vanishes modulo
$I$. Here $v=x\partial_x-y\partial_y$ and $v(\log u)$ means
$v(u)/u$. Hence in the quotient modulo $I$ the displacement
coefficients do not mix under such changes. Branch reversal
reverses the logarithmic field and the residue, as in
Section~\ref{sec:bires}. The inclusion of the indicated target
in $\mathcal T_2$ is injective. Thus on overlaps the local
factorizations agree, and by the truncation adjunction they give
the equality of morphisms on $B_6$.

Finally precompose with the restriction of the proper pushforward.
On the chosen node the map to the classical finite neighborhood
factors through restriction of the original sheaf on the second
curve. Its smoothing projection is the original one. On the fiber
of that projection the map of sheaves near the node sends each
pointed branch field and scaling function to its truncated
coefficients. The two first derivatives and the value therefore
agree with the maps of Section~\ref{sec:cutrows} before taking
sections. This is an equality of sheaf morphisms near the node,
since the smoothing fiber there is the sheaf of pointed fields
and scalings and the target is supported at the section.
Away from the section the target is zero. Taking derived direct
image and using naturality of the symmetric square filtration
gives precisely the claimed composite on the proper pushforward.
Only this final equality of maps on the ordinary parameter stack
is pulled back to stable maps. In particular the argument never
requires ordinary base change for the modules cut out by $J^a$.
\end{proof}

\subsection{Restoring the line factor}

\begin{proposition}\label{prop:transfer}
With the conventions of \eqref{eq:refinedconnecting}, the comparison
of Lemma~\ref{lem:transfer} gives
\[
             \mathfrak T=\pm\frac16\cB(W_2).
\]
The possible orientation sign is the same for all cuts and all
insertions of a fixed $n$ and $r$.
\end{proposition}
\begin{proof}
At the center node the two divisor parameters enter the twist
only through $t=Y-X$. Restore the scalar $F=F_*$ in
\eqref{eq:biscalar}, since the local functional $H_i$ is written
in log frames. With the balanced determinant, contraction of the
smoothing and the remaining row gives $D_Z(t;-)$ by the exterior
filtration and the block rule of Section~\ref{sec:cutrows}.
In particular that row is evaluated on the whole normalized
section. By Lemma~\ref{lem:transfer} the answer on one ordered cut,
before the sign and trace, is
\begin{align*}
 &H_{\kappa\kappa}\big(F D_Z(t;\kappa_+-\kappa_-)\big)\\
 &\qquad +(H_{\kappa m}+H_{m\kappa})\big(F D_Z(t;m_0)\big).
\end{align*}
There is no $mm$ term in the quotient. For a series $E(t)$
the operators of Section~\ref{sec:cubic} satisfy
\begin{align*}
 H_{\kappa\kappa}(FE)&=2[t^3]E-\tfrac13[t]E,\\
 (H_{\kappa m}+H_{m\kappa})(FE)&=-2[t^2]E+\tfrac13[1]E .
\end{align*}
Indeed $24(F-1)=(2-d)Y^2+2dXY-(2+d)X^2-2Ut$. The
coefficient of $[t]E$ in the first row is
$\big(2(2-d)-4(\alpha+1)\big)/24$ since the $U$ terms cancel.
The coefficient of $[1]E$ in the second is $(4\alpha+2d)/24$.
The remaining entries use $F=1$. Thus the four coefficients of $1,t,t^2,t^3$ in the
two linear functionals are the rows of the matrix
\[
 \begin{pmatrix}0&-1/3&0&2\\ 1/3&0&-2&0\end{pmatrix}.
\]
Since $S(t)^{-4}=1-t^2/6\bmod t^4$, the cut expression becomes
\[
 -2[t^3]S(t)^{-4}D_Z(t;-\kappa_++\kappa_-+tm_0).
\]
The two contributions have the same orientation by
Lemma~\ref{lem:bires}. In particular no choice of sign is made
separately for the mixed term or for a branch. Relative duality, \eqref{eq:trace-common}
and the degree-two ordering cover now give half the sum of the
traces of these expressions, up to the common sign. Apply
Proposition~\ref{prop:cutpoly} with $m=2$ to conclude.
\end{proof}

\section{Normalization, constant maps and product targets}\label{sec:calibrate}

For each target dimension $n\geq1$ and each virtual rank $r\geq2$
we give an example in which the ordered sum $B_2$ for $L_2$ is nonzero.
This permits a sign or scalar common to all coefficients of that
dimension and rank to be fixed independently of a choice of local
Koszul orientation.

\begin{proposition}\label{prop:calibrate}
Let $X=\PP^1\times\PP^{n-1}$, $g=1$ and $\beta$ the class of the
first factor. Denote the two hyperplane classes by $H,h$, with $h=0$
if $n=1$. Take $k=r-2$ primary insertions of $H$. Then
\begin{equation}\label{eq:calibrate}
 \cB(W_2)=-\frac{n}{48}
       (3n^4-9n^3-37n^2-11n+142)\ne0 .
\end{equation}
In particular the ratio of the integral of
$\Gamma\,\pi_*(A_2^3-A_2K^2)$ to this ordered sum is $-1/2$.
\end{proposition}

\begin{proof}
Here $c=2H+nh$, $v=2$ and every insertion contributes
$d_i=0$. First take $k=0$. The degree-one map to the first factor
on a genus-zero source has a unique nonconstant component mapped
isomorphically to $\PP^1$. With just one marking there is no
contracted component, since a contracted tree requires at least two
markings. The second projection is constant. Thus the one-marked
space is $X$, with universal curve
$\PP^1_x\times\PP^1_y\times\PP^{n-1}$, where $x$ is the first
mark and $y$ the varying point. This gives the two-marked space,
including the diagonal where a bubble carries both marks. The
virtual classes here are fundamental classes. Indeed on the
one-marked space the map has no obstruction over its domain since
$H^1(\PP^1,\cO(2)\oplus\cO^{n-1})=0$, and the two-marked class
is the flat pullback. The one-marked cotangent class is $-2H_x$,
and the section has class $H_x+H_y$. Hence on the two-marked space
\[
 \psi_+=-H_x+H_y,\qquad \psi_-=H_x-H_y .
\]

For the nonseparating cut take basis $H^i h^j$ with
$i=0,1$ and $0\leq j<n$, and dual $H^{1-i}h^{n-1-j}$. Put
$P(b)=b^3-b$ and $D(b)=P(b)-P(1-b)=2b^3-3b^2+b$.
The cut polynomial is
\[
 W_2=P(b)\psi_++P(1-b)\psi_-+(3b^2-1)c_+,
 \qquad b=i+j+(1-n)/2 .
\]
The factor $h^{n-1}$ is already present. For $b_0=j+(1-n)/2$
the two integrals at $i=0,1$ are respectively
$-D(b_0)+2(3b_0^2-1)$ and $D(b_0+1)$. Their sum is
$12b_0^2-2$. Since $\sum_j b_0^2=n(n^2-1)/12$, we obtain
\[
 \cB_{\rm irr}(W_2)=n(n^2-3).
\]

On a separating cut with no old markings, the only stable type
has one genus-zero vertex of degree $\beta$ and one genus-one
vertex of degree zero. Take the rational side first. For $\psi_+$ or $c_+$ the rational side requires
$p_\alpha=n-1$ and hence $b_\alpha=\xi=(n-1)/2$.
For $\psi_-$ it requires $p_\alpha=n$, hence $b_\alpha=1+\xi$
and $P(1-b_\alpha)=-P(\xi)$. The cut polynomial after
the ordinary diagonal contraction is
\[
 (\xi^3-\xi)(\psi_+-\psi_-)+(3\xi^2-1)c_* .
\]
Here $c_*$ denotes the common evaluation of $c$.
The space after identifying the images of the markings is
$X\times\cM_{1,1}$, with $\psi_+=-2H$ and $\psi_-=\lambda$.
The latter equality follows from evaluation of a dualizing
differential at the unique marking. The differential has no zero
at a smooth point on either a smooth elliptic curve or an irreducible
nodal rational curve. By the constant-map axiom
\cite[Theorem~6, Axiom~I]{Beh} its virtual class is given by
$c_n(TX)-\lambda c_{n-1}(TX)$. We use
$\int_{\cM_{1,1}}\lambda=1/24$. Indeed the irreducible
boundary is $12\lambda$ by \cite[discussion after (1.13)]{AC}.
Its degree is $1/2$ since normalization gives a three-pointed
rational curve with the last two points unordered.
The total Chern class $(1+2H)(1+h)^n$ gives
\[
 \int_X c_n(TX)=2n,\qquad
 \int_X Hc_{n-1}(TX)=n,\qquad
 \int_X c\,c_{n-1}(TX)=n(n^2-n+2).
\]
It follows that the integral of $\psi_+-\psi_-$ is zero and that
of $c_*$ is $-n(n^2-n+2)/24$. Interchanging the two sides negates
both $\xi$ and the cotangent difference. Thus the ordered
separating sum is
\[
 \cB_{\rm sep}(W_2)=-\frac{3\xi^2-1}{12}\,n(n^2-n+2).
\]

We check independence of $k$. Forget the last old mark and use
the divisor equation \cite[\S2.6]{Get}. On a nonseparating cut
the degree term is unchanged since $\int_\beta H=1$. The two
possible lowering terms at fixed $j$ involve the first endpoint
for $i=0$ and the second for $i=1$, since $H^2=0$. After cupping
with $H$ they have identical insertions on both endpoints.
Their multipliers add to $P(b_0)+P(1-(b_0+1))=0$.

For each separating type with stable factors after forgetting,
sum over the two placements of the forgotten mark. The degree
terms again give the previous integral. For a fixed plus side the dimension condition for
$\psi_+$ or $c_+$ gives
$\xi=(1-g_+)(n-3)+\int_{\beta_+}c+(1-n)/2$ for its value
of $b_\alpha$, since every old mark contributes one to both
sides of the dimension count. For $\psi_-$ this value increases
by one. Thus the weight is unchanged under forgetting the mark. The two lowering terms in
$\psi_+-\psi_-$ cancel, because $H$ has the same pullback from
either endpoint on the diagonal. A factor becoming unstable
would have to be a constant rational component bearing the node
and two old marks. Its two evaluations of $H$ already have zero
product. This proves independence of $k$ in both sums.

Adding them gives \eqref{eq:calibrate}. The possible positive
integer roots of the quartic divide $142$. Its values at $1,2$
are $88,-52$ respectively, and it is positive for $n\geq71$.
For $n=1$ the two sums are $-2$ and $1/6$. We compute the universal curve integral independently. Denote it
for $k$ hyperplane insertions by $I_2(k)$. The linear part of
the calculation in Proposition~\ref{prop:geocoeff} gives
\[
 I_2(k)=A(k)-kD(k-1),
\]
omitting the second summand if $k=0$, where in genus one and class
$\beta$ we put
\begin{align*}
 A(k)&=\sum_{j=0}^3 P_{2,j}(s)
           \left\langle\tau_{3-j}(c^j)\,\tau_0(H)^k\right\rangle_{1,\beta},\\
 D(k)&=\sum_{j=0}^2 P_{2,j}(s)
           \left\langle\tau_{2-j}(c^jH)\,\tau_0(H)^k\right\rangle_{1,\beta}.
\end{align*}
The divisor equation gives $A(k+1)=A(k)+D(k)$ and
$D(k+1)=D(k)$, since $\int_\beta H=1$ and $H^2=0$.
It follows that $I_2(k)=I_2(0)$.

Write $Z=\PP^{n-1}$. For the unmarked classical moduli stack we claim
\[
 \PP^1_x\times Z\times\cM_{1,1}
     \xrightarrow{\ \sim\ } \cM_{1,0}(X,\beta).
\]
The morphism attaches the pointed curve $(E,p)$ to
$R=\PP^1$ at $x$, maps $R$ isomorphically to
$\PP^1\times\{b\}$ for $b\in Z$, and contracts $E$ to $(x,b)$.
On geometric points, the normalization of the unique degree-one
component maps isomorphically to $\PP^1$. Consequently it has no
self-node, and every connected contracted subcurve maximal for
inclusion meets it only once. Such a subcurve has positive
arithmetic genus by stability. The total genus allows exactly
one, with one distinguished smooth point after cutting the
attaching node. This proves the equivalence on geometric points,
including the automorphism groups.

We check the deformation spaces to identify the stacks in families.
The gluing morphism is representable by algebraic spaces since
the stabilizer homomorphisms are injective. Indeed after base
change to a scheme its source is a Deligne--Mumford stack with
trivial stabilizers.
For $C=R\cup E$ the obstruction space is the cokernel of
\[
 \HH^1(C,\TT_C)\xrightarrow{df}
 H^1(C,f^*TX)\simeq H^1(E,\cO_E)\otimes T_{(x,b)}X
\]
by \cite[\S2.2, after Definition~2.6]{STV}. Here the tangent
complex of the source curve has $\HH^2=0$ since its degree-one
cohomology sheaf is supported on the nodes. The isomorphism on
the right follows by normalization at the attaching point, using
$H^1(R,f^*TX|_R)=0$ and the constant sections on $E$.
The image lies in the summand from $\PP^1$ because the second
projection is constant. To see that it fills this summand, choose
coordinates $z,w$ on the rational and contracted branches at the
attachment, with $z$ pulled back from the target. Use the smoothing
$zw=\varepsilon$, $\varepsilon^2=0$, leaving the curve unchanged
away from the attachment. In the two-term tangent complex the
equation generator lifts on the punctured $w$-branch to
$w^{-1}\partial_z$ and on the punctured $z$-branch to
$z^{-1}\partial_w$, by the differential $(w,z)$. These are the
overlap cochains for this smoothing, up to a common sign.
Applying $df$ gives zero on the latter branch and the principal
part $1/w$ in the target coordinate on the former. The connecting
map for $\cO_E\subset\cO_E(p)$ sends this principal part to
a generator of $H^1(E,\cO_E)$. Indeed its Serre pairing is
evaluation of a dualizing differential at $p$ by the residue
formula. For a smooth elliptic curve such a nonzero differential
is nowhere zero. For an irreducible nodal rational curve it is
a multiple of $du/u$ on the normalization with node preimages
$0,\infty$, and again has nonzero value at $p$.

Thus the obstruction space has dimension $n-1$ and the tangent
space has dimension $2+(n-1)=n+1$. The gluing morphism is
injective on tangent spaces. In a trivial first-order deformation
of the glued map the attaching node has a unique lift as a
singular section, since the relative singular locus there is
given by $z=w=0$. Separating its branches recovers the original
pointed families. Locally this amounts to replacing
$A[[z,w]]/(zw)$ by $A[[z]]\oplus A[[w]]$ over the dual numbers
$A$, using the endomorphism algebra of the ideal $(z,w)$ as in
Appendix~\ref{sec:weighted}.
The degree-one map then recovers $x$ and the constant projection
recovers $b$. The gluing source is smooth of dimension $n+1$,
using the smoothness of the nodal curve stack
\cite[Tag 0DSX]{Stacks} and the smooth choice of the marking
(the smooth pointed elliptic curve has one deformation parameter,
and the nodal curve has just its smoothing, since its pointed
normalization is three-pointed rational).
The tangent map is therefore an isomorphism. On compatible
\'etale scheme charts at closed points, the map of completed
local rings is an isomorphism as well. In fact the target
stack's completed chart ring is a quotient of a power series
ring on $n+1$ cotangent generators, and the composite to the
source chart ring is a power series substitution with invertible
linear part. Its inverse is obtained recursively by degree.
By faithful flatness of completion and the flat unramified
criterion \cite[Tags 00MC and 02GH]{Stacks}, the morphism is
\'etale. The geometric point calculation now proves the claimed
isomorphism by \cite[Tag 0DUD]{Stacks}.

Projection to $Z$ induces a surjection from the obstruction
sheaf onto $\mathbb E^\vee\boxtimes TZ$, with factors understood
by pullback. Indeed the relative differential to $Z$ on the
domain is zero, and normalization identifies the first cohomology
of the structure sheaf with that on $E$. The fiber calculation
shows this surjection is an isomorphism, since the target is
locally free and the kernel has zero fibers after local splitting.
By \cite[Proposition~5.6]{BF} the virtual class is the fundamental
class multiplied by
\[
 c_{n-1}(TZ)-\lambda\, c_{n-2}(TZ),
\]
where $\lambda=c_1(\mathbb E)$ and $c_{-1}=0$.

Set $a=(5-n)/2$ and write $C_1=f^*c$, so that $A_2=C_1+aK$.
On the rational component with variable point $z$ and on the
universal tail with section $S$ we have respectively
\[
\begin{array}{c|cc}
 & C_1 & K\\ \hline
 R& 2H_z+nh & H_x-H_z\\
 E& 2H_x+nh & \lambda+S .
\end{array}
\]
Indeed the dualizing line restricts to the dualizing line on
each component twisted by the attaching section, by the
opposite-residue description at a node. The section on $R$
has class $H_x+H_z$. On the universal tail evaluation identifies
the dualizing line with the pulled back Hodge line. In the nodal
case $du/u$ is a generator of the dualizing line also at the
node, by its two opposite nonzero residues. Thus $S^2=-\lambda S$
and $(\lambda+S)^2=\lambda S$.

Expand the integrand as
\[
 C_1^3+3aC_1^2K+(3a^2-1)C_1K^2+(a^3-a)K^3 .
\]
On $R$ only the coefficient of $H_xH_z h$ is needed, namely
$n(12a-6a^2+2)$. On $E$ the coefficients of $H_x S h$ and
$H_x S\lambda$ are $12an$ and $2(3a^2-1)$, respectively.
Using $\int_Z c_{n-1}=n$, $\int_Z h c_{n-2}=\binom n2$ and
$\int_{\cM_{1,1}}\lambda=1/24$, the two contributions sum to
\[
 I_2(0)=\frac n{24}\left(
  2(3a^2-1)-\binom n2(24a-6a^2+2)\right)
  =\frac{n}{96}(3n^4-9n^3-37n^2-11n+142).
\]
Here terms involving $h$ are absent if $n=1$. In view of
\eqref{eq:calibrate}, this gives the required ratio for every $k$.

\end{proof}

\subsection{Degree zero in every genus}\label{subsec:constant}

For constant maps one can avoid the comparison in
Section~\ref{sec:transfer} altogether. We give the argument since
it also distinguishes two roles of odd cohomology. Odd classes
can occur at the node even when every external label is a unit.
For the obstruction bundle calculation compare
\cite[Section~2]{GP}. We use only $L_2$, so the
diagonal requires at most the second centered moment of the
Hodge grading.

\begin{theorem}\label{thm:zero}
For every smooth complex projective $X$, in every genus and with
arbitrary descendant insertions, one has $R_{m,g,0}=0$ for every
$m\geq-1$. This assertion is independent of the proposed
cofactor and trace comparisons.
\end{theorem}

\begin{proof}
The genus-zero result and the point target are covered by
\cite[Sections~4 and~6]{Get}. We may take $g,n\geq1$ and $X$
connected. First take $m=2$ with labels satisfying \eqref{eq:dim}.
Put $a=\sum p_i=\sum q_i$ and $x=x_1\cdots x_k$ in label order.
Fix the genus, target dimension, descendant exponents and
individual $p_i$. We claim that $I_2+B_2/2$ is a linear
combination of the entries in the corresponding row of the
following table with coefficients depending only on these
fixed data.
\begin{equation}\label{eq:zerodep}
\begin{array}{c|l}
 a & \text{span of the possible functionals}\\ \hline
 0 & \displaystyle x\int_X c_n(TX),\quad
                       x\int_X c\,c_{n-1}(TX)\\[3pt]
 1 & \displaystyle\int_X x\,c_{n-1}(TX)\\[3pt]
 \geq2 & 0 .
\end{array}
\end{equation}
Here $x$ in the first line is a scalar. In particular the
coefficient in the second line is independent of the distribution
of the $q_i$ with fixed sum. All products are retained in
their original order.

On $X\times\cM_{h,l}$ with $h>0$ and $2h-2+l>0$, put
$\lambda_j=c_j(\mathbb E)$ for the Hodge bundle with fiber
$H^0(C,\omega_C)$, $\lambda_0=1$. By
\cite[Theorem~6, Axiom~I]{Beh}, the multiplier of the fundamental
class is the Euler class of $TX\boxtimes\mathbb E^\vee$.
Using the formal Chern roots $z_1,\dots,z_n$ of $TX$ this is
\[
  E_h=\prod_{\nu=1}^n\left(
       \sum_{b=0}^h(-1)^{h-b}\lambda_{h-b}z_\nu^b\right).
\]
These are symmetric polynomials in the roots and are interpreted
by the elementary symmetric polynomials $c_i(TX)$.
Mumford's relation $c(\mathbb E)c(\mathbb E^\vee)=1$,
as used in \cite[(22)]{FP}, gives $\lambda_h^2=0$.
Thus at most one factor can supply the constant term in its
root. The least possible degree on $X$, in complex codimension,
is $n-1$. At that degree we have a multiple of $c_{n-1}$.
At degree $n$ the only root patterns are all ones, or one
zero, one two and the rest ones. Their sums are respectively
$c_n$ and $c\,c_{n-1}-n c_n$. For $h=0$ the multiplier is $1$.

For $I_2$ all evaluations have the same value, the cotangent
lines come from the pointed curve space, and the only other
class from $X$ in the cubic is $c$. The preceding count proves
\eqref{eq:zerodep} for this term. The coefficients use only
$d_i=p_i+a_i-1$ and the descendant powers.

For a separating cut consider a monomial
$\psi_+^u\psi_-^w c_+^j$, $u+w+j=1$. Suppose the plus side has
genus $h$ and labels in $J$. For a nonzero integral one needs
\[
 p_\alpha=(1-h)(n-3)+|J|+1
      -\sum_{i\in J}(p_i+a_i)-u-j.
\]
Consequently its scalar in $W_2$ is fixed before summing over
the diagonal. We may use this scalar for every summand of that
monomial since every term with a different $p_\alpha$ integrates
to zero. The sum now uses \eqref{eq:diag}. Restriction along
the ordinary diagonal of the two target factors gives the
product $x\,c^j E_h E_{g-h}$ with $E_0=1$, in the original
label order. This step does not require the odd labels on each
side to occur in pairs. A rational side gives the same bound as
for $I_2$. For two positive genera the minimum degree from the
two Euler classes is $2n-2$. If $n>2$ this exceeds $n$. For
$n=2$ only a multiple of $c_1^2$ remains, with $a=j=0$. For
$n=1$ only the classes $1,c_1$ occur before insertion. These
give exactly the possibilities in \eqref{eq:zerodep}.

For a nonseparating cut the product of the two endpoint classes
already has degree $n$ on $X$. Hence $a=j=0$ is necessary.
The degree-zero part of $E_{g-1}$ on $X$ depends only on the
Hodge bundle and $n$. For $g=1$ use $E_0=1$. The two cotangent
integrals coincide by exchange of the two endpoints. Their
common factor from $X$ is
\[
 \sum_\alpha(-1)^{|\gamma_\alpha|}
       (P(b_\alpha)+P(1-b_\alpha))
  =3\Str(\mu^2)-\tfrac34\chi(X).
\]
Here $\Str$ means the trace on even cohomology minus the trace
on odd cohomology. The equality uses $P(b)+P(1-b)=3b(b-1)$.
By the Libgober--Wood formula in \cite[Proposition~2.6]{Get},
\[
  \Str(\mu^2)=\frac1{12}\int_X(n c_n+2c\,c_{n-1}),\qquad
  \chi(X)=\int_Xc_n .
\]
The latter equality is also the constant term of the
Hirzebruch--Riemann--Roch calculation there. This proves
\eqref{eq:zerodep}.

It remains to separate the functionals. For $a=1$ there is
exactly one label with $p_i=1$. On $\PP^n$ place the hyperplane
class at this label and the unit at all others, without changing
the descendant exponents. These classes have the same individual
$p_i$ and the same two totals. In particular this is an admissible
test even if the original $H^{1,0}$ and $H^{0,1}$ factors came
from distinct labels. By the Euler sequence,
$\int_{\PP^n}Hc_{n-1}=\binom{n+1}{2}\ne0$. Its equation is known
by \cite[Corollary~1.6(1)]{CGT}. Thus the scalar multiplying the
second line of \eqref{eq:zerodep} vanishes.

For $a=0$ take all units. For $n\geq2$ the two characteristic
numbers on $\PP^n$ and $\PP^1\times\PP^{n-1}$ are the rows of
\[
 \begin{pmatrix}
 n+1&n(n+1)^2/2\\
 2n&n(n^2-n+2)
 \end{pmatrix}.
\]
The first row follows from $(1+H)^{n+1}$ and the second was
computed in Proposition~\ref{prop:calibrate}. The determinant is
$-2n(n+1)(n-1)$, so the two toric equations imply that both
coefficients vanish. If $n=1$ the two numbers coincide and their
value on $\PP^1$ is $2$. This proves $I_2+B_2/2=0$ in every case.

Finally, setting all positive Novikov degrees equal to zero
is a ring homomorphism by positivity of an ample degree on
nonconstant curves. It commutes with the operators, which
differentiate only in the descendant variables. On this
specialization $L_{-1}\cZ_X=L_2\cZ_X=0$ in all genera.
The two brackets $[L_{-1},L_2]=-3L_1$ and
$[L_1,L_m]=(1-m)L_{m+1}$ for $m\geq2$ give the remaining
constraints for $m>0$. The $L_0$ constraint is already known.
This proves the theorem.
\end{proof}

\subsection{Classes supported in one factor of a product}\label{subsec:product}

There is a version of the preceding argument for nonconstant maps.
For the related problem with a curve as the constant factor,
see Wang \cite{Wang}. We give the calculation directly in the
Hodge grading of Section~\ref{sec:op}.

For smooth connected projective varieties $Y,Z$ write
$\cZ_{Y\times Z}^{\,Y}$ for the potential obtained by retaining
only classes $(\beta,0)$ coming from the inclusion of a fiber of
$Y\times Z\to Z$. Here and below this convention applies to
the curve classes in the potential. The operators are the ones
for the \emph{whole} target $Y\times Z$, with all its cohomology
variables.

\begin{theorem}\label{thm:product}
Let $N=\dim Z\geq1$. Suppose the descendant Virasoro constraints
hold in classes coming from $Y$ on both
\[
       Y\times\PP^N,\qquad
       Y\times\PP^1\times\PP^{N-1}.
\]
It is enough to use the first target if $N=1$. Then
\[
          L_m^{Y\times Z}\cZ_{Y\times Z}^{\,Y}=0
                   \qquad (m\geq-1).
\]
In particular this holds for any smooth projective toric $Y$
and any smooth projective $Z$. All genera, all effective classes
in $Y$ and arbitrary insertions from the full product are allowed.
\end{theorem}

\begin{proof}
We first give the virtual class formula needed here. For
$M=\cM_{h,l}(Y,\beta)$ the corresponding classical space for
$Y\times Z$ is $M\times Z$. Indeed the degree against the
pullback of an ample divisor of $Z$ is zero, so every component
maps constantly to $Z$, with the same value by connectedness.
The factorization holds on ordinary test schemes as well. Near
each base point the image lies in one affine open of $Z$ after
shrinking the base by properness of the curve. Functions then
factor through the base since $\pi_*\cO_C=\cO_M$, universally,
for the connected nodal family. The stability conditions coincide.

With $\mathbb E$ the Hodge bundle of the domains on $M$, the
ordinary virtual class in this presentation is
\begin{equation}\label{eq:productvir}
 [\cM_{h,l}(Y\times Z,(\beta,0))]^\vir
    =c_{hN}(\mathbb E^\vee\boxtimes TZ)
                       \cap([M]^\vir\times[Z]).
\end{equation}
We explain the excess calculation. Use the derived stable map
stacks of Section~\ref{sec:cof} and the square
\[
 \begin{array}{ccc}
 M\times Z&\longrightarrow&\cM_{h,l}(Y\times Z,(\beta,0))\\
 \downarrow&&\downarrow\\
 M&\xrightarrow{\id}&M ,
 \end{array}
\]
where the upper arrow takes the constant map to the second factor.
The right arrow forgets that map without changing the domain.
The square is cartesian on classical truncations. Both vertical
maps are quasi-smooth. For the right one the relative tangent
is the derived pushforward of the pulled-back $TZ$ by the relative
mapping-space description. Along the upper arrow the map on
relative tangent complexes is
\[
 TZ\longrightarrow R\pi_*\cO_C\otimes TZ .
\]
It is induced by the unit on functions. The cofiber is
$(\mathbb E^\vee\boxtimes TZ)[-1]$, by relative duality and
cohomology and base change for the universal nodal family
\cite[Tags~0E1J, 0E6N and~0E6R]{Stacks}. These identities hold
on the ordinary stack of curves and then by derived base change.
Consequently the fiber of the comparison of shifted relative
cotangent complexes is the vector bundle
$(\mathbb E^\vee\boxtimes TZ)^\vee$. The excess formula
\cite[Proposition~3.15 and Theorem~3.12]{KhanI}, composed with
the fundamental class of $M$, gives \eqref{eq:productvir}.
Here the excess sheaf in the shifted cotangent convention
specifies the bundle of which it is the sheaf of linear
functions. In ordinary cycle notation the multiplier is the top
Chern class of the obstruction bundle. This convention can
equivalently be checked on the intrinsic cone. The two obstruction
theories on the common truncation map to one another, with tangent
cofiber $(\mathbb E^\vee\boxtimes TZ)[-1]$. Hence the smaller
bundle stack of obstructions embeds into the larger one with
quotient $\mathbb E^\vee\boxtimes TZ$. The intrinsic cone maps
through the smaller stack by compatibility of the two maps to
the cotangent complex. The zero-section pullback in the quotient
is self-intersection of its zero section, giving
$c_{hN}(\mathbb E^\vee\boxtimes TZ)$, as in the locally free
obstruction calculation of \cite[Propositions~5.6 and~7.3]{BF}.
This also recovers the constant-map axiom when $Y$ is a point.

For $h>0$ the relation $\lambda_h^2=0$ used in
Theorem~\ref{thm:zero} applies here. When $2h-2+l>0$, pull back
from the stabilization of the pointed domain. For $h=1,l=0$
one must have $\beta\ne0$. Add one mark and stabilize the
one-pointed domain. The Hodge line pulls back along the forgetful
map, since contraction of a rational component preserves
$H^1(\cO)$. Pullback on the classes in question can be tested
after adding this mark. In fact multiply by the new evaluation
of an ample divisor of $Y$ and push down. The projection formula
and the fiber degree give the original class multiplied by the
positive degree of $\beta$. This proves the requisite vanishing
also in the unmarked case.

By the K\"unneth decomposition take the old labels to be
$y_i\boxtimes z_i$ with both factors Hodge homogeneous. Reorder
the old insertions once into the two blocks, retaining their
respective label orders. Remove the common sign
\[
                   (-1)^{\sum_{i<j}|z_i||y_j|}.
\]
Let $a=\sum_i p(z_i)$ and $a'=\sum_i q(z_i)$ denote the sums of
the holomorphic and antiholomorphic degrees in the $Z$ factor
and put $z=\prod_i z_i$. We claim that the coefficient for $L_2$
vanishes unless $a=a'$, and otherwise has the target dependence
of \eqref{eq:zerodep} with $X,n,x$ replaced by $Z,N,z$. Its
scalar coefficients may now depend on the $Y$ data. In the
$a=1$ line they may depend on each $p(z_i)$, but still do not
depend on how the $q(z_i)$ are distributed.

For the universal curve term use \eqref{eq:productvir}. The
universal curve, the markings and the cotangent classes come
from the family over $M$. The first Chern class of the product
splits into the two pullbacks. Thus the entire calculation in
the $Z$ factor uses $z$, powers of $c_1(TZ)$ and the Euler
multiplier in \eqref{eq:productvir}. The count of root degrees
in Theorem~\ref{thm:zero} applies.

For a cut, expand all powers of the split first Chern class and
the two Euler multipliers by their degrees in $Z$. The diagonal
of $Y\times Z$ is the product of the two diagonals in the graded
tensor product. The weight of an endpoint with basis labels
$\gamma$ on $Y$ and $\eta$ on $Z$ is
\[
                 b^{Y\times Z}_{\gamma\otimes\eta}
                     =b^Y_\gamma+\mu^Z_\eta .
\]
For a separating cut fix a term of the expansion with $Z$ degree
$b$ in the plus Euler multiplier and $j_Z$ copies of $c_1(TZ)$
at the plus endpoint. Its $Z$ integral on that side requires
\[
          p(\eta)=N-b-j_Z-\sum_{i\in J}p(z_i).
\]
Thus at each fixed $\gamma$ the $Z$ weight is constant on all
nonzero terms. The ordinary diagonal of $Z$ can be used with
this weight, leaving $z$ in label order on the common factor.
This proves $a=a'$ for any surviving term and gives exactly the
separating count in the proof of Theorem~\ref{thm:zero}.
The argument includes rational components carrying nonzero
$Y$ degree and fewer than three special points. Their $Z$
multiplier is still $1$.

On a nonseparating cut the two $Z$ evaluations are the same.
Their product fills the whole $Z$ dimension. Thus $a=a'=0$,
$j_Z=0$ and only the degree-zero part in $Z$ of the Euler
multiplier contributes. For fixed $\gamma$ each coefficient
is a polynomial of degree at most three in $\mu^Z_\eta$.
The sum over $\eta$ is its supertrace. The first and third
moments vanish by Poincar\'e duality, since the dual class
has the same parity and opposite centered degree. The zeroth
and second moments are precisely the two combinations in
\eqref{eq:zerodep} by \cite[Proposition~2.6]{Get}.
In this argument the diagonal of each factor is an even block,
including after projection to a specified first holomorphic
degree. Transposing the middle two factors in the external
product of diagonals is the graded transposition. Thus separating
the target factors introduces only the old-label sign already
removed above. This proves the claim.

With $Y$ fixed, test the two lines of \eqref{eq:zerodep} on the
two targets of the statement, placing the hyperplane class as
in the proof of Theorem~\ref{thm:zero}. The same nonzero pairing
and the same determinant show that all coefficients for $L_2$
vanish. The specialization to classes from $Y$ is multiplicative,
since degrees against an ample class on $Z$ are nonnegative and
degree zero forces a constant projection. The commutator argument
of Theorem~\ref{thm:zero} therefore gives the full system on this
specialization. If $Y$ is toric, the two test products are smooth
projective toric varieties, so the hypotheses follow from
\cite[Corollary~1.6(1)]{CGT}.
\end{proof}

\subsection{Checks with odd cohomology}\label{subsec:oddtest}

We first give two computations of \eqref{eq:L2} independent of
the cofactor comparison. One tests the signs on the internal
diagonal. The other tests odd labels lying on opposite sides
of a separating cut.

Let $X=C_h\times\PP^1$, where $C_h$ is a smooth projective curve
of genus $h\geq2$, and take $g=1$, $\beta=0$. Write
\[
 e=\int_Xc_2(TX)=4(1-h),\qquad \int_X c^2=2e .
\]
The two identities follow by splitting the tangent bundle into
the two pullbacks and using the degrees $2-2h$ and $2$.
On $X\times\cM_{1,k}$ the virtual class has multiplier
$c_2(TX)-\lambda c$ by the constant-map axiom, since the
Hodge line is pulled back from $\cM_{1,1}$ and $\lambda^2=0$.
Here $\lambda$ is the first Chern class of the bundle of
dualizing differentials. Contraction of a rational tail or
bridge preserves $H^1(\cO)$ by the normalization sequence and
hence preserves its dual. This gives the pullback assertion.

Write $\widetilde\kappa_j=\pi_*K^{j+1}$ on the pointed curve
space. We use
\[
 \widetilde\kappa_j=\pi_*\psi_*^{j+1}-\sum_i\psi_i^j
\]
by \eqref{eq:psi}. The integrals required below are
\begin{align*}
 \int_{\cM_{1,2}}\psi_i^2
  &=\int_{\cM_{1,2}}\lambda\psi_i
    =\int_{\cM_{1,3}}\lambda\psi_i^2
    =\int_{\cM_{1,3}}\psi_i^3
    =\int_{\cM_{1,4}}\lambda\psi_i^3=\frac1{24},\\
 \int_{\cM_{1,2}}\widetilde\kappa_2
  &=\int_{\cM_{1,2}}\lambda\widetilde\kappa_1=-\frac1{24},
 \qquad \int_{\cM_{1,3}}\lambda\widetilde\kappa_2=-\frac2{24}.
\end{align*}
Indeed, forgetting a mark different from $i$ decreases the sole
positive cotangent exponent by one. This follows by pushing forward
the section correction in \eqref{eq:psi}, with $\lambda$ pulled
back. The final integrals are $\int_{\cM_{1,1}}\lambda$ or
$\int_{\cM_{1,1}}\psi_1$. The same argument gives
$\int_{\cM_{0,4}}\psi_i=1$.

\paragraph{The diagonal with two unit insertions.}
Here $k=2$, $a=3/2$ and $A_2=f^*c+aK+s_1+s_2$. The terms with
no $f^*c$ in the cubic give, on pushing down,
$(a^3-a)\widetilde\kappa_2+3a(a-1)(\psi_1^2+\psi_2^2)$.
The coefficient of $f^*c$ gives
$(3a^2-1)\widetilde\kappa_1+(6a-3)(\psi_1+\psi_2)$.
This follows by expanding the cubic and replacing $s_i^2$ by
$-s_i\psi_i$. Higher powers cannot contribute on $X$. Hence
\[
 I_2=\frac{7}{64}e-\frac{25}{96}\int_Xc^2=-\frac{79}{192}e .
\]

For a nonseparating cut the space is $X\times\cM_{0,4}$.
Both endpoint evaluations are projection to $X$. The term with
$c_+$ vanishes by dimension. The signed dimensions
$\sum_q(-1)^{p+q}\dim H^{p,q}(X)$ for $p=0,1,2$ are
$1-h,2(1-h),1-h$ by the product decomposition.
The three values of $P(p-1/2)+P(3/2-p)$ are
$9/4,-3/4,9/4$. Thus $\cB_{\rm irr}(W_2)=3e/4$.

We give the separating rule used here and in the next test.
Take the rational side first and denote its set of old labels
by $J$. Put $\xi=-3/2-\sum_{i\in J}d_i$. The rational
side has virtual dimension $|J|$. For an endpoint monomial
$\psi_+^u\psi_-^w c_+^j$ to contribute there, one needs
$p_\alpha+u+j=-\sum_{i\in J}d_i$, so $b_\alpha+u+j=\xi+1$.
Applying this equality in each coefficient of $W_2$ leaves
the ordinary diagonal multiplied by
\[
             P(\xi)(\psi_+-\psi_-)+(3\xi^2-1)c_* ,
\]
where $c_*$ is the common evaluation of $c$. Thus one integrates
over $X\times\cM_{0,|J|+1}\times\cM_{1,k-|J|+1}$ with multiplier
$c_2(TX)-\lambda c$. Interchanging the two branches gives the
same answer by \eqref{eq:cubrow} and the graded symmetry of
the diagonal, or directly by the complementary degree condition.
For two units one must have $J=\{1,2\}$ and $\xi=1/2$.
Since $\psi_+=0$ and $\psi_-=\lambda$, the two orders give
\[
 \cB_{\rm sep}(W_2)=\frac{e}{32}+\frac1{48}\int_X c^2 .
\]
Consequently $B_2=79e/96$, giving the required cancellation.
Omitting the odd summands of the diagonal would change the
nonseparating answer whenever $h>0$.

\paragraph{Two odd labels and one unit.}
Take $u\in H^{1,0}(C_h)$ and $w\in H^{0,1}(C_h)$ with
$\int_{C_h}u\cup w=1$, and use their pullbacks to $X$ in
the ordered list $(u,w,1)$. Now $(d_1,d_2,d_3)=(0,-1,-1)$,
$\Gamma=uw$ on the constant locus and $\int_X\Gamma c=2$.
The virtual multiplier after insertion reduces to $-\Gamma\lambda c$.
As $A_2=f^*c+aK+s_2+s_3$, this gives
\[
 I_2=-2\int_{\cM_{1,3}}\lambda
       \big((a^3-a)\widetilde\kappa_2+
                   3a(a-1)(\psi_2^2+\psi_3^2)\big)
     =-\frac1{16}.
\]
The nonseparating contribution vanishes since $\Gamma$ times
the two endpoint classes has holomorphic degree at least three
on the surface. On the separating cut, the $c_*$ term also
vanishes. The complete list with rational side first is
\[
\begin{array}{c|r|r|r}
 J&\xi&P(\xi)&\text{contribution}\\ \hline
 \{1,2\}&-1/2&3/8& 1/32\\
 \{1,3\}&-1/2&3/8& 1/32\\
 \{2,3\}& 1/2&-3/8&-1/32\\
 \{1,2,3\}&1/2&-3/8&1/32
\end{array}
\]
For two labels on the rational side only $\psi_-$ contributes,
giving $2P(\xi)/24$. For three only $\psi_+$ contributes, giving
$-2P(\xi)/24$. In both cases the restriction of the labeled
product to the diagonal is $uw$, also when $w$ is on the
rational side and $u$ is on the elliptic side. The opposite
order of the two branches doubles the sum, giving
$B_2=1/8$. If the two odd labels are interchanged, relabeling
the sections in each moduli space gives the negative of both
answers by $wu=-uw$. In particular this test has a nonzero
contribution from a pair of labels on different components.

\paragraph{The same odd pair in higher genus.}
Consider the $L_g$ constraint in genus $g\geq2$ and degree zero
with two primary insertions $(u,w)$ on the same surface. Here $v=g-1$, so
\eqref{eq:dim} holds. Put
\[
 J_g=\int_{\cM_{g,1}}\lambda_g\lambda_{g-1}\psi_1^{g-1},
 \quad a_g=\prod_{j=0}^g(j+1/2),\qquad
 b_g'=\prod_{j=0}^g(j-1/2).
\]
We denote the universal curve integral for $L_g$ by $I_g$.
In $E_g$ only $-\lambda_g\lambda_{g-1}c$ contributes after
multiplication by $uw$. Thus the $f^*c$ in $D$ can be dropped,
leaving $K/2+s_2$. On expanding the product in
Section~\ref{sec:geo}, a term with $l>0$ copies of $s_2$
acquires the sign $(-1)^{l-1}$ after pushforward because
$s_2^2=-s_2\psi_2$. Hence
\[
 I_g=-2\int_{\cM_{g,2}}\lambda_g\lambda_{g-1}
             \big(a_g\widetilde\kappa_g+(a_g-b_g')\psi_2^g\big)
     =2b_g'J_g .
\]
Indeed the integral with $\psi_2^g$ is $J_g$ by forgetting the
first point. The one with $\widetilde\kappa_g$ is
$J_g-2J_g=-J_g$ by forgetting two points in the term
$\pi_*\psi_*^{g+1}$.

The nonseparating cut and the cuts with two positive genera vanish
by the same degree count as in Theorem~\ref{thm:zero}. The rational
component must carry both markings. When it comes first,
$\psi_+=0$, and the only surviving term is the one in
$\psi_-^{g-1}$ since $c_+$ also gives excess degree. The
rational side forces $p_\alpha=1$, hence $b_\alpha=1/2$.
The scalar on this term is
\[
 (-1)^{g-1}P_{g,0}(1/2-g)=b_g'.
\]
In the opposite order $P_{g,0}(-1/2)=b_g'$.
Each order contributes $-2b_g'J_g$, giving
$\cB(W_g)=-4b_g'J_g$. This checks the equation for every $g$
without requiring the evaluation of $J_g$.

For example, $\lambda_1^2=2\lambda_2$ by Mumford's relation and
$\int_{\cM_2}\lambda_1^3=1/2880$ by \cite[Theorem~4]{FP},
using $|B_4|=1/30$ and $B_2=1/6$ for the Bernoulli numbers.
The relative cotangent line of the unique mark has degree two
on a genus-two fiber. Thus $J_2=2\int_{\cM_2}\lambda_1\lambda_2
=1/2880$. We obtain an explicit coefficient for $L_2$ with odd
insertions in genus two,
\[
       I_2=-\frac1{3840},\qquad \cB(W_2)=\frac1{1920}.
\]

\section{The \texorpdfstring{$L_2$}{L2} constraint and the full system}\label{sec:conclusion}

\subsection{Reduction to a uniform comparison}\label{subsec:reduction}

We show that it suffices to prove the following proportionality.
For each $n\geq1$ and $r\geq2$, there is a constant $\lambda_{n,r}$
such that
\[
                   I_2=\lambda_{n,r}B_2
\]
for every smooth projective $n$-fold, every stable type
$(g,k,\beta)$ with $g\geq1$ and virtual dimension $r$, and every
list of insertions satisfying \eqref{eq:dim} for $m=2$.

Assume this proportionality. For each pair $(n,r)$ the example of
Proposition~\ref{prop:calibrate} has $B_2\ne0$. Its ratio $I_2/B_2$
therefore gives $\lambda_{n,r}=-1/2$ for all data with the same
$n$ and $r$. Thus
$I_2+B_2/2=0$. Equation~\eqref{eq:dim} excludes all other
coefficient types for $g\geq1$, including $r<2$. The unstable
constant type with $g=1$ and no labels is excluded by the same
degree count. It follows from Proposition~\ref{prop:geocoeff}
that $R_{2,g,\beta}=0$ in positive genus. For genus zero we use
\cite[Section~4]{Get}. For a point target the constraints follow
from the Witten--Kontsevich theorem \cite[Theorem~1.2]{Kon}
and \cite[Sections~6.3--6.4]{Get}. For a disconnected target the logarithm of the potential is the sum
of those of the components, and the differential operators split
according to the orthogonal summands. Thus $L_2\cZ_X=0$.

Use $L_{-1}\cZ_X=0$ and the relations of Section~\ref{sec:op}.
They give
\[
 -3L_1\cZ_X=[L_{-1},L_2]\cZ_X=0,\qquad
 (1-m)L_{m+1}\cZ_X=[L_1,L_m]\cZ_X,\quad m\geq2 .
\]
The second equality gives $L_m\cZ_X=0$ for all $m\geq3$ by induction.
The $L_0$ constraint follows from $[L_{-1},L_1]=-2L_0$.
All operators here are even. In particular no coefficient in
the exterior algebra of odd variables is lost in this argument.

\subsection{The proposed comparison of the two sides}

Let $g\geq1$ and $r\geq2$. For a list of the required bidegree
write $A_2=c_1(L)+(4-d)K/2$, where $d=n-1$ and $L$ is the line
of \eqref{eq:effectiveline}. In particular
\[
 I_2=\int_{[C]^\vir}\pi^*\Gamma\,(A_2^3-A_2K^2),
 \qquad B_2=\cB(W_2)
\]
by \eqref{eq:traceflat}. The following gives the last implication
of the geometric construction, separately from the calibration.

\begin{proposition}\label{prop:assembly}
For the lift $W$ of Proposition~\ref{prop:refined}, the two
expressions for the same trace are
\[
   \mathfrak T=\epsilon_{n,r}\,\frac{I_2}{3}
              =\epsilon'_{n,r}\,\frac{B_2}{6},
   \qquad \epsilon_{n,r},\epsilon'_{n,r}\in\{1,-1\}.
\]
In particular the proportionality required in
Section~\ref{subsec:reduction} holds.
\end{proposition}

\begin{proof}
Use the map $W$ on $C$ of Proposition~\ref{prop:refined}. For
the first equality project to $X=Y=0$ in the displacement
parameters. The result through order two in $U$ is the two
Kodaira--Spencer maps with the first leg taken through order two,
applied to $w^{(2)}_{\cO}$, with the ordered alternating input.
Proposition~\ref{prop:parts} identifies the result after the curve
trace with $1/3$ times the pairing of this cofactor with
$\Tr_\pi\rho_3(A_2^3-A_2K^2)$, up to the chosen sign.
More explicitly, for $F=A_2^3-A_2K^2$ the projection formula gives
\[
 \Tr_M\!\left((\Tr_\pi\rho_3(F))\, w^{(2)}_{\cO}\right)
  =\Tr_M\Tr_\pi\!
       \left(\cof_{\pi^*\TT_M}\big(\rho_3(F)\wedge\pi^*\Gamma\big)\right)
\]
with the transpose order of Section~\ref{sec:bijet}. Both entries in
$\rho_3(F)$ are paired against the two free rows. The differential
of the map to the stack of pairs fixes $D=\TT_{C/M}$, so the
contraction on the right is the one of Lemma~\ref{lem:vertical}.
By \eqref{eq:vertical} the integrand is, up to the determinant
order, $\cof_{\TT_C}(F\wedge\pi^*\Gamma)$. Composition of traces
and \eqref{eq:trace-int} identify its trace with $I_2$. The
allowed classes in that theorem include the powers of the
dualizing line and the pullbacks of all the original Hodge classes.

For the other equality use \eqref{eq:refinedconnecting} before
taking either trace. Proposition~\ref{prop:transfer} computes the
result by the two branches, using \eqref{eq:trace-common} on each
cut. This gives the second expression.

We record the dependence of the two signs. The relative complexes
in the local resolutions have fixed generator orders at every node.
The comparison with the Cartier boundary uses the same order on
each chart, including when the partial normalization is disconnected.
The block rule puts the smoothing row first and replaces it by a
block of $n$ evaluation rows under the determinant comparison at
$t=0$. More explicitly the relevant triangles have consecutive
ranks
\[
 \begin{array}{c|rrr}
    &\text{fiber}&\text{middle}&\text{quotient}\\ \hline
   \text{smoothing}& r-1&r&1\\
   \text{evaluation difference}&r-1&r-1+n&n\\
   \text{universal curve}&1&r+1&r .
 \end{array}
\]
In the middle row one takes $B=j^*\TT_Y$ as a single object.
There is no need to commute the determinant factors of two
connected components. The identification at $t=0$ is the one
from the differential of gluing, and the change of determinant
for $t\ne0$ is measured relative to that identification by
Lemma~\ref{lem:cutdetjet}. The factors $P_i^{\ell_i}$ have
degree zero. All permutations internal to the normalization
of the auxiliary complex $Q$ occur identically in the twisted
and the untwisted determinant and cancel in the ratio. The calculation uses only virtual ranks in determinant
permutations, by Lemma~\ref{lem:cof}. In particular no dimension
of a chosen space of obstructions occurs. The contraction in
\eqref{eq:vertical} has $m=2$ and base rank $r$. Finally $\Gamma$
is a single block of bidegree $(r-2,r-2)$ kept in the same order
throughout. The only other permutations of labels are the graded
permutations already in the definition of $\cB$. This gives the
asserted dependence on $n,r$ alone.
\end{proof}

\begin{proof}[Proposed proof of Theorem~\ref{thm:full}]
By Proposition~\ref{prop:assembly} the two terms are proportional
with constant $\epsilon'_{n,r}/(2\epsilon_{n,r})$. For every fixed
$(n,r)$ the calculation in Proposition~\ref{prop:calibrate} has
nonzero ordered sum and ratio $-1/2$. Thus
\[
 \int_{[M]^\vir}\Gamma\,\pi_*(A_2^3-A_2K^2)
 =-\frac12\,\cB\big((b^3-b)\psi_+
       +((1-b)^3-(1-b))\psi_-+(3b^2-1)c_+\big)
\]
for every list of the required bidegree. Section~\ref{subsec:reduction} now gives
$L_m\cZ_X=0$ for every $m\geq-1$, including the coefficients
of all monomials in the odd variables.
\end{proof}

\appendix

\section{The cofactor and the virtual fundamental class}\label{sec:trace}

We give the trace argument in the form used here. The two comparisons needed are integration of
Hodge classes on a space of maps and composition of coherent
traces through a cut. For the latter, comparison on the image
of the cofactor alone would not suffice. We use the original
universal curve and include every node of that curve.

Let $Y$ be a proper quasi-smooth derived Deligne--Mumford stack over
$\C$ of pure virtual dimension $d$. Put $\omega_Y=\det\LL_Y$.
We write $[Y]^{\vir}$ for the virtual class on the classical truncation
$t_0Y$, with rational coefficients. The comparison in
\cite[\S3.3]{KhanI}, applied over the classical base $\Spec\C$,
identifies the quasi-smooth fundamental class with that of the
induced perfect obstruction theory.
We use the following classes on $Y$. Pull back classes
in $H^q(S,\Omega_S^p)$ along morphisms $h:Y\to S$ to smooth projective
varieties, using $h^*\Omega^1_S\to\LL_Y$, and take products with first
Chern classes of line bundles on $Y$. We use the same notation for the
resulting classes in $H^q(Y,\bigwedge^p\LL_Y)$ and for the corresponding
singular cohomology classes on $t_0Y$. We normalize the Hodge comparison
in holomorphic degree $p$ by the $p$-th power of the normalization in
degree one, so that $d\log$ represents the topological first Chern class.
We take products with the signs of the total complex. With this convention
the Serre trace on a smooth projective variety is integration.
One can check the normalization on a connected variety of
dimension $h$ using a transverse intersection of $h$ general
hyperplane sections. Their Chern product is represented at each
point of intersection by the product of the local logarithmic
differentials by the divisor connecting sequences. In local
parameters its iterated residue is one. Thus the two functionals
agree on this nonzero product and hence on the one-dimensional
space $H^h(\Omega^h)$ by Serre duality.

\begin{theorem}\label{thm:trace}
Suppose $Y$ has a vector bundle on which every geometric stabilizer acts
faithfully and a line bundle whose restriction to $t_0Y$ is the pullback
of an ample line bundle on its projective coarse space. There is a trace
$\Tr_Y:H^d(Y,\omega_Y)\to\C$ with the following properties.
For every product $\theta$ as above of total bidegree $(d,d)$, $d\geq 0$,
\begin{equation}\label{eq:trace-int}
  \Tr_Y\bigl(\cof_{\TT_Y}(\theta)\bigr)
       =\int_{[Y]^{\vir}}\theta .
\end{equation}
If $f:Z\to Y$ factors as a quasi-smooth closed immersion followed by
a projective bundle projection, the relative trace defined below satisfies
\begin{equation}\label{eq:composition}
 \Tr_Y\circ\Tr_f=\Tr_Z
 \quad\text{on } H^{\operatorname{vdim}Z}(Z,\omega_Z).
\end{equation}
Here the trace on $Z$ can be defined by base change of the construction
for $Y$. For composites we use the composite relative trace.
The relative traces commute with derived base change and with
tensoring by a perfect complex from the base.
\end{theorem}

\subsection{Duality for a closed immersion}

Let $i:Y\hookrightarrow A$ be a quasi-smooth closed immersion. In this
subsection $A$ may be derived. We use affine notation for sheaves of
algebras, writing $A$ also for $\cO_A$ and $B$ for $Ri_*\cO_Y$. Put
\[
 E=\LL_{B/A}[-1],\qquad m=\rk E,\qquad R=B_l\otimes_A B_r .
\]
The subscripts distinguish the two copies of $B$. Locally $B$ is the
Koszul algebra of $m$ equations over $A$, with no regularity assumption on
their classical zero scheme \cite[\S2.3.6 and Proposition~2.3.8]{KR}.
Thus $E$ is a vector bundle and $B$ is perfect over $A$.

We regard $R$ as a $B_l$-algebra augmented by multiplication. Recall
that for an augmented $D$-algebra $U$ in nonpositive cohomological
degrees there is a functorial
decreasing multiplicative filtration $F^0U=U$, $F^1U=\fib(U\to D)$ with
\begin{equation}\label{eq:trace-gr}
 \operatorname{gr}_F^p U
   \simeq\Sym_D^p(D\otimes_U\LL_{U/D}),\qquad
 d_{U/D}:F^pU\longrightarrow F^{p-1}U\otimes_U\LL_{U/D}
 \quad (p\geq 1).
\end{equation}
The filtration is the derived augmentation filtration, as in
\cite[Construction~5.2 and Proposition~5.5]{BMth}. To specify
the differential and allow a varying base $D$ we give the free
resolution calculation. Resolve the pair $(D,U)$ simplicially by free
pairs $(\C[x],\C[x,y])$ augmented by $y\mapsto 0$, using generators
for the base and the augmentation ideal. Here the free
resolution is the bar resolution for the
adjunction between augmented pairs and two sets of generators.
The underlying two simplicial sets of the augmented resolution
are split by the unit of the adjunction, so realization recovers
the pair. On these pairs take the powers
of $(y)$ and differentiate with respect to $y$. The chain rule makes
the indicated maps natural for substitutions preserving the augmentation.
Geometric realization gives \eqref{eq:trace-gr}, since the cotangent
complex is computed by this free resolution and relative tensor products
commute with realization by the two-sided bar construction. More
explicitly the quotient $(y)^p/(y)^{p+1}$ is the symmetric power
of the module generated by $dy$ at $y=0$. Its transition maps
are symmetric powers of the linear terms in substitutions.
Realization is exact on modules and commutes with the finite
tensor powers and the symmetric summands over $\C$. This proves
the graded formula. On the graded algebra the map is the derivation
sending each generator to
itself in the coefficient module. Base change in $D$ gives an equivalence
on the total algebra and on each graded piece, hence on every $F^p$ by
induction using the fiber sequences. This also gives the construction
on sheaves.

Here $\LL_{R/B_l}=R\otimes_{B_r}E[1]$. In a Koszul presentation with
generators $\eta_j$ of degree $-1$, $R$ is freely generated over $B_l$
by the closed elements $\eta_{j,r}-\eta_{j,l}$. For a free augmented
algebra the filtration is by symmetric degree, as follows by resolving
the generating module. Thus $F^{m+1}R=0$ and we have a canonical map
\[
 \kappa_i:\det E[m]\simeq F^mR\longrightarrow R.
\]
It is $R$-linear because on the last layer the action factors through
$\operatorname{gr}_F^0R=B$. Write $B^\vee=R\mathcal Hom_A(B,A)$.
Restriction along $\kappa_i$ is the $R$-linear map
\[
 B_l\otimes_A B^\vee
   \simeq R\mathcal Hom_{B_l}(R,B_l)
   \longrightarrow R\mathcal Hom_{B_l}(\det E[m],B_l).
\]
The target has the action through $B$. Extending scalars along $R\to B$
identifies the source with $B^\vee$, since it is induced from $B_r$.
The adjunction therefore factors restriction as
\begin{equation}\label{eq:trace-purity}
 B_l\otimes_A B^\vee\xrightarrow{\mu} B^\vee
       \xrightarrow{\vartheta_i}(\det E)^\vee[-m],
\end{equation}
where $\mu$ is the $B$-action on the dual. In the Koszul presentation
$\kappa_i$ sends the ordered top generator to
$\prod_j(\eta_{j,r}-\eta_{j,l})$. Extracting the coefficient of the top
monomial on the right gives $1$. This functional generates $B^\vee$ over
$B$ by the perfect pairing of complementary exterior powers, proving that
$\vartheta_i$ is an isomorphism. All steps commute with derived base
change. We define the relative trace by
\[
 Ri_*(\omega_i[-m])\xrightarrow{\vartheta_i^{-1}}B^\vee
       \xrightarrow{\ \varphi\mapsto\varphi(1)\ } A ,
 \qquad \omega_i=\det\LL_{Y/A}=(\det E)^\vee .
\]
For coefficients pulled back from $A$ we tensor this map with the
coefficient complex. In particular, taking coefficients in $\omega_A$
with its dimension shift gives the map used in \eqref{eq:composition}.

\subsection{The top exterior power}

Let $i:Y\to A$, $B$, $E$ and $m$ be as above, let $G$ be a vector
bundle on $A$, and let $u:E\to i^*G$ be a morphism of $B$-modules.
The relative derivation defines an $A$-linear operator
\[
 D_u:B\xrightarrow{d_{B/A}}E[1]\xrightarrow{u[1]} B\otimes_A G[1].
\]
At each iteration apply $D_u$ to the $B$-factor, placing the new
$G[1]$ before the old ones. Write $D_u^{(m)}$ for the result of
$m$ iterations followed by exterior multiplication and division by $m!$.
Put $T=\bigwedge^m G[m]$ and let $\epsilon:R\to B$ be multiplication.
The top symbol of this operator is the composite
\begin{equation}\label{eq:trace-symbol}
 \det E[m]\xrightarrow{\kappa_i}R
   \xrightarrow{\,1\otimes D_u^{(m)}\,}R\otimes_A T
   \xrightarrow{\,\epsilon\otimes1\,} B\otimes_A T .
\end{equation}
We claim that this composite is $(\bigwedge^m u)[m]$ as a map
of $B_l$-modules.

Indeed, $1\otimes D_u$ is $d_{R/B_l}$ followed by the base change
of $u[1]$ from $B_r$. By \eqref{eq:trace-gr} it maps $F^pR$ to
$F^{p-1}R\otimes_A G[1]$ for $p>0$. On this graded step it is the
derivation taking a generator $e\in E[1]$ to $u[1](e)$.
The composite from $F^m$ to $\operatorname{gr}^0$ factors
through the successive graded maps since $F^{m+1}=0$ and every
step lowers the filtration by at most one. A term that retains one
additional degree at any step maps to zero under $\epsilon$.
On $\Sym_B^m(E[1])=\det E[m]$, the $m!$ orderings of the
generators give the same exterior product. The sign of the
permutation of the odd generators cancels the sign in the exterior
projection. This proves the claim by a calculation of maps of
filtered complexes, including on a nonaffine base.

For an arbitrary $A$-linear map $D:B\to B\otimes_A T$ let
$\sigma(D)$ denote the composite \eqref{eq:trace-symbol} with
$D$ in place of $D_u^{(m)}$. Tensor--Hom adjunction identifies
it with a morphism $A\to T\otimes_A (\det E)^\vee[-m]$.
Explicitly, write $D$ as a morphism
$A\to B\otimes_A T\otimes_A B^\vee$ and move $T$ to the front
by graded symmetry. By restriction along $\kappa_i$ and
\eqref{eq:trace-purity}, the remaining operation on
$B\otimes_A B^\vee$ is $\vartheta_i\mu$. Consequently
\[
 \Tr_i(\sigma(D))=\tr_A(D):A\longrightarrow T .
\]
Indeed $\vartheta_i^{-1}$ cancels $\vartheta_i$, and evaluating
$\mu(b,\varphi)$ at $1$ gives $(-1)^{|b||\varphi|}\varphi(b)$.
This is exactly the symmetry and evaluation in the definition of the
trace with coefficients. The equality is an identity of morphisms
on the ambient space before taking cohomology.

We next identify the operator when $A$ is smooth over $\C$,
$G=\Omega^1_{A/\C}$ and $u$ is the conormal map. We use the
extension of first principal parts for the Atiyah class and the
cotangent transitivity triangle for $u[1]$, with the connecting
maps taken in the same order. We give the comparison since an
equality of extension classes checked only on affine open sets
would be insufficient here.

Use the sheaf of algebras notation of the preceding subsection.
Set $I_\Delta=\ker(A\otimes_\C A\to A)$ and
$P^1_A=(A\otimes_\C A)/I_\Delta^2$.
For a polynomial $A$-algebra $F$ write $P^1_A(F)=P^1_A\otimes_{A,2}F$.
There is a natural commutative diagram of exact sequences of
$A$-modules
\[
\begin{array}{ccccccccc}
 0&\to&G\otimes_A F&\longrightarrow&P^1_A(F)&\longrightarrow&F&\to&0\\
 &&\big\Vert&&\big\downarrow{\scriptstyle \rho}&&
       \big\downarrow{\scriptstyle d_{F/A}}\\
 0&\to&G\otimes_A F&\longrightarrow&\Omega^1_{F/\C}
       &\longrightarrow&\Omega^1_{F/A}&\to&0 .
\end{array}
\]
Here $\rho((a\otimes b)\otimes x)=a\,d_{F/\C}(bx)$.
This formula is balanced for the second $A$-action. It kills the
square of $I_\Delta$ by the product rule, and sends
$(1\otimes b-b\otimes1)\otimes x$ to $x\,db$. These computations
verify both squares. The first row is exact since $P^1_A$ is
split over its second $A$-action. The second is exact since $F$
is polynomial over $A$.

Resolve $B$ by simplicial polynomial $A$-algebras and apply
the diagram termwise. For the resolution on sheaves one uses
the free algebra on the underlying sheaf of sets, iterated by
the bar construction. For a simplicial input one takes the
diagonal of the resulting bisimplicial resolution. The underlying
resolution is split after forgetting the algebra structure, and
hence realizes to $B$. The construction is functorial in $F$, so
both rows and all three arrows are defined on the resolution.
The upper row realizes to the principal parts triangle of $B$
since $P^1_A$ is flat on the right. The lower row realizes to
the transitivity triangle, viewed on $A$. Indeed for a
polynomial algebra over the smooth base the two modules of
differentials compute the corresponding cotangent complexes.
On realization they compute $\LL_{B/\C}$ and $\LL_{B/A}$ by
the free resolution definition, or by the universal property
of derivations applied to the realized algebra. Compare
\cite[Tags 08UQ and 09DC]{Stacks} for the transitivity and
principal parts constructions. Naturality of the connecting
maps now gives the equality in the derived category of $A$
\[
 \operatorname{At}_A(B)=u[1]\circ d_{B/A}=D_u.
\]
With $d\eta_j=f_j$ in a Koszul model, the discrepancy for the lift
$1\otimes\eta_j$ is $1\otimes f_j-f_j\otimes1$, giving $df_j$
with the indicated ordering.

Thus the symbol and trace computations give
\begin{equation}\label{eq:trace-ch}
 \Tr_i\bigl(\textstyle\bigwedge^m u\bigr)
   =\tr_A(D_u^{(m)})=\ch_m(Ri_*\cO_Y)
               \quad\text{in } H^m(A,\Omega_A^m).
\end{equation}
For the last equality take $A$ smooth projective as in the
application. For a line bundle, local frames related by
$e_j=g_{ij}e_i$ give splittings of the first principal parts
sequence whose difference on $e_i$ is
$g_{ij}^{-1}dg_{ij}\otimes e_i$. This gives $c_1$ with the
convention of \cite[Tag 0FLE]{Stacks}. The assertion follows
for a filtered bundle with line quotients by taking triangular
matrices of principal parts in adapted frames. For an arbitrary
bundle pull back to the flag bundle and use injectivity of pullback
by the projective bundle formula. Finally, on a bounded resolution
by vector bundles the filtration by terms is preserved by the
principal parts triangle. Its trace is the sum of the traces on
the associated graded, with the sign of each cohomological shift. Indeed choose
termwise splittings over an affine cover. Their differences
preserve term degree and the commutators with the internal
differential raise it. Only products of the degree-preserving
terms contribute to the diagonal of a power of this representative.

A check on the global nature of this calculation is the derived
zero locus of the identically zero section of a line bundle $H$
on $A$. Here $B=\cO_A\oplus H^{-1}[1]$. Formula~\eqref{eq:trace-ch}
gives $-c_1(H^{-1})=c_1(H)$ in degree one. The differential
of the zero equation in any one trivialization vanishes. The
transition of its Koszul generator in the principal parts
diagram retains the Chern class.

The determinant and the Koszul dual use the same order of
equations. The normalization can be tested for every $m$ on a
point in $(\PP^1)^m$. The ordered local differentials give a
product of residues $\Res_0(dx/x)=1$, and the Koszul resolution
has degree-$m$ Chern character of integral one. With $d$ further
differentials use the product with $\PP^d$ and its top hyperplane
power. These tests specify the signs of the shifts in the formula
with additional inputs.

\subsection{Composition of traces}

Consider quasi-smooth closed immersions
$Z\xrightarrow{a}Y\xrightarrow{b}A$ with structure algebras $C,B,A$,
respectively. Put $E_f=\LL_f[-1]$, $m=\rk E_b$, $s=\rk E_a$, and
\[
 S=C\otimes_A B,\qquad R=C\otimes_A C,\qquad
 P=C\otimes_B C=R\otimes_S C.
\]
These are augmented $C$-algebras. The exact sequence
$0\to a^*E_b\to E_{ba}\to E_a\to 0$ follows from transitivity.
Under its determinant isomorphism, we claim that $\kappa_{ba}$ is
\begin{equation}\label{eq:trace-kappa}
 F^mS\otimes_C F^sP\longrightarrow F^mS\otimes_C P
    \simeq F^m S\otimes_S R\longrightarrow R .
\end{equation}
The first map uses $\kappa_a$ and the last uses $\kappa_b$ after
base change in the left copy of $B$.

Use the convolution tensor product of decreasing filtrations, in which
filtration indices add. The natural map
\[
 F^\bullet R\otimes_{F^\bullet S}F^\bullet C\longrightarrow F^\bullet P
\]
is an equivalence. In fact, $C$ has only its degree zero layer. Taking
associated graded commutes with convolution by the direct sum formula
for graded tensor products, and with relative tensor products by the
bar construction. Thus the map on graded algebras is
\[
 \Sym_C(E_{ba}[1])\otimes_{\Sym_C(a^*E_b[1])}C
       \longrightarrow\Sym_C(E_a[1]).
\]
It is an equivalence by the conormal sequence and the universal property
of the symmetric algebra. On the total objects the map is the defining
equivalence for $P$, so taking successive fibers proves the assertion
in each filtration degree.

In $F^\bullet S$ use the filtered submodule whose $p$-th term is
$F^{\max(p,m)}S$. It consists of the single layer $F^mS$ in filtration
degree $m$, with action through $F^\bullet C$. Tensor its inclusion
with $F^\bullet R$ over $F^\bullet S$. In degree $m+s$ we obtain
\[
 F^mS\otimes_C F^sP\longrightarrow F^{m+s}R.
\]
Both sides are their last graded pieces. The map multiplies the top
exterior power of the subbundle by lifts of the top exterior power
of the quotient. Any change of a lift adds a repeated subbundle
factor. The map on the last graded pieces is functorial in
the short exact sequence of conormal bundles by the symmetric
algebra description. Such sequences of fixed ranks are classified
by the ordinary stack of flags, the classifying stack of the
corresponding block parabolic group. Indeed a quotient onto a
bundle splits locally, and the changes of adapted frames take
values in that group. Thus the computation in frames identifies
a map of lines on this ordinary stack before derived pullback.
This is the determinant isomorphism, proving
\eqref{eq:trace-kappa}.

To see that this computes the composite duality, pair the right
$C$-factor of $R$ with $R\mathcal Hom_B(C,B)$ to obtain $S$. This
evaluation is $S$-linear. Its restriction along
$F^mS\otimes_S R\to R$ is therefore the evaluation tensored with
$F^mS$ over $S$. On $P$ the first restriction in
\eqref{eq:trace-kappa} gives the duality for $a$. Pairing the right
$B$-factor of $S$ with $R\mathcal Hom_A(B,A)$ and restricting to $F^mS$
gives the duality for $b$. The two evaluations together are evaluation
for the adjunction
\[
 R\mathcal Hom_A(B,A)\otimes_B R\mathcal Hom_B(C,B)
       \simeq R\mathcal Hom_A(C,A).
\]
Consequently \eqref{eq:trace-purity} respects composition, including
the order of the two shifted determinants. In local Koszul
coordinates evaluating the second top functional past $m$ odd
generators contributes $(-1)^{ms}$. This is the same sign as
reordering the dual of the two shifted determinant factors.

For projection along a smooth projective variety $S$ we use Serre
duality with relative trace on $\omega_S[\dim S]$
\cite[Tags 0AWG, 0B6S and 0FVY]{Stacks}. On a product this is the
ordinary trace tensored with the base. This description commutes with
derived base change, as is also seen by computing the pushforward by
a finite affine cover of $S$. For projective bundles the trace descends
from the same construction in local frames, since the Serre pairing
is invariant under linear changes of frame. For any of our relative
traces on $\det\LL_f[\operatorname{vdim} f]$, the projection formula
gives the trace with perfect coefficients on the base.

Let $a:Z\hookrightarrow A$ be a quasi-smooth closed immersion and
$b:Z\to S$ a morphism. Write $p_A,p_Z$ for the projections from the
products with $S$. Factor $(a,b)$ as the graph $\Gamma_b$ followed
by $a\times\id_S$. The closed immersion calculation and the tensor
description of the projection give
\[
 \Tr_{p_A}\Tr_{(a,b)}
   =\Tr_a\Tr_{p_Z}\Tr_{\Gamma_b}=\Tr_a .
\]
For the last equality, the graph followed by $p_Z$ is pulled back from
the diagonal of $S$ followed by the first projection. On that classical
base the composite on $\cO_S$ is multiplication by a function. At
each point the equations $y_j-x_j$ in local parameters give the
ordered Koszul residue $1$, so the function is $1$ and remains so
after base change. Comparing two projective embeddings by their
product now defines the absolute trace on a quasi-smooth projective
derived scheme independently of the embedding. Embedding the base in
a smooth projective variety proves \eqref{eq:composition} for a closed
immersion followed by a product projection.

For a projective bundle over a projective derived scheme, twist the
bundle defining it in the quotient convention until it is generated by
global sections. Indeed the truncation is globally generated for large
twists, and the sections lift by Serre vanishing on the finitely many
negative cohomology sheaves. There are finitely many by the local
Koszul description and quasi-compactness. This embeds the projective
bundle linearly in a product with projective space. The comparison
of the two projections is pulled back from the universal linear
subspace over a Grassmannian, where successive linear equations give
the same trace by the one-variable residue formula. This proves
\eqref{eq:composition} for the projective bundle factorizations as well.

\subsection{Virtual integration on a derived scheme}

Suppose first that $Y$ is a projective derived scheme. Choose a closed
immersion $i:Y\to A$ into a smooth projective variety so that $\theta$
is the pullback of some $\eta\in H^d(A,\Omega_A^d)$. Indeed, append
the graphs of the given morphisms. Write each line bundle as the
quotient of two sufficiently positive bundles and append the morphisms
to projective spaces given by lifted generating sections. The immersion
is quasi-smooth by transitivity, since $\LL_Y$ has amplitude $[-1,0]$
and $i^*\Omega_A^1\to H^0(\LL_Y)$ is surjective on the truncation.
Write $m=\dim A-d$.

In the presentation $[E\xrightarrow{u}i^*\Omega_A^1]$ of $\LL_Y$,
the composite
\[
 i^*\Omega_A^d\longrightarrow\bigwedge^d\LL_Y
      \xrightarrow{\cof_{\TT_Y}}\omega_Y
\]
wedges with $\bigwedge^m u$ in front of the $d$ inputs. This is the
defining minor formula for a two-term presentation, applied to the
universal bundle map and then pulled back. Equations
\eqref{eq:trace-ch} and \eqref{eq:composition} and the projection
formula give
\[
 \Tr_Y\bigl(\cof_{\TT_Y}(\theta)\bigr)
    =\int_A\ch_m(Ri_*\cO_Y)\,\eta .
\]
The Riemann--Roch transformation commutes with proper representable
pushforward, and for a quasi-smooth derived scheme it sends the class
of its structure sheaf to its virtual class multiplied by the virtual
Todd class \cite[Theorems~6.10(ii), 6.12 and Remark~6.13]{Khan}.
Thus
\[
 \ch(Ri_*\cO_Y)\operatorname{Td}_A\cap[A]
   =i_*\bigl(\operatorname{Td}^{\vir}_Y\cap[Y]^{\vir}\bigr).
\]
Both Todd classes have constant term one. Comparing codimensions in
increasing order gives $\ch_j(Ri_*\cO_Y)=0$ for $j<m$ and
$\ch_m(Ri_*\cO_Y)\cap[A]=i_*[Y]^{\vir}$. Taking cycle classes before
pairing with $\eta$ proves \eqref{eq:trace-int}, including the case
of nonalgebraic Hodge inputs.

\subsection{Finite stabilizers}

We give the passage to stacks in detail because the map to a point
need not be representable. Adapt the construction of
\cite[\S3, proof of Theorem~2.1 and Lemma~3.2]{KV}. Let $V$ be the
faithful vector bundle of Theorem~\ref{thm:trace} and set
$W=(V\oplus\cO)^{\oplus a}$ with $a>\dim t_0Y$. Write
$l=\rk W-1$. For each nonidentity element of a stabilizer, the
trivial summand and faithfulness imply that every eigenspace in $W$
has codimension at least $a$. The fixed points in each projective
fiber are a finite union of their projectivizations. Since the inertia
is finite, the nonfree locus has dimension at most $\dim t_0Y+l-a<l$.

Take $l$ general hypersurfaces in $\PP_Y(W)$, each of sufficiently
divisible relative degree $D$ and sufficiently positive twist by the
given polarization. A power of the tautological line descends to the
coarse space by \cite[Lemma~3.2]{KV}. Its descent is relatively ample,
as one checks on the finite quotients of the projective fibers.
After twisting and taking a further power we obtain a very ample line
on the coarse space. Thus the sections can be chosen to have no common
zero on the nonfree locus. They lift to the derived space by Serre
vanishing as above, using exactness of finite group invariants over
$\C$ on coarse space charts. Their derived intersection $p:Z\to Y$
has trivial inertia on its truncation. The truncation is a projective
scheme, since it lies in the free open of the projective coarse space
and is proper. The restricted polarization, with lifted sections of
a sufficiently high power, gives a projective embedding of $Z$.
The morphism $p$ is quasi-smooth of relative virtual dimension zero.

Set $J_p=\cof_{\TT_{Z/Y}}(1)$ and $c_p=D^l$. We have
\begin{equation}\label{eq:trace-degree}
 \Tr_p(J_p)=c_p\cdot 1,\qquad p_*[Z]^{\vir}=c_p[Y]^{\vir}.
\end{equation}
For the first equality use the ordinary parameter stack of a rank
$l+1$ vector space, the twisting lines and the $l$ homogeneous
polynomials. It is a vector bundle over a product of classifying
stacks. On its dense transverse open the relative determinant is the
Jacobian, and the residue of the Jacobian at each simple zero is $1$.
The trace is a regular function on this smooth stack and equals $D^l$
there by the degree of a complete intersection. Pullback of this
equality of morphisms gives the first assertion even for dependent
equations. For the second, the virtual class of the derived zero locus
pushes forward to the top Chern class of the bundle of equations
capped with the smooth pullback of $[Y]^{\vir}$. This follows by
base change from the zero section and the self-intersection formula
\cite[Theorems~3.12, 3.13 and Corollary~3.17]{KhanI}, using the
homotopy scaling the section to zero. Only the term
$D^l c_1(\cO(1))^l$ survives the projective bundle pushforward.

For $\xi\in H^d(Y,\omega_Y)$ define
\[
 \Tr_Y(\xi)=c_p^{-1}\Tr_Z(J_p\,p^*\xi).
\]
For another such intersection $p':Z'\to Y$, the fiber product
$Z\times_Y Z'$ is a projective derived scheme, being a relative
complete intersection in a projective bundle over $Z$. On this
product apply the scheme case of \eqref{eq:composition} first to
one projection and then, separately, to the other. By
\eqref{eq:trace-degree} the trace of the pullback of $\xi$ times
$J_pJ_{p'}$ equals both $c_{p'}\Tr_Z(J_p p^*\xi)$ and
$c_p\Tr_{Z'}(J_{p'}p'^*\xi)$. This proves independence, and allows
any such base-changed intersection with projective scheme source.
The cofactor identity for the triangle
$\TT_{Z/Y}\to\TT_Z\to p^*\TT_Y$ gives
\[
 \cof_{\TT_Z}(p^*\theta)=J_p\,p^*\cof_{\TT_Y}(\theta).
\]
The scheme case of \eqref{eq:trace-int} and the second identity in
\eqref{eq:trace-degree} now prove \eqref{eq:trace-int} for $Y$.
For a morphism $f:Z_1\to Y$ in the theorem, pull $p$ back to $Z_1$.
The resulting space is projective over $Z$ by the assumed
factorization. Its relative determinant section is the pullback of
$J_p$. Base change of the relative trace, the projection formula and
the scheme case of \eqref{eq:composition} give
$\Tr_Y\Tr_f=\Tr_{Z_1}$.
This proves Theorem~\ref{thm:trace}.

\subsection{Stable maps in arbitrary genus}\label{subsec:tracegw}

Let $M=\cM_{g,k}(X,\beta)$ with its derived enhancement, and let
$\pi:C\to M$ be the original universal family with universal map
$f:C\to X$. The relative tangent complex of the space of maps
over the smooth stack of pointed prestable curves is
$R\pi_*f^*TX$. This follows from the derivation property of
$\LL_X$ by adjunction in the relative mapping stack
\cite[\S2.2, Definitions~2.4--2.6]{STV}. Its amplitude is
$[0,1]$ because the fibers are curves and $X$ is smooth.
The only possible degree $-1$ cohomology of the absolute tangent
at a geometric point is the space of infinitesimal automorphisms,
which vanishes by stability in characteristic zero. This gives
quasi-smoothness. The obstruction theory on the truncation is
the stable map obstruction theory by \cite[\S2.2, following
Definition~2.6]{STV}. Thus the virtual class in
Theorem~\ref{thm:trace} is the ordinary Gromov--Witten class, by
\cite[Theorem~3.12 and \S3.3]{KhanI} applied over the smooth
curve stack. These facts apply to each connected component of a
normalization with the two new points retained as markings.

Here is a verification of the two bundle hypotheses of
Theorem~\ref{thm:trace}. We can suppose that $M$ is nonempty.
Take an embedding $X\hookrightarrow\PP^N$, with associated line
bundle $\cO_X(1)$, and put $D=\int_\beta c_1(\cO_X(1))$.
For $\beta\ne0$, replace the embedding by a Veronese embedding
so that $D\geq\max(2g+1,3)$. With $c_0\geq3$ set
\[
 \mathcal P=\omega_\pi\Big(\sum_i s_i\Big)
                   \otimes f^*\cO_X(c_0),\qquad
 e=a(2g-2+k+c_0D).
\]
The line $\mathcal P$ is positive on each irreducible component.
For a contracted component this follows by stability. On a
noncontracted component the first factor has degree at least
$-2$ and the second has degree at least three. Take $a$ large
enough that $\mathcal P^a$ is relatively very ample with no
higher cohomology on the fibers, uniformly by boundedness and
relative Serre vanishing. The complex
$V=R\pi_*\mathcal P^a$ is then a vector bundle of rank $h=e+1-g$
by perfect base change and the fiber criterion. The complete
linear system embeds $C$ in $\PP_M(V)$, in the quotient
convention. Indeed the restriction to the classical truncation
is a closed immersion and the evaluation map is surjective on
geometric fibers. An automorphism acting trivially on $V$
therefore fixes the embedded marked map pointwise.

For the polarization we use the stable map construction of
Baldwin and Swinarski \cite[Definitions~4.1--4.2, Theorem~6.1
and Corollary~6.2]{BS}. In the notation here its smooth-source
hypothesis concerns the ambient $\PP^N$ of degree $D$.
For $D=0$ nonemptiness implies $2g-2+k\geq1$, and a constant
map from a smooth stable pointed curve has the required type.
For $D>0$ choose a degree $D$ line bundle on a smooth curve
of genus $g$. Subtracting any one point leaves degree $>2g-2$,
so Serre duality and the restriction sequence give global
generation. After choosing one nonzero section choose another
nonvanishing on the finite support of its zeros. This pencil
defines a degree $D$ map to a line. It admits any prescribed
number of distinct markings and has finite deck group. This
verifies the hypothesis for every genus, even if no map to
$X$ of the given type has smooth source.

To meet the numerical conditions of that theorem first take
$a$ sufficiently large, and choose the Hilbert exponents
$m,\widehat m$ and common marked weight $m'$ with
\[
 \frac{\widehat m}{m}=\frac{c_0a}{2a-1},
 \qquad \frac{m'}{m^2}=\frac{a}{2a-1}.
\]
Then $D\widehat m/m+km'/m^2<(e-9g+7)/8$ for large $a$
since $e$ grows linearly in $a$ with positive slope. Both errors
in the ratios are zero, and all lower bounds on $m,\widehat m$
as well as the error bound hold for $m$ sufficiently large
and divisible. The case of a point target can also be treated by
its inclusion in a positive-dimensional projective space.

We describe the lift of the resulting polarization to the
derived stack. The Hilbert factor in frames of $V$ is the
Pl\"ucker line of the quotient of sections on the ambient
product by the equations of the graph. The quotient over $M$
is given by the perfect pushforward of
$\mathcal P^{am}\otimes f^*\cO_X(\widehat m)$, concentrated in
degree zero on geometric fibers. The marked factors are the
powers of the tautological lines evaluated at the sections.
Explicitly we take
$s_i^*\mathcal P^{am'}\otimes\ev_i^*\cO_X(1)$ at the $i$-th
section, with ambient marked weights $\widehat m'_i=1$.
Consequently the product of the determinant of this pushforward
and the marked factors, with the linearizations of
\cite[Definitions~4.1--4.2]{BS}, is defined equivariantly on
the derived frame bundle. If the scalar weight in the frame
action is $w$, take its $h$-th power and twist by the determinant
character to power $-w$. This kills the scalar weight and
preserves the special linear action on the $h$-th power.
Descent along the frame bundle gives a line on $M$. On the
truncation the projective frame construction gives precisely
the stable Hilbert locus of maps to $X$ with class $\beta$.
The chosen linearization, after a further power, is the pullback
of the ample line from its projective GIT quotient by
\cite[Theorem~6.1 and Corollary~6.2]{BS}. This is the required
line on $M$.

For a product $M_1\times M_2$ of stable map stacks, take the
direct sum of the two pulled-back faithful bundles and the
external product of the polarizations. On finite quotient charts
the coarse space of the product is the product of the coarse
spaces, since invariants under the two groups can be taken in
succession. The external product is ample there by the Segre
embedding. The virtual class is the external product of the
virtual classes, by base change and composition of quasi-smooth
fundamental classes \cite[Theorems~3.12--3.13]{KhanI}.
This applies also when the two factors have the same numerical
type. They remain ordered.

\subsection{The universal family and the choice of a node}
\label{subsec:tracenode}

The embedding $C\hookrightarrow\PP_M(V)$ is quasi-smooth by
transitivity since $\pi$ is a nodal family, locally given at a
node by the one relative equation $xy=q$. A power of
$\mathcal P^a$ on the truncation descends to the coarse space by
\cite[Lemma~3.2]{KV}, and its descent is relatively ample as in
the finite quotient argument above. A high twist from the base
gives an ample coarse line. The faithful bundle pulls back from
$M$ because the family is representable. Thus both traces of
Theorem~\ref{thm:trace} apply to $C$.

The relative trace for this projective factorization agrees with
the residue trace of the nodal family. To compare them before
derived pullback, use the stack of prestable curves carrying a
relatively very ample line with vanishing fiber $H^1$, and the
embedding by its complete linear system. This stack is smooth
by the curve deformation calculation in
Section~\ref{sec:picardtrace}, since the last two conditions are
open. The total curve is smooth in the charts $xy=q$ with $q$
a local parameter. The two traces give identifications of
$\det\LL_\pi[1]$ with the relative dualizing complex, by
composition of closed immersion and smooth projection duality
for the first and by duality for the Gorenstein curve for the
second \cite[Tags 0E6N and 0E6R]{Stacks}. Their ratio is a unit
on the total curve. It is one on
the dense family of smooth curves by the normalization of Serre
duality. It is therefore one everywhere. The classifying map of
$(C,\mathcal P^a)$ from the derived stack $M$ pulls this comparison
back. Indeed the complete linear system and the relative
determinant commute with derived base change. The relative
duality pairing pulls back as well, since pushforward of the
perfect complexes in the pairing commutes with base change and
the dual of a perfect complex pulls back to its dual.

For this family we have
\begin{equation}\label{eq:traceflat}
 [C]^{\vir}=\pi^*[M]^{\vir}
\end{equation}
with flat pullback on the right, on the truncations.
By \cite[Theorems~3.12--3.13 and \S3.3]{KhanI} the left side
is the relative Gysin pullback of the virtual class of $M$.
It suffices by compatibility with proper pushforward to
compare this operation with flat pullback on an integral closed
substack $T$ of the base of dimension $b$. The family over $T$
is classical by flatness. On its relative smooth locus the
relative fundamental class gives the ordinary fundamental cycle.
The complement is finite over $T$, so it supports no cycle of
dimension $b+1$. Localization proves equality on the entire
family over $T$. This proves \eqref{eq:traceflat}.

On the same auxiliary stack the relative singular locus
embeds in the projective bundle of the curve. Its composite
to the base is finite. Locally on a chart with labeled nodes
it is the disjoint union of the Cartier immersions $q_i=0$,
one for each chosen node, where $xy=q_i$ is the local equation
of the family. Both separating and nonseparating nodes occur.
The projective factorization is quasi-smooth, as can be seen
by lifting the projective coordinates of each chosen node
over $q_i=0$ to a section in an affine chart over the base,
and appending the equation $q_i$ to the equations of the
section. The trace for the section of the smooth projection
has residue one. Composition of closed immersions therefore
gives precisely the Cartier connecting map with coefficients
in the normal line of $q_i=0$. This compares isomorphisms of
ordinary relative dualizing lines, and consequently gives an
equality of traces after derived base change. More explicitly,
the classifying map of $(C,\mathcal P^a)$ pulls each immersion
back to the Koszul complex of $q_i$ on $M$. Its trace to the
base is still induced by the top Koszul functional, including
when the function $q_i$ vanishes on the base. For
$q=\prod_i q_i$, the maps of two-term complexes
\[
 [\cO\xrightarrow{q_i}\cO]\longrightarrow
 [\cO\xrightarrow{q}\cO],\qquad
 (1,\prod_{j\ne i}q_j)
\]
in degrees $-1,0$ commute with the connecting maps by the
identity in degree $-1$ in these frames. Thus the trace is
the sum of the connecting maps used in
Section~\ref{sec:picardtrace}.

Ordering the two branches is a degree two finite \'etale cover.
Its trace is summation on the two sheets, as can be checked by
embedding the sheets as coordinate points in the projective
bundle of the direct image of the structure sheaf. The local
calculation for sections of a projective bundle is invariant
under their permutation and pulls back from the ordinary
cover. In particular the composite of pullback and trace acts
by two. Dividing the ordered sum by two recovers the trace on
unordered nodes even if a stabilizer interchanges the branches.

\section{The weighted diagonal and the two traces on a cut}
\label{sec:weighted}

We separate the role of the Hodge grading from the comparison of
the two presentations of a cut. Throughout this appendix we use
the trace identities of Theorem~\ref{thm:trace}, including relative
purity \eqref{eq:trace-purity}, base change, and the first equality
of \eqref{eq:trace-degree} for the auxiliary complete intersections.
We will only use composition of absolute and relative traces over
schemes, and the formula defining the absolute trace on a stack.
In particular, we do not assume that the two constructions of the
absolute trace on the cut give the same functional.

\subsection{The Hodge grading}

Let $X$ be smooth projective of dimension $n$, and let
$i:X\to X^2$ be the diagonal. Write $\Pi_p$ for projection onto the
summand $\Omega_X^p\boxtimes\Omega_X^{n-p}$ of $\Omega_{X^2}^n$.
Put
\[
 [\Delta_X]_t=\sum_{p=0}^n e^{(p-n/2)t}\Pi_p[\Delta_X]
       \in H^n(X^2,\Omega_{X^2}^n)[[t]].
\]
Let $Y$ satisfy the hypotheses of Theorem~\ref{thm:trace}, with
$\vd Y=d+n$ and $d\geq0$. For a map $g=(g_1,g_2):Y\to X^2$ form
the derived Cartesian square
\[
\begin{array}{ccc}
 Z&\xrightarrow{e}& X\\
 \scriptstyle j\downarrow &&\downarrow\scriptstyle i\\
 Y&\xrightarrow{g}& X^2 .
\end{array}
\]
The two homotopies $g_a j\simeq e$ identify the targets of the two
differentials with $H=e^*TX$. Define
\[
 u_t=e^{t/2}dg_1-e^{-t/2}dg_2:j^*\TT_Y\longrightarrow H .
\]
In every coefficient of $t$ use the determinant isomorphism
$\omega_Z=j^*\omega_Y\otimes\det H$ given by the cotangent triangle
at $t=0$. Thus the normal bundle and the trace for $j$ remain fixed.
Write $\Tr_Z^{(j)}=\Tr_Y\Tr_j$.

\begin{proposition}\label{prop:weightedcomparison}
For a product $\theta$ of bidegree $(d,d)$ as in
Theorem~\ref{thm:trace} we have
\begin{equation}\label{eq:weighted}
 \Tr_Z^{(j)}\!\left(\cof_{j^*\TT_Y}
      \bigl(\textstyle\bigwedge^n u_t^\vee,j^*\theta\bigr)\right)
       =\int_{[Y]^{\vir}}\theta\,g^*[\Delta_X]_t .
\end{equation}
The first argument includes its coefficient in $\det H$.
\end{proposition}

\begin{proof}
For $F=\Omega_{X^2}^n$, the adjunction of
\eqref{eq:trace-purity} gives
\[
 \Hom_{X^2}(Ri_*\cO_X,F[n])
       \simeq H^0(X,i^*F\otimes\det TX).
\]
Let $\phi_t$ correspond to the top exterior power of
$\alpha\mapsto(e^{t/2}\alpha,-e^{-t/2}\alpha)$, and let $\delta_t$
be its composite with $\cO_{X^2}\to Ri_*\cO_X$. Since $\Pi_p$
acts on the coefficient bundle, this construction gives
\[
           \delta_t=\sum_p e^{(p-n/2)t}\Pi_p\delta_0 .
\]
In particular the projection is applied to a bundle on $X^2$.
It need not be defined on any cohomology group with support on $Z$.

Here is the adjunction calculation, keeping track of the possible
sign in passing from shifted complexes to exterior forms. Pulling
$\phi_t$ back by $g$ gives a map
\[
 Rj_*\cO_Z \longrightarrow g^*F[n]
                  \longrightarrow \bigwedge^n\LL_Y[n],
\]
where the last arrow is induced by $dg$. Under relative purity for
$j$ its adjoint is $\bigwedge^n u_t^\vee$, by base change. Indeed,
the conormal of $i$ maps by $\alpha\mapsto(\alpha,-\alpha)$, and
the two pullbacks of $\alpha$ now use the homotopies of the
Cartesian square. Compose the displayed map with
\[
 \bigwedge^n\LL_Y[n]\xrightarrow{\ \cdot\theta\ }
    \bigwedge^{n+d}\LL_Y[n+d]
       \xrightarrow{\ \cof_{\TT_Y}\ }\omega_Y[n+d].
\]
Precomposition with the unit $\cO_Y\to Rj_*\cO_Z$ on one side
of the adjunction is application of $\Tr_j$ on the other, since
the counit for the closed immersion evaluates the dual at $1$.
The adjoint of the composite is obtained by applying the last
two arrows after pullback and tensoring with $\det H[-n]$.
Using \eqref{eq:trace-int} on $Y$ therefore gives
\begin{equation*}
 \int_{[Y]^{\vir}}\theta\,g^*\delta_t
   =\epsilon_{n,d}\,\Tr_Z^{(j)}
          \bigl(\cof_{j^*\TT_Y}
          (\textstyle\bigwedge^n u_t^\vee,j^*\theta)\bigr).
\end{equation*}
Here and below the identity is coefficientwise. In particular
$g^*\delta_t$ is pulled back from a smooth projective variety, as
required for \eqref{eq:trace-int}.

We explain why the sign in this equation can be checked on smooth
products. In the shifted expression the first two factors of the
adjoint are $j^*\bigwedge^n\LL_Y[n]$ and $\det H[-n]$. The
permutation needed to place the determinant last moves the second
factor past the single map
$\cO_Z\to j^*\bigwedge^d\LL_Y[d]$ representing $j^*\theta$.
By naturality of the graded symmetry this has the same effect as
moving it past the unit before applying that map. Consequently
none of the individual rows of $\theta$ is permuted. The only
remaining conversions are between the ordered shifts $n,d,-n$
and between the corresponding ordered determinant factors.
They depend just on $n,d$ and are identical for each summand of
$\phi_t$. In particular they are independent of the dimensions
of any vector bundles used to present $\LL_Y$.

First take $g=\id_{X^2}$, $d=n$ and $t=0$. The conormal sequence
of $i$ identifies the cofactor with the restriction of $\theta$
to $X$ by the block rule of Lemma~\ref{lem:cof}, with the normal
rows first. In fact wedge product with the conormal determinant
kills precisely the terms involving a further conormal factor,
and the quotient forms are the forms on $X$. The trace through
$i$ is integration on $X$ by the scheme case of
\eqref{eq:composition} and \eqref{eq:trace-int}. Testing against
all $\theta\in H^n(X^2,\Omega_{X^2}^n)$, which are allowed using
the identity map, gives $\delta_0=\epsilon_{n,n}[\Delta_X]$
by Serre duality.

To compare the signs for different $d$ take $X=\PP^n$,
$Y=\PP^n\times\PP^d$, $g_1$ the first projection and $g_2$ a
constant point $a$. Take $\theta$ to be the $d$-th power of the
hyperplane class from the second factor. The square is transverse,
$Z=\{a\}\times\PP^d$, and $u_0$ is projection onto the first
tangent summand. The cofactor with this first block is again
$j^*\theta$ under the conormal sequence. Its trace is $1$, and
$\int_Y\theta\,g^*[\Delta_X]=1$. Thus
$\epsilon_{n,d}=\epsilon_{n,n}$ for every $d$. Replacing
$\delta_t$ by $\epsilon_{n,n}[\Delta_X]_t$ proves
\eqref{eq:weighted}. This argument does not require a separate
identification of a localized Chern character for the weighted
class.
\end{proof}

For $g=(\ev_+,\ev_-)$ the right dual basis convention gives
\begin{align}
 &\Tr_Z^{(j)}\!\left(\cof_{j^*\TT_Y}
       \bigl(\textstyle\bigwedge^n u_t^\vee,j^*\theta\bigr)\right)
       \notag\\
 &\qquad =
 \sum_\alpha(-1)^{|\gamma_\alpha|}e^{t\mu_\alpha}
 \int_{[Y]^{\vir}}\theta\,
           \ev_+^*\gamma_\alpha\,\ev_-^*\gamma^\alpha .
 \label{eq:weighted-K}
\end{align}
Indeed, in \eqref{eq:diag} multiplication on the right by the
second pullback of $\gamma_\beta$ and integration over the second
factor produce $\gamma_\beta$, since
$\int_X\gamma^\alpha\gamma_\beta
=(-1)^{|\gamma_\alpha|}\delta_\beta^\alpha$.
Projection by $\Pi_p$ retains the terms with $p_\alpha=p$.
The two endpoint classes have equal parity. Their ordered product
therefore commutes with the whole block of old insertions. For a
separating cut the factors in $\theta$ are first multiplied in
the original label order on $Y$ and only then reordered by the
graded symmetry for integration over the two components.

As a check, if a power of $c=c_1(TX)$ is moved from one branch
to the other, the weight must also be changed. With $p_a$ the
projections of $X^2$ one has
\[
 e^{t/2}p_1^*c\,[\Delta_X]_t
        =e^{-t/2}p_2^*c\,[\Delta_X]_t .
\]
In fact $p_1^*c\,[\Delta_X]=p_2^*c\,[\Delta_X]$ by restriction
to the diagonal, and raising the first holomorphic degree by one
multiplies the weight by $e^t$. This is the equality of the two
representatives of $m_0$ in \eqref{eq:branchrows} after taking
the trace.

\subsection{The derived stack of an ordered cut}

Let $M$ be the stable map stack and $Z$ the derived pullback to
$M$ of a chosen node with ordered branches on the stack of
prestable curves. Fix the topological type of the cut, and use
the space $Y$ of maps on its partial normalization as in
Section~\ref{sec:cutjet}. We recall why this gives the same
derived $Z$ as the square above. This point matters for
comparing traces on classes which have no extension to $M$.

On the ordinary stack of pointed prestable curves the curve
obtained by identifying the two smooth disjoint sections exists
universally by \cite[Propositions~2.4--2.5]{BMglue}. Conversely,
for a chosen nodal section with ideal $I$ take the relative
spectrum of $\mathcal End(I)$, with the endomorphisms taken over
the structure sheaf of the curve. Indeed, in a split chart with
ring $R=A[x,y]/(xy)$ one has
\[
 I=(x)\oplus(y),\qquad
 \operatorname{End}_R(I)=A[x]\oplus A[y].
\]
The cross terms vanish because multiplication by the branch
coordinate on each polynomial ring is injective. The algebra
equals $R$ off the section. These formulas commute with base
change in $A$, as well as with passing to \'etale charts, and
identify the construction with the inverse of the gluing. An
ordering of branches labels the two preimages. The resulting
partial normalization is proper, flat and finitely presented
with geometrically reduced fibers. Its Stein factor is finite
\'etale by \cite[Tags 0E1E and 0E0D]{Stacks}. If there are two
components the two ordered sections distinguish them, so no
component permutation quotient is needed. Stability is unchanged
because each removed branch is replaced by one marking.

These universal diagrams on the stack of curves are now pulled
back to derived test bases. For the partial normalization $\nu$
and the two endpoints over the section $\xi$, the structure
sheaf of the original curve is the homotopy pullback of
$\nu_*\cO_{\widehat C}$ and $\xi_*\cO$ over $\xi_*\cO^{\oplus2}$,
using the two restrictions and the diagonal map. This holds on
the ordinary chart by the displayed ring description and the
surjectivity of the pair of restrictions. It persists after
derived base change since the forgetful functor from algebras
computes limits on the underlying complexes, and tensoring the
underlying modules with the new base preserves finite homotopy
limits. The finite pushforwards here commute with this base
change by their affine descriptions.

For an affine target, mapping out of its coordinate ring carries
this pullback to the corresponding pullback of mapping spaces,
also after taking derived sections on the curve. For $X$ as
above, work locally on the test base so that the map at the
node lands in one affine open of $X$. On the normalized curve
the inverse image of its complement is closed, and its image
under the finite map $\nu$ is closed and avoids the node.
Remove that image to apply the affine calculation around the
node. Away from the node $\nu$ is an isomorphism. The restriction
map on mapping spaces is thus an equivalence by descent for this
open cover. The same argument on refinements shows that this is
the canonical restriction equivalence, including all homotopies.
It identifies $Z$ with $Y\times^R_{X^2}X$. The two transitivity
triangles for the resulting maps
$\iota:Z\to M$ and $j:Z\to Y$ have the same absolute cotangent
complex $\LL_Z$. The normal map for $j$ is the difference of
the evaluation differentials and for $\iota$ it is the variation
of $q$ in $xy=q$. These are the maps at $t=0$ in
Lemma~\ref{lem:normaljet}.

\subsection{Comparison on the whole trace domain}

Let $d=\vd Z=r-1$. Choose the relative complete intersections
$p:M'\to M$ and $s:Y'\to Y$ used in defining the two absolute
traces in Appendix~\ref{sec:trace}. Put
\[
 P=M'\times_M Z,\quad Q=Z\times_Y Y',\quad
 T=P\times_ZQ,\quad a:P\to Z,\quad b:Q\to Z,\quad w:T\to Z .
\]
Write $h:P\to M'$ and $k:Q\to Y'$ for the projections. The map
$h$ is obtained by pulling back the two projective factorizations
of the node and its ordering in
Section~\ref{subsec:tracenode}, restricting to the indicated
open and closed cut type. The map $k$ is a quasi-smooth closed
immersion by base change from $i$. Thus $P,Q$ are quasi-smooth
projective derived schemes. The same holds for $T$, since its
projection to $P$ is a relative complete intersection in a
projective bundle. Let $J_a,J_b$ be the pulled-back relative
Jacobian sections and use the same symbols for their pullbacks
to $T$.

\begin{proposition}\label{prop:tracecommon}
For any $\xi\in H^d(Z,\omega_Z)$ one has
\begin{equation}\label{eq:trace-common}
 \Tr_M(\Tr_\iota\xi)
   =\frac{\Tr_T(J_aJ_b\,w^*\xi)}{c_pc_s}
   =\Tr_Y(\Tr_j\xi).
\end{equation}
\end{proposition}

\begin{proof}
By the definition of $\Tr_M$, base change of the relative trace
along $p$, the projection formula and composition over schemes,
\begin{align*}
 c_p\Tr_M(\Tr_\iota\xi)
   &=\Tr_{M'}(J_p\,p^*\Tr_\iota\xi)
     =\Tr_{M'}(J_p\,\Tr_h(a^*\xi))\\
   &=\Tr_{M'}\Tr_h(J_a\,a^*\xi)
     =\Tr_P(J_a\,a^*\xi).
\end{align*}
Here the middle expression uses the relative trace with
coefficients in $p^*\omega_M[r]$. The coefficient $J_p$ maps
that line with its shift to $\omega_{M'}[r]$. The same calculation
over $Y$, with coefficient $s^*\omega_Y[d+n]$, gives
$c_s\Tr_Y(\Tr_j\xi)=\Tr_Q(J_b\,b^*\xi)$.
The map $T\to P$ is a base change of $s$, so the trace of $J_b$
along it is $c_s$ by \eqref{eq:trace-degree}. Likewise the
trace of $J_a$ along $T\to Q$ is $c_p$. Applying composition on
schemes to the two projections gives
\[
 \Tr_T(J_aJ_b\,w^*\xi)
    =c_s\Tr_P(J_a\,a^*\xi)=c_p\Tr_Q(J_b\,b^*\xi).
\]
For the determinant identifications, the cotangent complex of
$T$ over $Z$ is the direct sum of the pullbacks of $\LL_{P/Z}$
and $\LL_{Q/Z}$, by the derivation property of the fiber
product. Its two transitivity filtrations differ by exchanging
these summands. Both have virtual rank zero. Their graded
determinants therefore commute without a sign, and both
expressions use the same pullback of $\det\LL_Z[d]$. This
proves \eqref{eq:trace-common}.
\end{proof}

In particular \eqref{eq:weighted-K} may be computed through
$\iota$ on each ordered cut. The comparison allows an arbitrary
input $\xi$ on that cut, including those arising from rows on
the partial normalization. The factor $1/2$ for ordering is
applied only when summing the cuts, as in
Section~\ref{subsec:tracenode}.

\par\vspace{24pt}
\noindent\begin{minipage}{\linewidth}
Xiaobo Liu \\
School of Mathematical Sciences \& \\
Beijing International Center for Mathematical Research, \\
Peking University, Beijing, China. \\
Email: \href{mailto:xbliu@math.pku.edu.cn}{\textit{xbliu@math.pku.edu.cn}}

\medskip\noindent
Chongyu Wang \\
Academy of Mathematics and Systems Science, \\
Chinese Academy of Sciences, Beijing, China. \\
Email: \href{mailto:wangcyu@pku.edu.cn}{\textit{wangcyu@pku.edu.cn}}
\end{minipage}


\begin{thebibliography}{99}

\bibitem{AC}
E.~Arbarello and M.~Cornalba,
\newblock \emph{Calculating cohomology groups of moduli spaces of curves via algebraic geometry},
\newblock \href{https://arxiv.org/pdf/math/9803001}{\mbox{arXiv:math/9803001}}.

\bibitem{BS}
E.~Baldwin and D.~Swinarski,
\newblock \emph{A geometric invariant theory construction of moduli spaces of stable maps},
\newblock \href{https://arxiv.org/pdf/0706.1381}{\mbox{arXiv:0706.1381}}.

\bibitem{Beh}
K.~Behrend,
\newblock \emph{Gromov--Witten invariants in algebraic geometry},
\newblock \href{https://arxiv.org/pdf/alg-geom/9601011}{\mbox{arXiv:alg-geom/9601011}}.

\bibitem{BF}
K.~Behrend and B.~Fantechi,
\newblock \emph{The intrinsic normal cone},
\newblock \href{https://arxiv.org/pdf/alg-geom/9601010}{\mbox{arXiv:alg-geom/9601010}}.

\bibitem{BMglue}
K.~Behrend and Yu.~Manin,
\newblock \emph{Stacks of stable maps and Gromov--Witten invariants},
\newblock \href{https://arxiv.org/pdf/alg-geom/9506023}{\mbox{arXiv:alg-geom/9506023}}.

\bibitem{BMth}
L.~Brantner and A.~Mathew,
\newblock \emph{Deformation theory and partition Lie algebras},
\newblock \href{https://arxiv.org/pdf/1904.07352}{\mbox{arXiv:1904.07352}}.

\bibitem{CGT}
T.~Coates, A.~Givental and H.-H. Tseng,
\newblock \emph{Virasoro constraints for toric bundles},
\newblock Forum Math. Pi \textbf{12} (2024), e4,
\href{https://arxiv.org/pdf/1508.06282}{\mbox{arXiv:1508.06282}}.

\bibitem{DVV}
R.~Dijkgraaf, H.~Verlinde and E.~Verlinde,
\newblock \href{https://doi.org/10.1016/0550-3213(91)90199-8}{\emph{Loop equations and Virasoro constraints in non-perturbative two-dimensional quantum gravity}},
\newblock Nuclear Phys. B \textbf{348} (1991), 435--456.

\bibitem{DZ}
B.~Dubrovin and Y.~Zhang,
\newblock \emph{Frobenius manifolds and Virasoro constraints},
\newblock Selecta Math. (N.S.) \textbf{5} (1999), 423--466,
\href{https://arxiv.org/pdf/math/9808048}{\mbox{arXiv:math/9808048}}.

\bibitem{EHKT}
B.~Edixhoven, D.~Holmes, A.~Kret and L.~Taelman,
\newblock \href{https://www.math.ens.psl.eu/~odegaay/EdixhovenAGnotes.pdf}{\emph{Algebraic Geometry}},
\newblock lecture notes, 12 January 2018.

\bibitem{EHX}
T.~Eguchi, K.~Hori and C.-S.~Xiong,
\newblock \emph{Quantum cohomology and Virasoro algebra},
\newblock Phys. Lett. B \textbf{402} (1997), 71--80,
\href{https://arxiv.org/pdf/hep-th/9703086}{\mbox{arXiv:hep-th/9703086}}.

\bibitem{EJX}
T.~Eguchi, M.~Jinzenji and C.-S.~Xiong,
\newblock \emph{Quantum cohomology and free-field representation},
\newblock Nuclear Phys. B \textbf{510} (1998), 608--622,
\href{https://arxiv.org/pdf/hep-th/9709152}{\mbox{arXiv:hep-th/9709152}}.

\bibitem{FP}
C.~Faber and R.~Pandharipande,
\newblock \emph{Hodge integrals and Gromov--Witten theory},
\newblock Invent. Math. \textbf{139} (2000), 173--199,
\href{https://arxiv.org/pdf/math/9810173}{\mbox{arXiv:math/9810173}}.

\bibitem{Get}
E.~Getzler,
\newblock \emph{The Virasoro conjecture for Gromov--Witten invariants},
\newblock in \emph{Algebraic Geometry: Hirzebruch 70} (Warsaw, 1998),
Contemp. Math. \textbf{241}, Amer. Math. Soc., Providence, RI, 1999, 147--176,
\href{https://arxiv.org/pdf/math/9812026}{\mbox{arXiv:math/9812026}}.

\bibitem{GP}
E.~Getzler and R.~Pandharipande,
\newblock \emph{Virasoro constraints and the Chern classes of the Hodge bundle},
\newblock \href{https://arxiv.org/pdf/math/9805114}{\mbox{arXiv:math/9805114}}.

\bibitem{Giv}
A.~B.~Givental,
\newblock \emph{Gromov--Witten invariants and quantization of quadratic Hamiltonians},
\newblock Mosc. Math. J. \textbf{1} (2001), 551--568,
\href{https://arxiv.org/pdf/math/0108100}{\mbox{arXiv:math/0108100}}.

\bibitem{GKP}
T.~Graber, J.~Kock and R.~Pandharipande,
\newblock \emph{Descendant invariants and characteristic numbers},
\newblock \href{https://arxiv.org/pdf/math/0102017}{\mbox{arXiv:math/0102017}}.

\bibitem{GZZ}
S.~Guo, Q.~Zhang and Y.~Zhou,
\newblock \emph{Wall-crossing formula and genus-one Virasoro conjecture for Fano complete intersections},
\newblock \href{https://arxiv.org/pdf/2608.29870}{\mbox{arXiv:2608.29870}}.

\bibitem{HLP}
D.~Halpern-Leistner and A.~Preygel,
\newblock \emph{Mapping stacks and categorical notions of properness},
\newblock \href{https://arxiv.org/pdf/1402.3204}{\mbox{arXiv:1402.3204}}.

\bibitem{Hel}
A.~Heleodoro,
\newblock \emph{Determinant map for the prestack of Tate objects},
\newblock \href{https://arxiv.org/pdf/1907.00384}{\mbox{arXiv:1907.00384}}.

\bibitem{Khan}
A.~A. Khan,
\newblock \emph{$K$-theory and $G$-theory of derived algebraic stacks},
\newblock \url{https://www.preschema.com/papers/kstack.pdf}.

\bibitem{KhanI}
A.~A. Khan,
\newblock \emph{Intersection theory on derived stacks},
\newblock \href{https://arxiv.org/pdf/1909.01332}{\mbox{arXiv:1909.01332}}.

\bibitem{KR}
A.~A. Khan and D.~Rydh,
\newblock \emph{Virtual Cartier divisors and blow-ups},
\newblock \href{https://arxiv.org/pdf/1802.05702}{\mbox{arXiv:1802.05702}}.

\bibitem{Kon}
M.~Kontsevich,
\newblock \href{https://doi.org/10.1007/BF02099526}{\emph{Intersection theory on the moduli space of curves and the matrix Airy function}},
\newblock Comm. Math. Phys. \textbf{147} (1992), 1--23.

\bibitem{KV}
A.~Kresch and A.~Vistoli,
\newblock \emph{On coverings of Deligne--Mumford stacks and surjectivity of the Brauer map},
\newblock \href{https://arxiv.org/pdf/math/0301249}{\mbox{arXiv:math/0301249}}.

\bibitem{Liu}
X.~Liu,
\newblock \emph{Elliptic Gromov--Witten invariants and Virasoro conjecture},
\newblock Comm. Math. Phys. \textbf{216} (2001), 705--728,
\href{https://arxiv.org/pdf/math/9907113}{\mbox{arXiv:math/9907113}}.

\bibitem{LiuTwo}
X.~Liu,
\newblock \emph{Genus-2 Gromov--Witten invariants for manifolds with semisimple quantum cohomology},
\newblock Amer. J. Math. \textbf{129} (2007), 463--498,
\href{https://arxiv.org/pdf/math/0310410}{\mbox{arXiv:math/0310410}}.

\bibitem{LT}
X.~Liu and G.~Tian,
\newblock \emph{Virasoro constraints for quantum cohomology},
\newblock J. Differential Geom. \textbf{50} (1998), 537--591,
\href{https://arxiv.org/pdf/math/9806028}{\mbox{arXiv:math/9806028}}.

\bibitem{OP}
A.~Okounkov and R.~Pandharipande,
\newblock \emph{Virasoro constraints for target curves},
\newblock Invent. Math. \textbf{163} (2006), 47--108,
\href{https://arxiv.org/pdf/math/0308097}{\mbox{arXiv:math/0308097}}.

\bibitem{OAI}
OpenAI,
\newblock \href{https://github.com/openai/math/blob/fd4aeeb2ee4fc729c18d98444fed42fd0529eeeb/preprints/Virasoro-Constraints-for-Projective-Complete-Intersections-September-24-2026/article.pdf}{\emph{Virasoro constraints for projective complete intersections}},
\newblock preprint, 24 September 2026.

\bibitem{STV}
T.~Sch\"urg, B.~To\"en and G.~Vezzosi,
\newblock \emph{Derived algebraic geometry, determinants of perfect complexes,
and applications to obstruction theories for maps and complexes},
\newblock \href{https://arxiv.org/pdf/1102.1150}{\mbox{arXiv:1102.1150}}.

\bibitem{Stacks}
The Stacks Project Authors,
\newblock \emph{The Stacks Project},
\newblock \url{https://stacks.math.columbia.edu/}.

\bibitem{Tel}
C.~Teleman,
\newblock \emph{The structure of 2D semi-simple field theories},
\newblock Invent. Math. \textbf{188} (2012), 525--588,
\href{https://arxiv.org/pdf/0712.0160}{\mbox{arXiv:0712.0160}}.

\bibitem{Wang}
X.~Wang,
\newblock \emph{On the Virasoro constraints for the product space $X\times C$},
\newblock Int. J. Math. (2026), 2650063,
\href{https://doi.org/10.1142/S0129167X26500631}{doi:10.1142/S0129167X26500631}.

\bibitem{Wit}
E.~Witten,
\newblock \href{https://doi.org/10.4310/SDG.1990.v1.n1.a5}{\emph{Two-dimensional gravity and intersection theory on moduli space}},
\newblock in \emph{Surveys in Differential Geometry} (Cambridge, MA, 1990),
vol.~1, Lehigh Univ., Bethlehem, PA, 1991, 243--310.

\end{thebibliography}
\end{document}